\documentclass[11pt]{amsart}
\usepackage{amssymb,amsmath,xcolor,pict2e}

\title{$A$-Limit Groups and Equivariant Extensions of Centralizers}
\author{M. Shahryari}
\address{Department of Mathematics, College of Science, Sultan Qaboos University, Muscat, Oman}
\email{m.ghalehlar@squ.edu.om}
\newtheorem{theorem}{Theorem}[section]
\newtheorem{lemma}[theorem]{Lemma}
\newtheorem{corollary}[theorem]{Corollary}
\newtheorem{proposition}[theorem]{Proposition}
\theoremstyle{definition}
\newtheorem{definition}[theorem]{Definition}
\newtheorem{example}[theorem]{Example}
\newtheorem{remark}[theorem]{Remark}

\newcommand{\TA}{\mathcal{T}^{\ast}_A}
\newcommand{\LA}{\mathcal{L}^{\ast}_A}
\newcommand{\Z}{\mathbb Z}
\newcommand{\F}{\mathbb F}
\newcommand{\XT}{\mathfrak{X}\mathrm{T}}
\newcommand{\CSX}{\mathrm{CS}\mathfrak{X}}
\newcommand{\CT}{\mathrm{CT}}
\newcommand{\CSA}{\mathrm{CSA}}
\newcommand{\X}{\mathfrak{X}}

\subjclass[2020]{Primary 20F70; Secondary 20E26, 20E06}
\keywords{$A$-limit groups, fully residually $A$-free groups, free products, iterated extensions of centralizers, big-powers property, equivariant discrimination}

\begin{document}
\begin{abstract}
Let $A$ be a non-trivial finitely generated equationally Noetherian group without involutions. We introduce $A$-limit groups as limits of marked finitely generated subgroups of $A\ast A$, generalizing ordinary limit groups. Using the big-powers property, we construct two classes of $A$-limit groups by iterated extensions of centralizers and formulate an analogue of the Kharlampovich-Myasnikov embedding theorem. For finite $A$ of odd order, we prove that these two classes coincide and that every $A$-limit group has a normal ordinary limit subgroup with quotient isomorphic to a subgroup of $A$. More strongly, every $A$-limit group embeds in a split $A$-limit group $A\ltimes Q$, where $Q$ is an ordinary limit group admitting a discriminating sequence of $A$-equivariant retractions onto a free group of rank $|A|-1$. We establish a correspondence between iterated extensions of centralizers of $A\ast A$ and certain equivariant iterated extensions of centralizers of this free group. This correspondence leads to an equivariant approach to the embedding conjecture. We also characterize the possible target groups of the equivariant construction and obtain restrictions on the induced action of $A$ on their abelianizations.
\end{abstract}
\maketitle

\section{Introduction}
The study of $A$-limit groups grew out of earlier work on two classes of groups associated with a variety $\X$. Building on the study of conjugately separated nilpotent subgroups in~\cite{Shah}, Al-Raisi and the author developed the general theory of $\XT$- and $\CSX$-groups in~\cite{Omar-Shah2}. Here an $\X$-subgroup is a subgroup belonging to $\X$. A group $G$ is $\X$-transitive (an $\XT$-group) if, whenever two $\X$-subgroups $U,V\le G$ have non-trivial intersection, $\langle U,V\rangle$ also belongs to $\X$. A group $G$ is a $\CSX$-group (conjugately separated $\X$-subgroups) if each of its maximal $\X$-subgroups is malnormal in $G$. When $\X$ is the variety of abelian groups, these definitions recover commutative transitivity ($\CT$) and the property that maximal abelian subgroups are malnormal ($\CSA$), respectively. Every $\CSA$-group is a $\CT$-group, and the converse fails in general~\cite{Fine}. For a residually free group, however, the two properties are each equivalent to being fully residually free, by Baumslag's characterization~\cite{BB} and the $\CSA$ property of fully residually free groups~\cite{Fine}. These connections also appear in algebraic geometry over groups and in the theory of exponential groups~\cite{BMR,MR1,MR2}.

The corresponding question for $\XT$ and $\CSX$ led us to consider residual properties with respect to free products of copies of a fixed group $A$. Let $A$ be non-trivial and without involutions, and put $H_A=A\ast A$. An \emph{$A$-free group} is a free product of copies of $A$. A group $G$ is \emph{residually $A$-free} if for every $g\in G\setminus\{1\}$ there is a homomorphism $\varphi:G\to H_A$ with $\varphi(g)\ne1$. It is \emph{fully residually $A$-free} if for every finite set $S\subseteq G\setminus\{1\}$ there is a single such homomorphism with $1\notin\varphi(S)$. Allowing arbitrary $A$-free targets gives the same definitions. Indeed, finitely many images involve only finitely many free factors. Retraction onto their free product preserves those images, and a free product of finitely many copies of $A$ embeds in $H_A$.

The following results from~\cite{Omar-Shah2} explain the role of these residual properties in the theory of $\XT$- and $\CSX$-groups. In all three statements, $A\in\X$ is non-trivial and has no involutions.

\begin{theorem}
Suppose that $\XT$ is universal and $\CSX\subseteq\XT$. If $A$ is finitely generated and equationally Noetherian, then every fully residually $A$-free group belongs to $\CSX$.
\end{theorem}

\begin{theorem}
Suppose that $\X$ contains all abelian groups and that $\CSX\subseteq\XT$. Then every residually $A$-free $\XT$-group belongs to $\CSX$.
\end{theorem}

\begin{theorem}
Suppose that $\X$ contains all abelian groups and that $\CSX\subseteq\XT$. If $G\in\XT\setminus\X$ is residually $A$-free, then $G$ is fully residually $A$-free.
\end{theorem}

These results and our earlier work on equational $\X$-domains and free constructions~\cite{Omar-Shah1,Omar-Shah3,Omar-Shah4,Omar-Shah5} lead to a question independent of the variety $\X$. What is the structure of finitely generated fully residually $A$-free groups? For the rest of the paper we fix a non-trivial finitely generated group $A$ without involutions. We call a finitely generated group $G$ an \emph{$A$-limit group} if, for some finite marking, it is a limit of marked finitely generated subgroups of $H_A$. Thus the approximating tuples generate their respective subgroups and may vary with the approximation. When $A$ is equationally Noetherian, we identify these limits with the finitely generated fully residually $A$-free groups. For $A=\Z$, the target $H_A$ is the free group of rank two, and we recover the ordinary limit groups.

In the classical case, Champetier and Guirardel~\cite{CG} relate full residual freeness to convergence in the space of marked groups and give a structural description by iterated generalized doubles. The embedding theorem of Kharlampovich and Myasnikov~\cite{KM98}, in the form recalled in \cite[Theorem~4.2]{CG}, characterizes ordinary limit groups as the finitely generated subgroups of iterated extensions of centralizers of
a free group. This theorem motivates our embedding conjecture and applies to the ordinary limit groups that arise as kernels in our construction.

Two approaches to equations over free products are particularly relevant here. For a fixed equationally Noetherian free product $G$, Casals-Ruiz and Kazachkov~\cite{CK} describe the homomorphisms from a finitely generated group to $G$ by means of solution diagrams. In particular, they express an algebraic set over $G$ as a finite union of images of solution sets of non-degenerate triangular quasi-quadratic systems. Their result applies directly to equations over $H_A$ when $A$ is equationally Noetherian, by the free-product theorem of Groves and Hull~\cite[Corollary~C]{GH}. Jaligot and Sela~\cite{JS} allow the free-product target to vary. They associate to a finitely presented group a canonical finite collection of maximal limit quotients over the class of free products and construct a Makanin--Razborov diagram describing its homomorphisms
to free products. Their treatment of elliptic elements records which elements map into conjugates of the factors along the defining sequence. Our embedding problem imposes a further requirement. For a finitely generated group discriminated by the fixed group $H_A$, we seek an embedding into a group obtained by specified extensions of centralizers.

Sela~\cite{Sela} also studies free products from the point of view of elementary theory. For a non-trivial free product other than the infinite dihedral group, he reduces coefficient-free sentences to conditions on the factors and proves, in particular, that replacing the factors by elementarily equivalent groups preserves elementary equivalence of their free products. The logical question here concerns the finitely generated models of the universal theory of one fixed group $H_A$. When $A$ is equationally Noetherian, a finitely generated group satisfies this theory if and only if it is fully residually $H_A$. This identifies the class for which we ask the embedding question. In Theorem~\ref{thm:universal-equality} we also consider when the two universal theories coincide.

Kharlampovich and Myasnikov~\cite{KM12} also prove an embedding theorem for a non-abelian toral relatively hyperbolic group $G$. Every finitely generated group discriminated by $G$ embeds in an iterated extension of centralizers of $G$. When $A$ is finite, our target $H_A$ contains torsion. It is the fundamental group of a graph of groups with two finite vertex groups and one trivial edge group. Thus it is virtually free by the characterization of Karrass, Pietrowski and Solitar~\cite{KPS}, and hence hyperbolic.

In this case the theory of Weidmann and Reinfeldt~\cite{RW2019} applies to $H_A$. Their Makanin--Razborov diagrams describe homomorphisms from a finitely generated group to a fixed hyperbolic group, allowing torsion in the target. Their results on full residuality, maximal virtually abelian subgroups and the factorization of stable sequences are particularly relevant here (see~\cite[Lemma~2.3, Corollaries~2.24, 2.25 and 6.4, and Theorem~7.5]{RW2019}). In our setting the folding homomorphism $H_A\to A$ also gives a specific action of $A$ on a free normal subgroup. We use this action to relate the embedding problem for $A$-limit groups to the corresponding problem for ordinary limit groups.

We now outline the results of the paper. Unless otherwise stated, $A$ is a non-trivial finitely generated equationally Noetherian group without involutions.

In Section~\ref{sec:preliminaries} we prove that a finitely generated group $G$ is an $A$-limit group if and only if it is fully residually $A$-free. These conditions are also equivalent to $G$ satisfying every universal sentence true in $H_A$. We include the proofs for completeness and to explain the role of equational Noetherianity in passing from convergence of marked groups to homomorphisms into $H_A$.

Section~\ref{sec:bp} deals with the big-powers property (BP-property) and its use in constructing discriminating retractions. For the role of big powers in extensions of centralizers, see also Baumslag and Mikhailov~\cite[Section~2.3]{BM}. We introduce two classes of $A$-limit groups, $\TA$ and $\LA$. Both constructions start from a free product $B\ast B$, where $B$ is a non-trivial finitely generated fully residually $A$ group. At each step we form an amalgam
$$
 G\ast _{C_G(v)}\big(C_G(v)\times\Z^m\big),\qquad m\ge1.
$$
For $\TA$ we require $C_G(v)=\langle v\rangle$ and the BP-property for $v$. For $\LA$ we allow any abelian centralizer $C_G(v)$ provided that $v$ has the weak BP-property. We prove that $\TA\subseteq\LA$ and give an example in which the inclusion is strict.

Motivated by the embedding theorem of Kharlampovich and Myasnikov for $A=\Z$, we propose the \emph{BP-centralizer embedding conjecture}. It asserts that every $A$-limit group embeds in a member of $\TA$. We have been unable to prove or disprove this conjecture, even for $A=C_3$, the smallest group allowed by our assumptions.

In Sections~\ref{sec:finite}--\ref{sec:last-group} we assume that $A$ is finite of odd order. In Section~\ref{sec:finite} we prove that every infinite-order element of an $A$-limit group has the weak BP-property and that its centralizer is torsion-free abelian and malnormal. Thus, in constructing members of $\LA$, we may extend the centralizer of any infinite-order element. We also prove that $\LA=\TA$. Consequently, allowing these more general extensions gives us greater freedom in the construction while preserving the class of possible target groups.

In Section~\ref{sec:virtual} we study the folding homomorphism $\pi:H_A\to A$. Its kernel $F$ is free of rank $|A|-1$, and $H_A=A\ltimes F$. We prove that every $A$-limit group $L$ has a normal subgroup $K$ which is an ordinary limit group and for which $L/K$ embeds in $A$. This suggests applying the ordinary embedding theorem to $K$. Even when $L=A\ltimes K$, however, extending an embedding of $K$ to one of $L$ requires us to account for the action of $A$.

In Section~\ref{sec:equivariant} we extend the folding map through a sequence of extensions of centralizers starting from $E_0=H_A$. At each step we describe how the kernel changes and how $A$ acts on it. This leads to the definition of an \emph{$A$-compatible sequence}. We prove a bijective correspondence between the sequences in $\Sigma_k^A$ starting from $H_A$ and the $A$-compatible sequences in $\Pi_k^A$ starting from $F$. The correspondence preserves the inclusions and retractions. In particular, the corresponding groups at each stage satisfy $E_i=A\ltimes N_i$.

In Section~\ref{sec:split-embedding} we prove that every $A$-limit group $L$ embeds in a split $A$-limit group $\widehat L=A\ltimes Q$. Here $Q$ is an ordinary limit group containing $F$ and admits a discriminating sequence of $A$-equivariant retractions onto $F$. We ask whether every such $Q$ admits an $A$-equivariant embedding $j:Q\to N_k$ fixing $F$ pointwise, where $N_k$ is the last group of an $A$-compatible sequence. We call this the \emph{equivariant embedding conjecture}. Such a map $j$ induces an embedding
$$
 A\ltimes Q\longrightarrow E_k=A\ltimes N_k,\qquad ax\longmapsto a\,j(x).
$$
Composing with the embedding of $L$ into $\widehat L$ shows that the equivariant embedding conjecture implies the BP-centralizer embedding conjecture for finite $A$.

Finally, in Section~\ref{sec:last-group} we characterize the possible targets $N$ of this construction. Given $F\le N$ and an action of $A$ on $N$ extending its action on $F$, we give a necessary and sufficient condition for $N$ to occur as the last group of an $A$-compatible sequence. The criterion concerns centralizers and a presentation of $A\ltimes N$ over the specified copy of $H_A$. We also derive a necessary condition on the induced action of $A$ on the abelianization of $N$. When $b_1(N)-b_1(F)=1$, we obtain a simpler characterization. We conclude by examining sequences of length one for $A=C_3$. This example illustrates why the choice of the action on the target remains an obstacle even when the ordinary embedding theorem applies.

\section{Preliminaries}\label{sec:preliminaries}
Unless otherwise stated, $A$ is a non-trivial finitely generated equationally Noetherian group without involutions. Put $H_A=A\ast A$ and
$$
 \operatorname{Sub}_{\omega}(H_A)=\{K\le H_A:K\text{ is finitely generated}\}.
$$

\begin{definition}
An \emph{$A$-free group} is a free product $\mathop{\ast }_{i\in I} A_i$, where $I$ is non-empty and each $A_i$ is isomorphic to $A$.
\end{definition}

For $A=\Z$ we obtain the ordinary non-trivial free groups.

\begin{lemma}\label{lem:finite-free-product}
Every finite free product of copies of $A$ embeds in $H_A$.
\end{lemma}

\begin{proof}
Write $H_A=A_1\ast A_2$, where $A_1,A_2$ are isomorphic copies of $A$. Consider the canonical retraction
$$
             \alpha:A_1\ast A_2\longrightarrow A_2
$$
which is the identity on $A_2$ and trivial on $A_1$, and put $K=\ker\alpha$. The free-product decomposition of this kernel (the Kurosh subgroup theorem in this case) is
$$
                K=\mathop{\ast }_{b\in A_2}b^{-1}A_1b .
$$
Indeed, moving the $A_2$-syllables of a word to its right end expresses it as a product of elements of these conjugates followed by its image under $\alpha$. Thus the conjugates generate $K$. For freeness, multiply non-identity elements $b_j^{-1}a_jb_j$ from successively different conjugates. Between $a_j$ and $a_{j+1}$ appears the non-identity $A_2$-syllable $b_jb_{j+1}^{-1}$, so the free-product normal form is non-empty. This also shows why different indices give different copies of $A_1$.

Since $A$ is non-trivial and has no involutions, $|A_2|\ge3$. Taking three of these factors gives
$$
                         A\ast A\ast A\hookrightarrow K\le H_A .
$$
Applying this embedding repeatedly gives the assertion. More explicitly, if $A^{\ast m}$ embeds in $A\ast A$, taking the free product of this embedding with the identity of $A$ embeds $A^{\ast (m+1)}$ in $(A\ast A)\ast A$. The three-factor embedding just constructed then embeds the latter group in $H_A$.
\end{proof}

\begin{proposition}\label{prop:targets}
For any group $G$ the following are equivalent, both with and without the qualification \emph{fully}:
\begin{enumerate}
\item[$(\mathrm{i})$] $G$ is (fully) residually $A$-free.
\item[$(\mathrm{ii})$] $G$ is (fully) residually $\operatorname{Sub}_{\omega}(H_A)$.
\item[$(\mathrm{iii})$] $G$ is (fully) residually $H_A$.
\end{enumerate}
\end{proposition}

\begin{proof}
We prove the fully residual version; for the residual version take a set with one element. Suppose (i) holds and fix $g_1,\ldots,g_n\in G\setminus\{1\}$. There is a homomorphism
$$
 \varphi:G\longrightarrow\mathop{\ast }_{i\in I}A_i
 \qquad\text{such that}\qquad \varphi(g_j)\ne1\quad(1\le j\le n).
$$
Write each of the elements $\varphi(g_j)$ in reduced form. Altogether these words involve only finitely many factors. Let $J\subseteq I$ be the finite set of their indices. The retraction onto $\mathop{\ast }_{i\in J}A_i$ which kills the other factors fixes each $\varphi(g_j)$. By Lemma~\ref{lem:finite-free-product}, this finite free product embeds in $H_A$. Its image $K$ is finitely generated because $J$ is finite and $A$ is finitely generated. Composing the three maps gives a homomorphism $G\to K$, where $K\in\operatorname{Sub}_\omega(H_A)$, which is non-trivial on every $g_j$. This proves (ii). If (ii) holds, composing with $K\hookrightarrow H_A$ proves (iii). Finally, $H_A=A\ast A$ is itself $A$-free, so (iii) implies (i).
\end{proof}

The analogy between Theorems~1.1--1.3 and the corresponding results for fully residually free groups, together with the characterization of ordinary limit groups by full residual freeness, suggests the following definition. We use the topology of marked groups as in~\cite{CG}.

\begin{definition}
A finitely generated group $G$ is an \emph{$A$-limit group} if, for some marking $S$ of $G$, one has $(G,S)=\lim_i(G_i,S_i)$, where $G_i\in\operatorname{Sub}_{\omega}(H_A)$ and the ordered generating tuples $S_i$ have the same length as $S$.
\end{definition}

\begin{example}
\leavevmode
\begin{enumerate}
\item[$(\mathrm{i})$] Since $\F_2$ embeds in $H_A$, every ordinary limit group is an $A$-limit group. Indeed, choose non-identity elements $a,b,c$ in three distinct factors of $A\ast A\ast A\le H_A$. By normal form, $ab$ and $ac$ freely generate a free subgroup of rank two.
\item[$(\mathrm{ii})$] For $A=C_3$, the following are $A$-limit groups with torsion and hence are not ordinary limit groups:
$$
\begin{aligned}
 E_1&=\langle a,b,t_1\mid a^3=b^3=1,\ [t_1,ab]=1\rangle,\\
 E_2&=\langle a,b,t_1,t_2\mid a^3=b^3=1,\ [t_1,ab]=[t_2,at_1]=1\rangle .
\end{aligned}
$$
These are successive cyclic centralizer extensions as in Section~\ref{sec:bp}.
\item[$(\mathrm{iii})$] Let $A=\langle p,q,z\mid [p,q]=z,\ [p,z]=[q,z]=1\rangle$ be the integral Heisenberg group. It is finitely generated, torsion-free and equationally Noetherian. The free nilpotent group of rank three and class two,
$$
 N=\F(x_1,x_2,x_3)/\gamma_3(\F(x_1,x_2,x_3)),
$$
is an $A$-limit group. It is not residually free, since every nilpotent subgroup of a free group is cyclic, so every homomorphism to a free group kills $[N,N]$.

To see why $N$ is an $A$-limit group, it suffices, by the next theorem, to prove that it is fully residually $A$-free. In fact, the discriminating homomorphisms will have their images in the single factor $A$. For every $n\ge1$ define
$$
 \varphi_n:N\longrightarrow A,\qquad
 \varphi_n(x_1)=p,\quad \varphi_n(x_2)=q,\quad
 \varphi_n(x_3)=p^nq^{n^2}.
$$
These assignments give a homomorphism because $A$ is nilpotent of class two. Every $w\in N$ has a unique class-two normal form
$$
 w=x_1^{r_1}x_2^{r_2}x_3^{r_3}
 [x_1,x_2]^{s_{12}}[x_1,x_3]^{s_{13}}[x_2,x_3]^{s_{23}} .
$$
Suppose first that $(r_1,r_2,r_3)\ne(0,0,0)$. In $A/Z(A)\cong\Z^2$ the images of $p,q$ form a basis and all commutators vanish. The coordinates of the image of $\varphi_n(w)$ in this quotient are therefore
$$
                     (r_1+r_3n,\ r_2+r_3n^2).
$$
If $r_3=0$, this is the fixed non-zero vector $(r_1,r_2)$; if $r_3\ne0$, its first coordinate is non-zero for sufficiently large $n$. In either case the image in $A/Z(A)$ is eventually non-zero, so $\varphi_n(w)\ne1$ for all sufficiently large $n$.

Suppose now that $(r_1,r_2,r_3)=(0,0,0)$ and $w\ne1$. At least one of $s_{12},s_{13},s_{23}$ is non-zero. Since commutators are central in $A$ and $[p,q]=z$, we have
$$
 [p,p^nq^{n^2}]=z^{n^2},\qquad [q,p^nq^{n^2}]=z^{-n}.
$$
Substituting into the normal form gives
$$
                     \varphi_n(w)=z^{\,s_{12}+s_{13}n^2-s_{23}n}.
$$
The exponent is a non-zero polynomial, so it is non-zero for all sufficiently large $n$. As $z$ has infinite order, $\varphi_n(w)\ne1$ for all such $n$. Thus every non-identity element of $N$ survives eventually. For a finite set of non-identity elements choose a single $n$ larger than all their thresholds. This proves that $N$ is fully residually $A$, and hence is an $A$-limit group.
\end{enumerate}
\end{example}

\begin{theorem}\label{thm:marked}
For every finitely generated group $G$ the following are equivalent:
\begin{enumerate}
\item[$(\mathrm{i})$] $G$ is an $A$-limit group.
\item[$(\mathrm{ii})$] $G$ is fully residually $A$-free.
\item[$(\mathrm{iii})$] $G\models\operatorname{Th}_{\forall}(H_A)$.
\end{enumerate}
\end{theorem}

\begin{proof}
Let $G=\langle g_1,\ldots,g_n\rangle$, put $\F_n=\F(x_1,\ldots,x_n)$, and consider the epimorphism
$$
 \pi:\F_n\longrightarrow G,\qquad \pi(x_j)=g_j\quad(1\le j\le n).
$$
Write $N=\ker\pi$, so that $G\cong\F_n/N$. We use the following description of convergence of marked quotients. A word belongs to $\liminf_i N_i$ if it belongs to $N_i$ for all sufficiently large $i$. It belongs to $\limsup_i N_i$ if it belongs to $N_i$ for infinitely many $i$. Thus $\F_n/N_i$ converges to $\F_n/N$ with the indicated markings precisely when
$$
             N=\liminf_iN_i=\limsup_iN_i .
$$

\smallskip
\noindent $(\mathrm{i})\Rightarrow(\mathrm{ii})$.
Suppose $G$ is an $A$-limit group and choose $(g_1,\ldots,g_n)$ to be the marking in the definition. There are $n$-tuples
$$
 S_i=(s_1^{(i)},\ldots,s_n^{(i)})\in H_A^n
$$
such that $(K_i,S_i)\to(G,S)$, where $K_i=\langle S_i\rangle\le H_A$ and $S=(g_1,\ldots,g_n)$. Define $\varphi_i:\F_n\to H_A$ by $\varphi_i(x_j)=s_j^{(i)}$ and put $N_i=\ker\varphi_i$. By convergence, $N=\liminf_iN_i=\limsup_iN_i$.\\

\smallskip
\noindent\emph{Claim 1.} $N\subseteq N_i$ for all sufficiently large $i$.\\

Consider the system of equations
$$
 \Sigma=\{w(x_1,\ldots,x_n)=1:w\in N\}.
$$
Since $A$ is equationally Noetherian, so is $H_A=A\ast A$ by~\cite[Corollary~C]{GH}. There is therefore a finite subsystem $\Sigma_0\subseteq\Sigma$ such that
$$
                      V_{H_A}(\Sigma_0)=V_{H_A}(\Sigma),
$$
where $V_{H_A}$ denotes the set of solutions in $H_A^n$. Write
$$
                    \Sigma_0=\{w_1=1,\ldots,w_m=1\}.
$$
For each $j$, the word $w_j$ belongs to $N=\liminf_iN_i$, so there is an index after which $w_j$ belongs to every $N_i$. Since there are only finitely many $j$, we may choose one index $i_0$ such that
$$
   w_j(s_1^{(i)},\ldots,s_n^{(i)})=1
      \qquad(1\le j\le m,\ i\ge i_0).
$$
Thus $S_i$ is a solution of $\Sigma_0$ whenever $i\ge i_0$. By equality of the solution sets, $S_i$ is then a solution of $\Sigma$. This means that $\varphi_i(w)=1$ for \emph{every} $w\in N$ and every $i\ge i_0$, proving Claim~1.

For $i\ge i_0$ we consequently have a well-defined homomorphism
$$
 h_i:\F_n/N\longrightarrow H_A,\qquad h_i(wN)=\varphi_i(w).
$$
We regard $h_i$ as a homomorphism on $G$. Let $D=\{a_1,\ldots,a_k\}\subseteq G\setminus\{1\}$, and choose words $w_j\in\F_n$ representing $a_j$. Since $a_j=w_jN\ne1$, we have $w_j\notin N$. Now use the other equality, $N=\limsup_iN_i$. Each $w_j$ belongs to only finitely many $N_i$. The union of these finitely many finite sets of exceptional indices is finite. Hence there is $i_1\ge i_0$ such that $w_j\notin N_{i_1}$ for every $j$. For this single index,
$$
              h_{i_1}(a_j)=\varphi_{i_1}(w_j)\ne1
                    \qquad(1\le j\le k).
$$
This proves full residuality by Proposition~\ref{prop:targets}.

\smallskip
\noindent $(\mathrm{ii})\Rightarrow(\mathrm{i})$.
Suppose $G$ is fully residually $A$-free. Since a finitely generated group is countable, there are finite subsets
$$
 D_1\subseteq D_2\subseteq\cdots,\qquad
 G\setminus\{1\}=\bigcup_{i\ge1}D_i.
$$
For every $i$ choose a homomorphism $h_i:G\to H_A$ such that $h_i(g)\ne1$ for every $g\in D_i$. Define $\varphi_i=h_i\circ\pi:\F_n\to H_A$ and put $N_i=\ker\varphi_i$.\\

\smallskip
\noindent\emph{Claim 2.} $N=\liminf_iN_i=\limsup_iN_i$.\\

If $w\in N$, then $\pi(w)=1$, so $\varphi_i(w)=1$ for every $i$. In particular $w\in\liminf_iN_i$, proving $N\subseteq\liminf_iN_i$. Conversely, if $w\notin N$, put $g=\pi(w)\ne1$. Choose $i_0$ with $g\in D_{i_0}$. Since the sets are increasing, $g\in D_i$ for all $i\ge i_0$, and hence
$$
                   \varphi_i(w)=h_i(g)\ne1\qquad(i\ge i_0).
$$
Thus $w$ belongs to only finitely many $N_i$, so $w\notin\limsup_iN_i$. We obtain
$$
 N\subseteq\liminf_iN_i\subseteq\limsup_iN_i\subseteq N,
$$
proving Claim~2. The marked quotients $\F_n/N_i$ are precisely the finitely generated subgroups $h_i(G)$ of $H_A$, with the markings induced by the $x_j$. Their limit is $(G,S)$.

\smallskip
\noindent $(\mathrm{i})\Rightarrow(\mathrm{iii})$.
Suppose again that $(K_i,S_i)\to(G,S)$, with $K_i\in\operatorname{Sub}_{\omega}(H_A)$. Let $\mathcal G_n$ denote the space of marked groups whose marking is an ordered generating $n$-tuple. For a sentence $\varphi\in\operatorname{Th}_{\forall}(H_A)$ consider
$$
       \mathcal G_\varphi=\{(K,T)\in\mathcal G_n:K\models\varphi\}.
$$
This subset is closed. Indeed, if a universal sentence fails, there is a tuple witnessing the failure of its quantifier-free part. Write the entries of this tuple as words in the marking. The witness depends on only finitely many equations and inequations between these words, and each has the same truth value at all sufficiently close markings. The complement of $\mathcal G_\varphi$ is therefore open. Since $\varphi$ is universal and each $K_i$ is a subgroup of $H_A$, each $(K_i,S_i)$ belongs to $\mathcal G_\varphi$. Its limit $(G,S)$ also belongs to this closed set. This holds for every $\varphi\in\operatorname{Th}_{\forall}(H_A)$, proving (iii).

\smallskip
\noindent $(\mathrm{iii})\Rightarrow(\mathrm{i})$.
Suppose $G\models\operatorname{Th}_{\forall}(H_A)$. For each $i\ge1$, let $W_i=\{w\in\F_n:|w|\le i\}$, where length is taken in the free basis. Partition this finite set as
$$
 W_i=R_i\sqcup Q_i,\qquad R_i=W_i\cap N,\qquad Q_i=W_i\setminus N .
$$
Thus, for $w\in W_i$,
$$
 \begin{aligned}
 w\in R_i&\ \Longleftrightarrow\ w(g_1,\ldots,g_n)=1,\\
 w\in Q_i&\ \Longleftrightarrow\ w(g_1,\ldots,g_n)\ne1 .
 \end{aligned}
$$
Using variables $\bar y=(y_1,\ldots,y_n)$, form the finite system $\Sigma_i$ consisting of the equations $p(\bar y)=1$ for $p\in R_i$ and the inequations $q(\bar y)\ne1$ for $q\in Q_i$. By construction $(g_1,\ldots,g_n)$ solves this system in $G$.\\

\smallskip
\noindent\emph{Claim 3.} $\Sigma_i$ has a solution in $H_A$.\\

Suppose otherwise. Then the existential sentence
$$
 \exists\bar y\left(
 \bigwedge_{p\in R_i}p(\bar y)=1\ \land\
 \bigwedge_{q\in Q_i}q(\bar y)\ne1\right)
$$
is false in $H_A$. Its negation is the universal sentence
$$
 \forall\bar y\left(
 \bigwedge_{p\in R_i}p(\bar y)=1\ \longrightarrow\
 \bigvee_{q\in Q_i}q(\bar y)=1\right).
$$
This sentence would hold in $H_A$, hence also in $G$. Evaluating it at $(g_1,\ldots,g_n)$ gives a contradiction: all the equations on the left hold, whereas every word indexed by $Q_i$ is non-trivial at that tuple. This proves Claim~3.

Choose a solution $U_i=(u_1^{(i)},\ldots,u_n^{(i)})$ in $H_A^n$, put $K_i=\langle U_i\rangle\le H_A$, and let $\pi_i:\F_n\to K_i$ be given by $\pi_i(x_j)=u_j^{(i)}$. Put $N_i=\ker\pi_i$. The equations ensure that $R_i\subseteq N_i$. The inequations ensure that $Q_i\cap N_i=\varnothing$. Together these say exactly that
$$
                      N_i\cap W_i=R_i=N\cap W_i .
$$
To see explicitly that $N_i\to N$, fix $w\in\F_n$ and choose $i_0\ge|w|$. If $w\in N$, then for every $i\ge i_0$ we have $w\in N\cap W_i=N_i\cap W_i$. Thus $w\in\liminf_iN_i$. If $w\notin N$, then for every $i\ge i_0$ we have $w\in W_i$ but $w\notin N\cap W_i=N_i\cap W_i$. Hence $w\notin N_i$ for all such $i$, and $w\notin\limsup_iN_i$. We obtain $N=\liminf_iN_i=\limsup_iN_i$. Therefore $(K_i,U_i)\to(G,S)$, proving (i).
\end{proof}

Condition~(iii) gives an inclusion of universal theories. The next result characterizes the case in which equality holds for every non-abelian $A$-limit group.

\begin{theorem}\label{thm:universal-equality}
The following are equivalent:
\begin{enumerate}
\item[$(\mathrm{i})$] Every non-abelian $A$-limit group has the same universal theory as $H_A$.
\item[$(\mathrm{ii})$] $\operatorname{Th}_{\forall}(H_A)=\operatorname{Th}_{\forall}(\F_2)$.
\item[$(\mathrm{iii})$] $A$ is fully residually free.
\item[$(\mathrm{iv})$] Every $A$-limit group is an ordinary limit group.
\end{enumerate}
\end{theorem}

\begin{lemma}\label{lem:free-factors}
If $G_1$ and $G_2$ are fully residually free, then so is $G_1\ast G_2$.
\end{lemma}

\begin{proof}
Let $D$ be a finite subset of $(G_1\ast G_2)\setminus\{1\}$. Write the elements of $D$ in reduced free-product form. Let $D_1$ and $D_2$ be the sets of elements of $G_1$ and $G_2$, respectively, which occur as syllables in these words. Both sets are finite and neither contains the identity. Choose homomorphisms
$$
 \alpha_1:G_1\longrightarrow\F_2^{(1)},\qquad
 \alpha_2:G_2\longrightarrow\F_2^{(2)}
$$
such that $\alpha_1(g_1)\ne1$ for every $g_1\in D_1$ and $\alpha_2(g_2)\ne1$ for every $g_2\in D_2$. Here $\F_2^{(1)}$ and $\F_2^{(2)}$ are distinct copies of $\F_2$. The induced homomorphism is
$$
 \alpha_1\ast \alpha_2:G_1\ast G_2\longrightarrow
                      \F_2^{(1)}\ast \F_2^{(2)}\cong\F_4 .
$$
Each syllable of each element of $D$ has non-identity image, and syllables from different factors still belong to different factors in the target. Hence each image is a non-empty reduced word in $\F_4$. This single map to a free group preserves the non-triviality of every member of $D$, as required.
\end{proof}

\begin{proof}[Proof of Theorem~\ref{thm:universal-equality}]
$(\mathrm{i})\Rightarrow(\mathrm{ii})$. We have $\F_2\le H_A$. In particular, with any free basis as its marking, $\F_2$ is the limit of the constant sequence consisting of this marked subgroup of $H_A$. Thus $\F_2$ is a non-abelian $A$-limit group. Applying (i) to this particular group gives
$$
              \operatorname{Th}_{\forall}(\F_2)
                       =\operatorname{Th}_{\forall}(H_A).
$$

$(\mathrm{ii})\Rightarrow(\mathrm{iii})$. Since $A$ is a free factor of $H_A$, it satisfies every universal sentence true in $H_A$. By (ii) we obtain
$$
              A\models\operatorname{Th}_{\forall}(H_A)
                       =\operatorname{Th}_{\forall}(\F_2).
$$
Apply Theorem~\ref{thm:marked} with $\Z$ as the base group, so that $H_{\Z}=\F_2$. Since $A$ is finitely generated, the theorem gives that $A$ is fully residually free.

$(\mathrm{iii})\Rightarrow(\mathrm{ii})$. If $A$ is fully residually free, Lemma~\ref{lem:free-factors} shows that $H_A=A\ast A$ is fully residually free as well. It is finitely generated, so again Theorem~\ref{thm:marked} for the base $\Z$ shows that $H_A\models\operatorname{Th}_{\forall}(\F_2)$. Thus every universal sentence of $\F_2$ is true in $H_A$. Conversely, since $\F_2\le H_A$, every universal sentence of $H_A$ is true in $\F_2$. These are the two inclusions in (ii).

$(\mathrm{ii})\Rightarrow(\mathrm{i})$. Let $G$ be a non-abelian $A$-limit group. Theorem~\ref{thm:marked} and (ii) give
$$
           G\models\operatorname{Th}_{\forall}(H_A)
                    =\operatorname{Th}_{\forall}(\F_2).
$$
It follows that $G$ is an ordinary limit group. We recall why non-abelianity gives equality of universal theories here. Take $a,b\in G$ with $[a,b]\ne1$ and choose a homomorphism to a free group preserving this commutator. The two images generate a non-abelian two-generator free subgroup, and form a basis of that subgroup. A relation on $a,b$ would therefore give a relation on the two basis elements. Thus $a,b$ freely generate a copy of $\F_2$ in $G$. Every universal sentence true in $G$ also holds in this subgroup. We now have
$$
        \operatorname{Th}_{\forall}(G)=\operatorname{Th}_{\forall}(\F_2)
                    =\operatorname{Th}_{\forall}(H_A).
$$

$(\mathrm{ii})\Rightarrow(\mathrm{iv})$. For any finitely generated group $G$, the equivalences can be written as follows:
$$
 \begin{aligned}
 G\text{ is an }A\text{-limit group}
    &\ \Longleftrightarrow\ G\models\operatorname{Th}_{\forall}(H_A)\\
    &\ \Longleftrightarrow\ G\models\operatorname{Th}_{\forall}(\F_2)\\
    &\ \Longleftrightarrow\ G\text{ is an ordinary limit group}.
 \end{aligned}
$$
The first and last steps are the two applications of Theorem~\ref{thm:marked}; the middle step is (ii).

$(\mathrm{iv})\Rightarrow(\mathrm{ii})$. Certainly $H_A$ is an $A$-limit group, by taking a constant marked sequence. By (iv) it is an ordinary limit group, so $H_A\models\operatorname{Th}_{\forall}(\F_2)$. On the other hand $\F_2\le H_A$, so $\F_2\models\operatorname{Th}_{\forall}(H_A)$. This proves the asserted equality.
\end{proof}

\begin{corollary}
Every non-abelian $A$-limit group is universally equivalent to $H_A$ if and only if either $A\cong\Z^r$ for some $r\ge1$ or $A$ is a non-abelian ordinary limit group.
\end{corollary}

\begin{proof}
Apply Theorem~\ref{thm:universal-equality}(iii). A finitely generated abelian fully residually free group is torsion-free and hence free abelian. Conversely, every finitely generated free abelian group is fully residually cyclic.
\end{proof}

\section{The big-powers property and extensions of centralizers}\label{sec:bp}

In this section we construct inductively two classes of $A$-limit groups.

\begin{definition}\label{def:bp}
An element $v$ of a group $G$ has the \emph{big-powers property} (BP-property) if, for every $k\ge1$ and every fixed $g_0,\ldots,g_k\in G$ with $g_i\notin C_G(v)$ for $0<i<k$, there is an integer $N\ge1$ such that
$$
 g_0v^{n_1}g_1v^{n_2}\cdots g_{k-1}v^{n_k}g_k\ne1
 \qquad (|n_1|,\ldots,|n_k|\ge N).
$$
The end coefficients are arbitrary. In particular, taking $k=1$ and $g_0=g_1=1$ shows that $v$ has infinite order.
\end{definition}

For an element $v$ of infinite order one can equivalently test only tuples in which \emph{all} coefficients lie outside $C=C_G(v)$. To see this, first suppose $C=G$. The single-power case of Definition~\ref{def:bp} follows from infinite order, and there are no admissible interior coefficients. If $[G:C]=2$, take $h\notin C$. Since $C$ is normal, $h^{-1}vh$ commutes with $v$, so
$$
 h^{-1}v^nh\,v^n h^{-1}v^nh\,v^{-n}h^{-1}v^{-2n}h=1
$$
for every $n$. Thus even the test with all coefficients outside $C$ fails. Finally, if $[G:C]\ge3$, choose $h$ outside the two right cosets $Cg_0^{-1}$ and $Cg_k$. Conjugating the word by $h$ on the left and $h^{-1}$ on the right makes both end coefficients lie outside $C$ and leaves the interior ones unchanged. This proves the equivalence.

\begin{lemma}\label{lem:malnormal}
Suppose $v\in G$ has the BP-property and $C_G(u)=\langle v\rangle$ for some $u\in G$. Then $\langle v\rangle$ is malnormal in $G$.
\end{lemma}

\begin{proof}
Since $u$ belongs to its own centralizer, $u=v^t$ for some integer $t$. It follows that
$$
                 \langle v\rangle\le C_G(v)\le C_G(u)=\langle v\rangle.
$$
Let $g\notin\langle v\rangle$. If $g^{-1}\langle v\rangle g$ and $\langle v\rangle$ had a non-trivial intersection, we could write $g^{-1}v^pg=v^q$ for some non-zero integers $p,q$. Raising to the $n$th power and moving $v^{qn}$ to the other side gives
$$
                        v^{-qn}g^{-1}v^{pn}g=1
                           \qquad(n\ge1).
$$
But $g^{-1}\notin C_G(v)=\langle v\rangle$, and both $|qn|$ and $|pn|$ grow without bound. Taking $n$ sufficiently large contradicts the BP-property. Thus the intersection is trivial for every such $g$, as required.
\end{proof}

\begin{lemma}\label{lem:axis}
Let $K$ be a group without involutions acting without inversion on a simplicial tree $T$. Suppose every line in $T$ contains a vertex at which the stabilizers of the two incident edges of the line intersect trivially. For every hyperbolic $x\in K$, the centralizer $C_K(x)$ is infinite cyclic and its generator has the BP-property.
\end{lemma}

\begin{proof}
Let $L$ be the axis of $x$. By hypothesis there are two adjacent edges on $L$ whose stabilizers intersect trivially. Any element fixing $L$ pointwise belongs to both stabilizers and is therefore trivial. It follows that restriction to $L$ gives an injective homomorphism
$$
                 \operatorname{Stab}_K(L)\longrightarrow\operatorname{Isom}(L).
$$
An isometry of a simplicial line is a translation or a reflection. A reflection has order two, and injectivity would give an involution in $K$. Thus the image consists entirely of translations. The group of translations of a simplicial line is infinite cyclic, and our image contains the non-trivial translation induced by $x$. Consequently $\operatorname{Stab}_K(L)$ is infinite cyclic. Choose a generator $v$ which translates in the direction of $x$.

If an element commutes with $x$, it preserves the axis of $x$. This gives $C_K(x)\subseteq\operatorname{Stab}_K(L)=\langle v\rangle$. Conversely, $x$ belongs to this cyclic stabilizer, so $v$ commutes with $x$. We have proved
$$
                C_K(x)=\operatorname{Stab}_K(L)=\langle v\rangle.
$$
The same reasoning applied to $v$, whose axis is also $L$, gives $C_K(v)=\langle v\rangle$.

Now suppose $h\in K\setminus\langle v\rangle$. Then $hL\ne L$. We first show that $L\cap hL$ is finite. If it were infinite, the two lines would have a common ray. The line $hL$ is the axis of $hvh^{-1}$, and $hvh^{-1}$ has the same translation length $d$ as $v$. Choose $\delta\in\{1,-1\}$ so that $hvh^{-1}$ and $v^\delta$ have the same direction on the common ray. Sufficiently far along that ray, both move a vertex to the same vertex at distance $d$. Thus $v^{-\delta}hvh^{-1}$ fixes a tail of the common ray pointwise. A sufficiently far translate by a power of $v$ of our two adjacent edges in $L$ lies in this tail. The stabilizers of the translated edges still have trivial intersection. Hence $v^{-\delta}hvh^{-1}=1$. But then $hvh^{-1}=v^\delta$, so their axes $hL$ and $L$ are equal. This contradiction proves that $L\cap hL$ is finite.

Fix a vertex $p\in L$ and orient $L$ in the direction of translation by $v$. For a positive integer $R$, let $a,b\in L$ be the vertices at distance $R$ from $p$ in the negative and positive directions, respectively. Remove the segment $[a,b]$ from $T$. Denote by $T_a^-$ the component containing the open ray $(-\infty,a)$ of $L$, and by $T_b^+$ the component containing $(b,+\infty)$.\\

\smallskip
\noindent\emph{Claim 1.} For all sufficiently large $n\ge1$,
$$
 v^n(T\setminus T_a^-)\subseteq T_b^+,\qquad
 v^{-n}(T\setminus T_b^+)\subseteq T_a^- .
$$

Take $n$ such that $nd>2R$. If $c$ is a vertex of $T\setminus T_a^-$, let $q$ be its projection onto $L$, that is, the unique nearest vertex of $L$. If $q$ were strictly to the left of $a$, the path from $c$ to $q$ would avoid $[a,b]$, and $c$ would belong to $T_a^-$. Thus $q$ is at $a$ or to its right. Since $v$ preserves $L$, the projection of $v^nc$ onto $L$ is $v^nq$. This lies strictly to the right of $b$, because $d(a,b)=2R<nd$. Hence $v^nc\in T_b^+$. Reversing the orientation and using $v^{-n}$ proves the second inclusion.

For $h\notin\langle v\rangle$, make the same cuts on $hL$ at $ha$ and $hb$, orienting $hL$ by transport of the orientation of $L$. The corresponding components satisfy
$$
                    T_{ha}^-=hT_a^-,\qquad T_{hb}^+=hT_b^+ .
$$

\smallskip
\noindent\emph{Claim 2.} For fixed $h\notin\langle v\rangle$ and sufficiently large $R$, the four subtrees $T_a^-,T_b^+,T_{ha}^-,T_{hb}^+$ are pairwise disjoint.\\

There are two configurations. If $L\cap hL$ is non-empty, it is a finite segment, possibly a single vertex. Choose $R$ so large that the whole segment lies strictly between $a$ and $b$ on $L$ and strictly between $ha$ and $hb$ on $hL$. The four rays beyond the cuts then go out on four separate branches. The path between points on any two of the rays passes through their cuts, so their outward components are disjoint. If $L\cap hL$ is empty, there is a unique shortest segment joining the two lines. Choose $R$ so that its endpoint on each line is strictly between the two cuts on that line. Again the path between any two outward rays must pass through their cuts. The figures show the two configurations; in the first figure the orientation on the lower branches is one of the two possibilities.

\begin{center}
\setlength{\unitlength}{0.88pt}
\begin{picture}(280,88)
\put(18,70){\line(2,-1){78}}\put(18,4){\line(2,1){54}}
\put(72,31){\line(1,0){24}}\put(96,31){\line(1,0){73}}
\put(169,31){\line(2,1){78}}\put(169,31){\line(2,-1){54}}
\put(223,4){\line(1,0){24}}
\put(66,46){\circle*{3}}\put(51,20.5){\circle*{3}}
\put(199,46){\circle*{3}}\put(193,19){\circle*{3}}\put(131,31){\circle*{3}}
\put(66,52){\scriptsize $a$}\put(48,7){\scriptsize $ha$}
\put(197,52){\scriptsize $b$}\put(191,6){\scriptsize $hb$}\put(129,18){\scriptsize $p$}
\put(12,75){\scriptsize $T_a^-$}\put(0,4){\scriptsize $T_{ha}^-$}
\put(230,75){\scriptsize $T_b^+$}\put(249,3){\scriptsize $T_{hb}^+$}
\end{picture}

\smallskip
\setlength{\unitlength}{0.88pt}
\begin{picture}(280,80)
\put(18,54){\line(1,0){226}}\put(18,19){\line(1,0){226}}
\put(131,19){\line(0,1){35}}
\put(64,54){\circle*{3}}\put(198,54){\circle*{3}}
\put(64,19){\circle*{3}}\put(198,19){\circle*{3}}
\put(61,60){\scriptsize $a$}\put(195,60){\scriptsize $b$}
\put(59,6){\scriptsize $ha$}\put(193,6){\scriptsize $hb$}
\put(14,60){\scriptsize $T_a^-$}\put(225,60){\scriptsize $T_b^+$}
\put(12,6){\scriptsize $T_{ha}^-$}\put(221,6){\scriptsize $T_{hb}^+$}
\put(251,51){\scriptsize $L$}\put(251,16){\scriptsize $hL$}
\end{picture}
\end{center}

\noindent\emph{Claim 3.} If $h\in\langle v\rangle$, then for sufficiently large $R$,
$$
              T_a^-\cap T_{hb}^+=\varnothing,\qquad
              T_{ha}^-\cap T_b^+=\varnothing .
$$

Indeed, $h$ acts on $L$ as a translation of fixed length. Taking $2R$ larger than that length puts $a$ strictly to the left of $hb$ and $ha$ strictly to the left of $b$. The outward components in each indicated pair point in opposite directions, proving the claim.

We can now prove the BP-property. Fix coefficients $h_0,\ldots,h_k$ with $h_i\notin\langle v\rangle$ for $0<i<k$. Write the exponents as $n_i\varepsilon_i$ with $n_i>0$ and $\varepsilon_i\in\{1,-1\}$. Suppose, to the contrary, that for every $N$ we could choose all $n_i\ge N$ with
$$
             h_0v^{n_1\varepsilon_1}h_1\cdots
                    h_{k-1}v^{n_k\varepsilon_k}h_k=1 .
$$
For brevity write $T_R^{+1}=T_b^+$ and $T_R^{-1}=T_a^-$. By Claim~2, for every interior coefficient $h_i$ we may choose $R$ large enough that
$$
           T_R^{+1},\quad T_R^{-1},\quad h_iT_R^{+1},\quad h_iT_R^{-1}
$$
are pairwise disjoint. Since there are only finitely many $h_i$, one $R$ works for all of them. For an end coefficient in $\langle v\rangle$, Claim~3 gives the disjointness for opposite signs. Increase $R$ further so that the projections of the two fixed vertices $h_kp$ and $h_0^{-1}p$ lie between $a$ and $b$. In particular, for either choice of the signs,
$$
                  h_kp\notin T_R^{-\varepsilon_k},
                 \qquad h_0^{-1}p\notin T_R^{\varepsilon_1}.
$$
Choose $N$ with $Nd>2R$. By Claim~1, for $n\ge N$,
$$
             v^{n\varepsilon}(T\setminus T_R^{-\varepsilon})
                         \subseteq T_R^\varepsilon
                     \qquad(\varepsilon=\pm1).
$$
Apply the alleged identity to $p$, reading its factors from right to left. The first step gives
$$
                   v^{n_k\varepsilon_k}h_kp\in T_R^{\varepsilon_k}.
$$
When $k\ge2$, applying $h_{k-1}$ sends this vertex into $h_{k-1}T_R^{\varepsilon_k}$, which is disjoint from $T_R^{-\varepsilon_{k-1}}$. We can therefore apply Claim~1 again to obtain
$$
 v^{n_{k-1}\varepsilon_{k-1}}h_{k-1}v^{n_k\varepsilon_k}h_kp
       \in T_R^{\varepsilon_{k-1}}.
$$
To see precisely how this continues, put $y_k=v^{n_k\varepsilon_k}h_kp$ and $y_i=v^{n_i\varepsilon_i}h_i y_{i+1}$ for $i=k-1,\ldots,1$. If $y_{i+1}\in T_R^{\varepsilon_{i+1}}$, then
$$
 h_i y_{i+1}\in h_iT_R^{\varepsilon_{i+1}}
       \subseteq T\setminus T_R^{-\varepsilon_i},
 \qquad y_i\in T_R^{\varepsilon_i}.
$$
It follows that $y_1\in T_R^{\varepsilon_1}$, including when $k=1$. The image of $p$ under the entire word is consequently $h_0y_1\in h_0T_R^{\varepsilon_1}$. But $h_0^{-1}p\notin T_R^{\varepsilon_1}$, so $p\notin h_0T_R^{\varepsilon_1}$. The word moves $p$ and cannot be the identity. This proves the BP-property of $v$.
\end{proof}

\begin{corollary}\label{cor:free-axis}
Let $B\ne1$ be a group without involutions. If $u\in B\ast B$ is hyperbolic in its Bass--Serre tree, then $C_{B\ast B}(u)=\langle v\rangle$ for some $v$ with the BP-property.
\end{corollary}

\begin{proof}
Edge stabilizers are trivial, and every finite-order element of a free product is conjugate into a factor. Apply Lemma~\ref{lem:axis}.
\end{proof}

\begin{proposition}\label{prop:next-axis}
Let $B$ be a group without involutions, let $C=\langle c\rangle$ be an infinite cyclic malnormal subgroup of $B$, and put
$$
 D=B\ast _{C}(C\times\Z^m),\qquad \Z^m=\langle t_1,\ldots,t_m\rangle,\quad m\ge1.
$$
For $h\in B\setminus C$, the element $v=ht_1$ is hyperbolic, $C_D(v)=\langle v\rangle$, and $v$ has the BP-property. More generally, every hyperbolic element of $D$ has a cyclic malnormal centralizer generated by an element with the BP-property.
\end{proposition}

\begin{proof}
The word $v=ht_1$ has one syllable from $B\setminus C$ and one from $(C\times\Z^m)\setminus C$. It is cyclically reduced of length two. It therefore acts hyperbolically on the Bass--Serre tree of $D$ with translation length two.

The vertices of this tree are of two types, the cosets of $B$ and the cosets of $C\times\Z^m$. Its edges are cosets of $C$, and the edge $dC$ joins $dB$ to $d(C\times\Z^m)$. In particular, the two types alternate along every line. Consider a vertex of type $B$ on such a line. After conjugation we may take it to be the vertex $B$. The two edges of the line incident to $B$ are $b_1C$ and $b_2C$ for some $b_1,b_2\in B$, with $b_1C\ne b_2C$. Their stabilizers are
$$
                      b_1Cb_1^{-1}\quad\text{and}\quad b_2Cb_2^{-1}.
$$
These have trivial intersection. Indeed, conjugating the intersection by $b_1^{-1}$ gives $C\cap (b_1^{-1}b_2)C(b_1^{-1}b_2)^{-1}$, and $b_1^{-1}b_2\notin C$ because the cosets are distinct. The assertion follows from malnormality of $C$ in $B$. Furthermore, $D$ has no involutions: a finite-order element fixes a vertex and hence lies in a conjugate of a vertex group, and neither vertex group has an involution.

We may now apply Lemma~\ref{lem:axis} to the axis of $v$. Its stabilizer is cyclic and a generator has the BP-property. In this particular case $v$ itself generates the stabilizer. Indeed, the group action preserves vertex types, so any element translating along the axis has even translation length. The length of $v$ is two, the smallest possible positive length. It follows that $C_D(v)=\langle v\rangle$ and $v$ has the BP-property. Finally, for an arbitrary hyperbolic $x\in D$, the same edge-stabilizer argument applies to its axis. Lemma~\ref{lem:axis} gives $C_D(x)=\langle v'\rangle$ with $v'$ having the BP-property, and Lemma~\ref{lem:malnormal} shows that this centralizer is malnormal.
\end{proof}

\begin{corollary}\label{cor:iterated}
Let $E_0=B\ast B$, where $B\ne1$ has no involutions, and let $v_0$ generate the centralizer of a hyperbolic element of $E_0$. Given $E_i$ and $v_i$, choose $m_{i+1}\ge1$ and $h_{i+1}\in E_i\setminus\langle v_i\rangle$. Set
$$
\begin{aligned}
 E_{i+1}&=E_i \ast _{\langle v_i\rangle}
     (\langle v_i\rangle\times\Z^{m_{i+1}}),\\
 v_{i+1}&=h_{i+1}t_{i+1,1},
\end{aligned}
$$
where $t_{i+1,1},\ldots,t_{i+1,m_{i+1}}$ is a basis of the new free abelian factor. Then $v_{i+1}$ is hyperbolic, has the BP-property, and generates its malnormal centralizer in $E_{i+1}$.
\end{corollary}

\begin{proof}
At stage zero, Corollary~\ref{cor:free-axis} gives the BP-property of $v_0$, and Lemma~\ref{lem:malnormal} gives the malnormality of $\langle v_0\rangle$. Thus we may form the first extension
$$
 E_1=E_0 \ast _{\langle v_0\rangle}
                  (\langle v_0\rangle\times\Z^{m_1}).
$$
Suppose at stage $i$ that $C_{E_i}(v_i)=\langle v_i\rangle$ is infinite cyclic and malnormal. Apply Proposition~\ref{prop:next-axis} with $B=E_i$, $C=\langle v_i\rangle$ and $h=h_{i+1}$. It gives precisely that $v_{i+1}=h_{i+1}t_{i+1,1}$ is hyperbolic in the new splitting, has the BP-property, and generates its malnormal centralizer in $E_{i+1}$. This supplies the induction hypothesis for the next step.
\end{proof}

Write $\mathcal R_A$ for the class of non-trivial finitely generated fully residually $A$ groups, and put
$$
 \mathcal T_A^{(0)}=\{B\ast B:B\in\mathcal R_A\}.
$$
Given $\mathcal T_A^{(i)}$, let $\mathcal T_A^{(i+1)}$ consist of the groups
$$
 G\ast _{\langle v\rangle}(\langle v\rangle\times\Z^m),
$$
where $G\in\mathcal T_A^{(i)}$, $m\ge1$, $v$ has the BP-property, and $C_G(v)=\langle v\rangle$. The preceding corollary shows that suitable elements exist: starting with a generator of a hyperbolic centralizer in $B\ast B$, one can take $v_{i+1}=h_{i+1}t_{i+1,1}$ at the next stage. Consequently $\mathcal T_A^{(i)}$ is non-empty for every $i$. Set $\TA=\bigcup_{i\ge0}\mathcal T_A^{(i)}$.

\begin{theorem}\label{thm:cyclic-step}
Let $v\in G$ have the BP-property and satisfy $C_G(v)=\langle v\rangle$. For $m\ge1$, the group $E=G\ast _{\langle v\rangle}(\langle v\rangle\times\Z^m)$ is fully residually $G$.
\end{theorem}

\begin{proof}
Let $t_1,\ldots,t_m$ be a basis of the free abelian group $\Z^m$, and let $W$ be a finite subset of $E\setminus\{1\}$. For each $w\in W\setminus G$, the normal form in the amalgamated product gives an expression
$$
                  w=g_0a_1g_1a_2\cdots g_{k-1}a_kg_k,
$$
where $k\ge1$, $g_0,g_k\in G$, and
$$
 g_1,\ldots,g_{k-1}\in G\setminus\langle v\rangle,\qquad
 a_1,\ldots,a_k\in(\langle v\rangle\times\Z^m)\setminus\langle v\rangle.
$$
For $1\le j\le k$ write
$$
       a_j=v^{r_j}t_1^{q_{j1}}\cdots t_m^{q_{jm}},\qquad
       q_j=(q_{j1},\ldots,q_{jm})\in\Z^m .
$$
The vector $q_j$ is non-zero, because $a_j$ lies outside the amalgamated subgroup. Let $Q(W)$ denote the set of all such vectors for all the chosen words. It is finite because $W$ is finite and every normal form has finitely many syllables.

Choose a homomorphism $\lambda:\Z^m\to\Z$ with $\lambda(q)\ne0$ for every $q\in Q(W)$. Such a homomorphism exists because $\Z^m$ is fully residually $\Z$ and $0\notin Q(W)$. Explicitly, the polynomial $q_1+q_2s+\cdots+q_ms^{m-1}$ is non-zero for each $q\in Q(W)$. Choose an integer $s$ outside the finite union of their sets of roots and evaluate at that $s$.

For each $n\ge1$ define a retraction $\varphi_n:E\to G$ by the assignments
$$
 \varphi_n|_G=\operatorname{id}_G,\qquad
 \varphi_n(t_i)=v^{n\lambda(e_i)}\quad(1\le i\le m),
$$
where $e_i$ is the standard basis vector with $1$ in the $i$th position. To check that $\varphi_n$ is well defined, observe that all the images of the $t_i$ are powers of $v$. Therefore the relations $[t_i,t_j]=1$ and $[v,t_i]=1$ are preserved, and the maps on the two vertex groups agree on $\langle v\rangle$. For each abelian syllable, linearity of $\lambda$ now gives
$$
 \varphi_n(a_j)=v^{\,r_j+n\sum_i q_{ji}\lambda(e_i)}
               =v^{\,r_j+n\lambda(q_j)} .
$$
Consequently
$$
 \varphi_n(w)=g_0v^{r_1+n\lambda(q_1)}g_1v^{r_2+n\lambda(q_2)}
                      \cdots g_{k-1}v^{r_k+n\lambda(q_k)}g_k .
$$
All $\lambda(q_j)$ are non-zero. Thus, as $n$ increases, the absolute value of each exponent eventually exceeds the bound in the BP-property for the fixed coefficients $g_0,\ldots,g_k$. The interior coefficients lie outside $\langle v\rangle=C_G(v)$, so there is an integer $N_w$ such that $\varphi_n(w)\ne1$ for every $n\ge N_w$. If $w\in W\cap G$, then $\varphi_n(w)=w\ne1$ for every $n$, so take $N_w=1$. For non-empty $W$, set
$$
                        N=\max\{N_w:w\in W\}.
$$
Then $n\ge N$ implies $\varphi_n(w)\ne1$ for every $w\in W$. This proves that $E$ is fully residually $G$.
\end{proof}

\begin{corollary}\label{cor:cyclic-residual}
Every member of $\TA$ is fully residually $A$-free.
\end{corollary}

\begin{proof}
We proceed by induction on $i$. Let $E\in\mathcal T_A^{(0)}$. Then $E=B\ast B$ for some $B\in\mathcal R_A$. Write
$$
                             E=B_1\ast B_2,
$$
where $B_1$ and $B_2$ are two copies of $B$. Let $W\subseteq E\setminus\{1\}$ be finite. Write each element of $W$ in reduced free-product form. Let $W_1$ consist of all syllables belonging to $B_1$ that occur in these expressions, and define $W_2$ similarly. The two sets are finite and consist entirely of non-identity elements.

Let $A_1,A_2$ be the two copies of $A$ in $H_A$. Since $B_1$ and $B_2$ are fully residually $A$, there are homomorphisms
$$
        \alpha_1:B_1\longrightarrow A_1,\qquad
        \alpha_2:B_2\longrightarrow A_2
$$
with $\alpha_1(x)\ne1$ for every $x\in W_1$ and $\alpha_2(y)\ne1$ for every $y\in W_2$. Consider the induced map
$$
             \alpha=\alpha_1\ast \alpha_2:B_1\ast B_2\longrightarrow A_1\ast A_2 .
$$
For $w\in W$, no syllable in its reduced form is killed, and successive syllables still lie in distinct factors. Hence the image is reduced and non-empty, so $\alpha(w)\ne1$. This proves the assertion at stage zero.

Suppose now that every member of $\mathcal T_A^{(i)}$ is fully residually $A$-free, and let $E\in\mathcal T_A^{(i+1)}$. By definition,
$$
            E=G\ast _{\langle v\rangle}(\langle v\rangle\times\Z^m)
$$
for some $G\in\mathcal T_A^{(i)}$, where $m\ge1$, $v$ has the BP-property, and $C_G(v)=\langle v\rangle$. Theorem~\ref{thm:cyclic-step} shows that $E$ is fully residually $G$. Thus, given a finite set $W\subseteq E\setminus\{1\}$, we may choose $\rho:E\to G$ such that $\rho(W)\subseteq G\setminus\{1\}$. The set $\rho(W)$ is finite. By the induction hypothesis, there is a homomorphism $\beta:G\to H_A$ that kills no member of $\rho(W)$. Then $\beta\circ\rho:E\to H_A$ is non-trivial on every element of $W$. This proves the assertion at stage $i+1$, completing the induction.
\end{proof}

\begin{corollary}\label{cor:sub-limits}
Every finitely generated member of $\TA$ is an $A$-limit group. More generally, every finitely generated subgroup of a member of $\TA$ is an $A$-limit group.
\end{corollary}

\begin{proof}
Let $K$ be a finitely generated subgroup of some $E\in\TA$, and let $W\subseteq K\setminus\{1\}$ be finite. By Corollary~\ref{cor:cyclic-residual}, there is a homomorphism $E\to H_A$ non-trivial on every element of $W$. Its restriction to $K$ has the same property. Thus $K$ is fully residually $A$-free, and Theorem~\ref{thm:marked} shows that $K$ is an $A$-limit group.
\end{proof}

Denote by $\operatorname{Lim}_A$ the class of $A$-limit groups and by $\operatorname{Sub}_{\omega}(\TA)$ the class of finitely generated subgroups of members of $\TA$, up to isomorphism.\\

{\bf Problem} (BP-centralizer embedding conjecture): We have
$$
\operatorname{Lim}_A=\operatorname{Sub}_{\omega}(\TA).
$$

For $A=\Z$ this is the classical embedding theorem of Kharlampovich and Myasnikov, as we now explain. The same conclusion then holds when $A$ is a non-trivial ordinary limit group: Theorem~\ref{thm:universal-equality} identifies the two classes of limit groups, and $\mathcal T_{\Z}^{\ast }\subseteq\TA$ because $\Z$ embeds in $A$.
\begin{lemma}\label{lem:ordinary-bp}
Suppose $B$ is an ordinary limit group and $1\ne u\in B$ satisfies $C_B(u)=\langle v\rangle$. Then $v$ has the BP-property.
\end{lemma}

\begin{proof}
Since $u\in C_B(u)=\langle v\rangle$, any element centralizing $v$ also centralizes $u$. It follows that
$$
                \langle v\rangle\subseteq C_B(v)
                   \subseteq C_B(u)=\langle v\rangle ,
$$
so $C_B(v)=\langle v\rangle$. Since $u\ne1$ and ordinary limit groups are torsion-free, $v$ has infinite order.

Let $g_0,\ldots,g_k\in B\setminus\langle v\rangle$. Then every commutator $[v,g_i]$ is non-trivial. As $B$ is fully residually free, there is a single homomorphism $\varphi:B\to\F_2$ such that
$$
            \varphi(v)\ne1,\qquad
            \varphi([v,g_i])\ne1\quad(0\le i\le k).
$$
In particular $\varphi(g_i)$ does not commute with $\varphi(v)$ for any $i$. By Baumslag's big-powers argument for free groups (see~\cite[discussion following Lemma~2.4]{Fine}), we have
$$
 \varphi(g_0)\varphi(v)^{n_1}\varphi(g_1)\cdots
       \varphi(g_{k-1})\varphi(v)^{n_k}\varphi(g_k)\ne1
$$
for all sufficiently large $|n_1|,\ldots,|n_k|$. The left-hand side is the image under $\varphi$ of the word in $B$, so the same exponents give
$$
           g_0v^{n_1}g_1\cdots g_{k-1}v^{n_k}g_k\ne1 .
$$
The free-group step can also be seen by applying the proof of Lemma~\ref{lem:axis} to the Cayley graph of $\F_2$: writing $\varphi(v)$ as a non-zero power of the generator of its axis stabilizer multiplies all exponents by a fixed non-zero integer. This proves the property in the formulation with all coefficients outside the centralizer. By the observation following Definition~\ref{def:bp}, this is equivalent to the formulation with arbitrary end coefficients.
\end{proof}

\begin{theorem}[Kharlampovich--Myasnikov]\label{thm:km-case}
$\operatorname{Sub}_{\omega}(\mathcal T_{\Z}^{\ast })=\operatorname{Lim}_{\Z}$.
\end{theorem}

\begin{proof}
Here $H_A=\F_2$. The embedding theorem~\cite[Theorem~4]{KM98}, in its finite centralizer-extension form~\cite[Theorem~4.2]{CG}, embeds every ordinary limit group in a finite iterated extension of centralizers of a non-abelian free group. One may start with $\F_2$, taking this free group in the Lyndon completion in~\cite{KM98}. As Wilton explains in~\cite[Section~1, Remark~1.14 in the arXiv version, p.~11]{Wilton}, the extended centralizers can be chosen cyclic: a non-cyclic centralizer is conjugate to an earlier enlarged abelian factor, so a further enlargement can be made at that earlier step. Each intermediate group is an ordinary limit group, and Lemma~\ref{lem:ordinary-bp} supplies the BP-property at each cyclic step. Thus the ambient group belongs to $\mathcal T_{\Z}^{\ast }$. The reverse inclusion is Corollary~\ref{cor:sub-limits}.
\end{proof}

\begin{definition}\label{def:weak-bp}
Let $u\in G$ and put $C=C_G(u)$. We say that $u$ has the \emph{weak BP-property} if for every $k\ge1$ and fixed coefficients $g_0,\ldots,g_k\in G$ with $g_i\in G\setminus C$ for $0<i<k$, we have
$$
 g_0u^{n_1}g_1\cdots g_{k-1}u^{n_k}g_k\ne1
$$
for all sufficiently large $|n_1|,\ldots,|n_k|$. The word condition is the one in Definition~\ref{def:bp}. The term \emph{weak} refers to the hypothesis in the extension construction: we allow the full centralizer $C$ to be non-cyclic.
\end{definition}

\begin{theorem}\label{thm:full-step}
Suppose that $C=C_G(u)$ is abelian and that $u$ has the weak BP-property. Then, for every $m\ge1$, the group $E=G\ast _{C}(C\times\Z^m)$ is fully residually $G$.
\end{theorem}

\begin{proof}
Write $t_1,\ldots,t_m$ for the generators of the new free abelian factor, so that
$$
 \Z^m=\langle t_1,\ldots,t_m\mid [t_i,t_j]=1\ (1\le i,j\le m)\rangle .
$$
For each positive integer $n$, define $\varphi_n:E\to G$ by
$$
            \varphi_n|_G=\operatorname{id}_G,\qquad
            \varphi_n(t_i)=u^{n^i}\quad(1\le i\le m).
$$
The images of $t_1,\ldots,t_m$ commute with each other. Every element of $C=C_G(u)$ commutes with $u$, hence with each $u^{n^i}$. Thus these assignments define a homomorphism on $C\times\Z^m$ agreeing on $C$ with the identity of $G$. This defines the required retraction on the amalgamated product.

We prove that, for every $w\in E\setminus\{1\}$, there is an integer $N_w\ge1$ such that $\varphi_n(w)\ne1$ for all $n\ge N_w$. For $\mathbf{q}=(q_1,\ldots,q_m)\in\Z^m$ write
$$
         t^{\mathbf{q}}=t_1^{q_1}\cdots t_m^{q_m},\qquad
         P_{\mathbf{q}}(n)=q_1n+q_2n^2+\cdots+q_mn^m.
$$
Then $\varphi_n(t^{\mathbf{q}})=u^{P_{\mathbf{q}}(n)}$. If $\mathbf{q}\ne0$, the highest non-zero coordinate is the leading coefficient of a polynomial of positive degree, so $|P_{\mathbf{q}}(n)|\to\infty$ as $n\to\infty$.\\

\smallskip
\noindent\emph{Case 1.} Suppose $w$ is conjugate to some element $g$ of $G$. Since $w\ne1$, we have $g\ne1$. Its image under every $\varphi_n$ is $g$ itself; therefore $\varphi_n(w)$, being conjugate to $g$, is non-trivial for every $n$.\\

\smallskip
\noindent\emph{Case 2.} Suppose $w$ is conjugate to some element of $C\times\Z^m$. Write that conjugate as $ct^{\mathbf{q}}$ with $c\in C$. If $\mathbf{q}=0$, then $ct^{\mathbf{q}}=c\ne1$, so the preceding case applies. If $\mathbf{q}\ne0$, then $\varphi_n(w)$ is conjugate to
$$
                          cu^{P_{\mathbf{q}}(n)}.
$$
Since $u$ has infinite order, there is at most one integer $e$ with $u^e=c^{-1}$. Since $|P_{\mathbf{q}}(n)|\to\infty$, the exponent eventually avoids that integer. This proves that $\varphi_n(w)\ne1$ for all sufficiently large $n$.\\

\smallskip
\noindent\emph{Case 3.} It remains to consider $w$ conjugate to a cyclically reduced word alternating between the two vertex groups. After a cyclic permutation we may start with a syllable in $C\times\Z^m$ and end with one in $G$. Each syllable in $C\times\Z^m$ lies outside $C$ and hence has non-zero $\Z^m$-component. All $G$-syllables also lie outside $C$. More explicitly, write a pair of consecutive syllables as $(c_jt^{\mathbf{q}_j})b_j$ with $\mathbf{q}_j\ne0$ and $b_j\in G\setminus C$. Since $c_j$ commutes with $t^{\mathbf{q}_j}$, we can rewrite this pair as $t^{\mathbf{q}_j}g_j$, where $g_j=c_jb_j$. Observe that $g_j\notin C$, since otherwise $b_j=c_j^{-1}g_j$ would lie in $C$. Thus applying $\varphi_n$ gives, up to conjugation in $G$,
$$
             u^{P_{\mathbf{q}_1}(n)}g_1u^{P_{\mathbf{q}_2}(n)}g_2
                        \cdots u^{P_{\mathbf{q}_k}(n)}g_k .
$$
Each exponent tends to infinity in absolute value. Since $g_i\notin C_G(u)$, the weak BP-property of $u$ implies that this element is non-trivial for sufficiently large $n$. This proves the assertion about $N_w$ in the last case as well.\\

Finally, let $W$ be a non-empty finite subset of $E\setminus\{1\}$ and choose
$$
                          n\ge\max_{w\in W}N_w .
$$
The single retraction $\varphi_n$ preserves the non-triviality of every member of $W$, as required.
\end{proof}

\begin{corollary}\label{cor:full-limit}
Let $G$ be an $A$-limit group and suppose $u\in G$ has the weak BP-property and $C_G(u)$ is abelian. Then $G\ast _{C_G(u)}(C_G(u)\times\Z^m)$ is an $A$-limit group for every $m\ge1$.
\end{corollary}

\begin{proof}
The extension is generated by $G$ and $m$ new generators. Compose a discriminating retraction from Theorem~\ref{thm:full-step} with a homomorphism $G\to H_A$ preserving the non-triviality of the prescribed images, and apply Theorem~\ref{thm:marked}.
\end{proof}

\begin{definition}
Put $\mathcal L_A^{(0)}=\{B\ast B:B\in\mathcal R_A\}$. Given $\mathcal L_A^{(i)}$, let $\mathcal L_A^{(i+1)}$ consist of all groups
$$
 G\ast _{C_G(u)}(C_G(u)\times\Z^m),
$$
where $G\in\mathcal L_A^{(i)}$, $m\ge1$, $C_G(u)$ is abelian and $u$ has the weak BP-property. Put $\LA=\bigcup_{i\ge0}\mathcal L_A^{(i)}$.
\end{definition}

By the stage-zero argument in Corollary~\ref{cor:cyclic-residual} and induction using Corollary~\ref{cor:full-limit}, we have
$$
 \TA\subseteq\LA\subseteq\operatorname{Lim}_A.
$$
The two constructions agree for some bases, including $A=\Z$ and finite $A$ under the standing assumptions (see Proposition~\ref{prop:abelian-cases} below). The following example shows how the first inclusion can be strict.

\begin{example}\label{ex:mixed}
Let $A=C_3\times\Z=\langle c,z\mid c^3=[c,z]=1\rangle$, and let $A_1,A_2$ be copies of $A$. Put $H=A_1\ast A_2$ and take $z$ in the first factor. Then $C_H(z)=A_1$ is abelian and non-cyclic. We claim that
$$
 E=H\ast _{A_1}(A_1\times\Z)
   \cong(C_3\times\Z^2)\ast (C_3\times\Z)
$$
belongs to $\LA$ and does not belong to $\TA$.

We first prove that $E\in\LA$. The subgroup $A_1$ centralizes $z$. In the Bass-Serre tree of $H$ the non-identity element $z$ fixes the vertex with stabilizer $A_1$; since edge stabilizers are trivial, this is its only fixed vertex. An element commuting with $z$ must preserve that vertex and hence belong to $A_1$. Thus $C_H(z)=A_1$. It remains to verify the weak BP-property of $z$.

Let $h_0,\ldots,h_k\in H\setminus C_H(z)=H\setminus A_1$, and consider the word
$$
                  w=h_0z^{n_1}h_1z^{n_2}\cdots h_{k-1}z^{n_k}h_k.
$$
In the reduced free-product normal form of each $h_i$, remove its initial $A_1$-syllable if there is one, and do the same with its terminal $A_1$-syllable. This writes
$$
                         h_i=a_i u_i b_i
$$
with $a_i,b_i\in A_1$ (possibly $1$), and $u_i$ a non-empty reduced word whose first and last syllables belong to $A_2$. It is non-empty because $h_i\notin A_1$. Substituting into $w$ and grouping consecutive elements of $A_1$, we obtain
$$
\begin{aligned}
 w&=(a_0u_0b_0)z^{n_1}(a_1u_1b_1)z^{n_2}
                          \cdots z^{n_k}(a_ku_kb_k)\\
  &=a_0u_0(b_0z^{n_1}a_1)u_1(b_1z^{n_2}a_2)
                          \cdots (b_{k-1}z^{n_k}a_k)u_kb_k .
\end{aligned}
$$
For each fixed $j$, the equality $b_{j-1}z^{n_j}a_j=1$ would give $z^{n_j}=b_{j-1}^{-1}a_j^{-1}$. Since $z$ has infinite order, at most one value of $n_j$ can satisfy this equality. Taking all $|n_j|$ sufficiently large therefore makes each parenthesized syllable a non-identity element of $A_1$. Its neighbors are syllables from $A_2$, because each $u_i$ begins and ends in $A_2$. The displayed word is consequently reduced after any trivial end coefficients are omitted, and it contains $u_0$, so $w\ne1$. The equivalent end-coefficient formulation following Definition~\ref{def:bp} now gives the weak BP-property. Hence extending $C_H(z)$ as above gives $E\in\mathcal L_A^{(1)}$.

To show that $E\notin\TA$, let $P$ be a subgroup of $E$ of order three. Since $E=(C_3\times\Z^2)\ast (C_3\times\Z)$, the subgroup $P$ is conjugate into one of the two free factors. Each factor has exactly one subgroup of order three, namely its torsion subgroup. Let $P_1$ and $P_2$ denote those subgroups in the first and second factors, respectively. Each fixes a unique vertex in the free-product tree, because it cannot fix an edge. These two vertices have different types. Since conjugation preserves vertex type, $P_1$ and $P_2$ are not conjugate. We thus obtain exactly two conjugacy classes of subgroups of order three.

Now $C_E(P_i)$ stabilizes the unique fixed vertex of $P_i$. Conversely, the whole corresponding factor centralizes $P_i$, since that factor is abelian. Therefore
$$
               C_E(P_1)\cong C_3\times\Z^2,\qquad
               C_E(P_2)\cong C_3\times\Z .
$$
In particular $C_E(P_1)\not\cong C_E(P_2)$.

For comparison, we prove by induction on $i$ that in any $E_i\in\mathcal T_A^{(i)}$ one has
$$
 C_{E_i}(P)\cong C_{E_i}(Q)
 \quad\text{whenever }P,Q\le E_i\text{ and }|P|=|Q|=3.
$$
At stage zero, $E_0=D\ast D$ for some fully residually $A$ group $D$. Since $A$ is abelian, $D$ is abelian: a non-trivial commutator in $D$ could not survive under any homomorphism to $A$. Every subgroup of order three in $D\ast D$ thus has centralizer conjugate to one of the two copies of $D$. The centralizers are therefore isomorphic.

For the induction step, write $E_{i+1}=E_i\ast _{\langle v\rangle}(\langle v\rangle\times\Z^m)$. A subgroup of order three fixes a vertex of its Bass-Serre tree. It cannot lie in a conjugate of the new vertex group or the edge group, since both are torsion-free. Hence it fixes a vertex of the old type and cannot fix any other vertex: fixing two vertices would force it to fix every edge of the path between them. After conjugation we may therefore suppose $P\le E_i$ and its unique fixed vertex has stabilizer $E_i$. Every element centralizing $P$ preserves this fixed vertex, so
$$
                           C_{E_{i+1}}(P)=C_{E_i}(P).
$$
Applying this to $P$ and $Q$ and using the induction hypothesis proves the assertion. Since $E$ has two subgroups of order three with non-isomorphic centralizers, $E$ cannot belong to $\TA$.
\end{example}

\begin{proposition}\label{prop:abelian-cases}
Let $A$ be finitely generated abelian, subject to the standing assumptions. Then $\TA=\LA$ if and only if $A$ is torsion-free or finite.
\end{proposition}

\begin{proof}
Write $A=B\times\Z^m$ with $B$ finite. For $m=0$, equality follows from Theorem~\ref{thm:finite-equality} below. For $B=1$, apply the corresponding reduction for free abelian bases Theorem~\ref{thm:km-case}.

If $B\ne1$ and $m\ge1$, put $E=(A\times\Z)\ast A$. As in Example~\ref{ex:mixed}, any infinite-order $z$ in a $\Z$-factor of the first copy of $A$ in $A\ast A$ has full centralizer $A$ and the weak BP-property. Extending that centralizer gives $E\in\LA$. Choose a prime $p$ dividing $|B|$. Subgroups of order $p$ in the two factors of $E$ have centralizers isomorphic to $A\times\Z$ and $A$, respectively, which have different torsion-free ranks. The induction in Example~\ref{ex:mixed}, with $p$ in place of three, gives isomorphic centralizers for all subgroups of order $p$ in any member of $\TA$. Thus $E\notin\TA$.
\end{proof}

\section{$A$-limit groups for finite $A$}\label{sec:finite}

From now on we assume that $A$ is a non-trivial finite group of odd order. As before, $H_A=A\ast A$. Recall that an element of finite order in a free product is conjugate into a factor. Thus, if $q=|A|$, every element of finite order in $H_A$ has order dividing $q$. We shall repeatedly use the following consequence: if $f:G\to H_A$ and $f(u^q)\ne1$, then $f(u)$ has infinite order.

\begin{lemma}\label{lem:finite-axis}
If $u\in H_A$ has infinite order, then $C_{H_A}(u)$ is infinite cyclic and malnormal in $H_A$.
\end{lemma}

\begin{proof}
All vertex stabilizers in the Bass--Serre tree of $H_A$ are finite. Hence $u$ fixes no vertex and is hyperbolic. By Corollary~\ref{cor:free-axis}, $C_{H_A}(u)=\langle v\rangle$ for some $v$ with the BP-property. Lemma~\ref{lem:malnormal} gives malnormality. Observe also that $u=v^s$ for some $s\ne0$. Thus $u$ itself has the BP-property: the coefficients to be tested are the same, since $C_{H_A}(v)=C_{H_A}(u)$, and replacing $u$ by $v^s$ multiplies each exponent by $s$.
\end{proof}

We use the weak BP-property of Definition~\ref{def:weak-bp}.

\begin{theorem}\label{thm:finite-centralizers}
Let $G$ be a fully residually $A$-free group, let $u\in G$ have infinite order, and put $C=C_G(u)$. Then the following assertions hold.
\begin{enumerate}
\item[$(\mathrm{i})$] $C$ is torsion-free abelian.
\item[$(\mathrm{ii})$] For every $1\ne x\in C$, we have $C_G(x)=C$.
\item[$(\mathrm{iii})$] $C$ is malnormal in $G$.
\item[$(\mathrm{iv})$] $u$ has the weak BP-property in $G$.
\end{enumerate}
\end{theorem}

\begin{proof}
(i) Let $x,y\in C$. Suppose $[x,y]\ne1$. Since $u$ has infinite order, $u^q\ne1$, where $q=|A|$. By full residuality there is a single homomorphism $f:G\to H_A$ such that
$$
                  f([x,y])\ne1,\qquad f(u^q)\ne1.
$$
The second inequality ensures that $f(u)$ has infinite order. By Lemma~\ref{lem:finite-axis}, $C_{H_A}(f(u))$ is cyclic. Since both $x$ and $y$ commute with $u$, we have
$$
                    f(x),f(y)\in C_{H_A}(f(u)).
$$
They must therefore commute, contrary to $f([x,y])\ne1$. This proves that $C$ is abelian.

Suppose now that $1\ne x\in C$ has finite order, say $x^n=1$. Choose $f:G\to H_A$ such that $f(x)\ne1$ and $f(u^q)\ne1$. Again $C_{H_A}(f(u))$ is infinite cyclic. But $f(x)$ is a non-identity element of this centralizer and $f(x)^n=f(x^n)=1$. This is impossible in an infinite cyclic group. Hence $C$ is torsion-free.\\

(ii) Let $1\ne x\in C$. By (i), $x$ has infinite order. Since $C$ is abelian, every element of $C$ commutes with $x$, so $C\le C_G(x)$. Apply (i) again, this time to $x$. We see that $C_G(x)$ is abelian. Since $u\in C_G(x)$, every element of $C_G(x)$ commutes with $u$. This gives $C_G(x)\le C_G(u)=C$ and proves the equality.\\

(iii) Suppose $1\ne x\in C\cap gCg^{-1}$. Both $x$ and $g^{-1}xg$ are non-identity elements of $C$. By (ii),
$$
 C=C_G(g^{-1}xg)=g^{-1}C_G(x)g=g^{-1}Cg.
$$
In particular $g^{-1}ug\in C$, so $[u,g^{-1}ug]=1$. Suppose $g\notin C$. Then $[g,u]\ne1$, and we may choose $f:G\to H_A$ such that
$$
                    f([g,u])\ne1,\qquad f(u^q)\ne1.
$$
Put $D=C_{H_A}(f(u))$. Since $f(u)$ has infinite order, $D$ is malnormal by Lemma~\ref{lem:finite-axis}. Applying $f$ to $[u,g^{-1}ug]=1$ gives $f(g)^{-1}f(u)f(g)\in D$. Since $1\ne f(u)\in D$, we have
$$
          1\ne f(g)^{-1}f(u)f(g)\in D\cap f(g)^{-1}Df(g).
$$
Malnormality gives $f(g)\in D$, contradicting $f([g,u])\ne1$. Thus $g\in C$, proving (iii).\\

(iv) Fix $k\ge1$ and let $g_0,\ldots,g_k\in G\setminus C$. Since $u$ has infinite order, the observation following Definition~\ref{def:bp} allows us to test these tuples. For every $i$ we have $[g_i,u]\ne1$. Choose a homomorphism $f:G\to H_A$ such that
$$
 f([g_0,u])\ne1,\ldots,f([g_k,u])\ne1,\qquad f(u^q)\ne1 .
$$
It is important here to preserve the commutators, since we need each $f(g_i)$ to lie outside $C_{H_A}(f(u))$. The last inequality ensures that $f(u)$ has infinite order. By the proof of Lemma~\ref{lem:finite-axis}, $f(u)$ has the BP-property in $H_A$. Thus there is an integer $N\ge1$ such that
$$
 f(g_0)f(u)^{n_1}f(g_1)\cdots f(g_{k-1})f(u)^{n_k}f(g_k)\ne1
$$
whenever $|n_i|\ge N$ for all $i$. This is the image under $f$ of the word in $G$, and hence
$$
                  g_0u^{n_1}g_1\cdots g_{k-1}u^{n_k}g_k\ne1
$$
for the same exponents. This proves (iv).
\end{proof}

\begin{corollary}
Let $G$ be an $A$-limit group and let $u\in G$ have infinite order. Then for every $m\ge1$ the group
$$
             E=G\ast _{C_G(u)}(C_G(u)\times\Z^m)
$$
is an $A$-limit group.
\end{corollary}

\begin{proof}
By Theorem~\ref{thm:marked}, $G$ is fully residually $A$-free. By Theorem~\ref{thm:finite-centralizers}, $C_G(u)$ is abelian and $u$ has the weak BP-property. Thus both hypotheses of Corollary~\ref{cor:full-limit} hold, and the result follows.
\end{proof}

\noindent\textit{Remark.}
Recall that for an arbitrary base group $A$ under the standing assumptions, $\mathcal T_A^{(i+1)}$ consists of groups
$$
             E=G\ast _{\langle v\rangle}(\langle v\rangle\times\Z^m),
$$
where $G\in\mathcal T_A^{(i)}$, $m\ge1$, $C_G(v)=\langle v\rangle$, and $v$ has the BP-property. For finite $A$ it suffices to assume that $v$ has infinite order and $C_G(v)=\langle v\rangle$. Indeed, $G$ is fully residually $A$-free by Corollary~\ref{cor:cyclic-residual}, and Theorem~\ref{thm:finite-centralizers}(iv) gives the required word condition. Corollary~\ref{cor:iterated} shows how to choose such elements successively. Similarly, in the finite case $\mathcal L_A^{(i+1)}$ consists of all groups
$$
             G\ast _{C_G(u)}(C_G(u)\times\Z^m)
$$
with $G\in\mathcal L_A^{(i)}$, $m\ge1$, and $u$ of infinite order. Again, the abelianity of $C_G(u)$ and the weak BP-property follow from Theorem~\ref{thm:finite-centralizers}.

We shall call a sequence $E_0\le E_1\le\cdots\le E_r$ obtained by the successive steps defining $\mathcal T_A^{(i)}$, starting at $E_0\in\mathcal T_A^{(0)}$, a \emph{BP-sequence of length $r$}. The length counts the extensions. We regard the classes of groups under consideration as closed under isomorphism.

We first identify the possible initial groups. If $B\in\mathcal R_A$, every finite subset of $B$ can be mapped injectively into $A$ by a homomorphism: preserve the non-triviality of all differences $x^{-1}y$ of distinct elements of that subset. Hence $|B|\le |A|$, since otherwise we could take $|A|+1$ distinct elements. Applying the same argument to the whole of $B$ gives $B\hookrightarrow A$. Conversely, every non-trivial subgroup of $A$ belongs to $\mathcal R_A$. Thus we may take $E_0=B\ast B$ with $1\ne B\le A$.

\begin{theorem}\label{thm:finite-equality}
For every $i\ge0$ we have
$$
 \mathcal T_A^{(i)}\subseteq\mathcal L_A^{(i)}
                \subseteq\bigcup_{j=0}^i\mathcal T_A^{(j)}.
$$
Consequently $\TA=\LA$.
\end{theorem}

\begin{proof}
We begin with five claims.

\smallskip
\noindent\emph{Claim 1.}
Suppose $G$ is fully residually $A$-free, $u\in G$ has infinite order, and $C_G(u)=\langle u\rangle$. Put
$$
          E=G\ast _{\langle u\rangle}D,\qquad
          D=\langle u\rangle\times\Z^m,\quad m\ge1.
$$
For each infinite-order element $x\in E$ exactly one of the following holds.
\begin{enumerate}
\item[(i)] $x$ is hyperbolic in the Bass--Serre tree of $E$, and $C_E(x)$ is infinite cyclic.
\item[(ii)] $x$ is conjugate into $G$ and is not conjugate into $\langle u\rangle$. If $y=g^{-1}xg\in G$, then $C_E(x)=gC_G(y)g^{-1}$.
\item[(iii)] $x$ is conjugate into $D$. If $g^{-1}xg\in D$, then $C_E(x)=gDg^{-1}$.
\end{enumerate}
In particular, $C_E(x)=D$ for every $1\ne x\in D$.\\

To prove the claim, recall that $\langle u\rangle$ is malnormal in $G$ by Theorem~\ref{thm:finite-centralizers}. Also $E$ is fully residually $A$-free. Indeed, $u$ has the weak BP-property by the same theorem, so Theorem~\ref{thm:full-step} gives that $E$ is fully residually $G$. Composing the discriminating maps gives the assertion. In particular, centralizers of infinite-order elements in $E$ are abelian. Both $G$ and $E$ have no involutions, since a non-trivial involution could not survive in $H_A$.

Let $T$ be the Bass--Serre tree of the displayed splitting. If $x$ is hyperbolic, its centralizer preserves its axis. At each vertex of type $G$ on this axis the two incident edges of the axis have stabilizers with trivial intersection, by malnormality of $\langle u\rangle$ in $G$. Hence the action of the centralizer on the axis is faithful. Its elements act by translations, so $C_E(x)$ embeds in $\Z$ and contains the infinite-order element $x$. This gives (i), as in Proposition~\ref{prop:next-axis}.

Suppose $x$ is conjugate into $D$. Conjugating, we may assume $1\ne x\in D$. Since $D$ is non-cyclic, choose $d\in D\setminus\langle u\rangle$. The element $d$ fixes the vertex $D$. Each edge incident to this vertex has stabilizer a conjugate of $\langle u\rangle$ by an element of $D$, hence precisely $\langle u\rangle$, since $D$ is abelian. Thus $d$ fixes no incident edge and consequently no other vertex. An element commuting with $d$ must preserve this unique fixed vertex. This gives $C_E(d)\le D$, and abelianity of $D$ gives equality. Now $D\le C_E(x)$, and $C_E(x)$ is abelian and contains $d$. We conclude that
$$
                    D\le C_E(x)\le C_E(d)=D.
$$
This argument also covers $x\in\langle u\rangle$, which may fix more than one vertex.

In the remaining case $x$ is elliptic and is not conjugate into $D$. Conjugating, we may take $x\in G$. It cannot be conjugate into $\langle u\rangle$, since $\langle u\rangle\le D$. It fixes the vertex $G$ and no adjacent edge, since the edge stabilizers are conjugates of $\langle u\rangle$. Thus $G$ is its unique fixed vertex, and $C_E(x)=C_G(x)$. Conjugating back gives (ii). The two elliptic cases are disjoint, since an element fixing vertices of both types fixes an edge between them and so is conjugate into the edge group. This proves Claim~1.\\

\smallskip
\noindent\emph{Claim 2.}
Let $1\ne B\le A$, and let $E_0=B\ast B\le E_1\le\cdots\le E_k$ be a BP-sequence, written as
$$
 E_i=E_{i-1}\ast _{\langle u_i\rangle}D_i,\qquad
 D_i=\langle u_i\rangle\times\Z^{m_i},\qquad
 C_{E_{i-1}}(u_i)=\langle u_i\rangle .
$$
If $x\in E_k$ has infinite order, then $C_{E_k}(x)$ is cyclic or is conjugate to some $D_j$, $1\le j\le k$. Moreover, for $1\ne x\in D_j$ we have $C_{E_i}(x)=D_j$ at every stage $j\le i\le k$.\\

For $k=0$, $B$ is finite, so every infinite-order element of $E_0$ is hyperbolic and has cyclic centralizer. At the step from $E_i$ to $E_{i+1}$, Claim~1 gives a cyclic centralizer, a conjugate of $D_{i+1}$, or a conjugate of a centralizer already occurring in $E_i$. This proves the first assertion by induction.

For the second assertion, Claim~1 gives $C_{E_j}(x)=D_j$ at the stage where $D_j$ is introduced. Suppose $C_{E_i}(x)=D_j$ for some $i\ge j$. If $x$ were conjugate in $E_i$ to a non-trivial power of $u_{i+1}$, its centralizer in $E_i$ would be cyclic. Indeed, by Theorem~\ref{thm:finite-centralizers}(ii), every non-trivial power of $u_{i+1}$ has the same centralizer as $u_{i+1}$. This contradicts the fact that $D_j$ is non-cyclic. Hence $x$ fixes the old vertex and no incident edge in the new tree. As in Claim~1(ii),
$$
                         C_{E_{i+1}}(x)=C_{E_i}(x)=D_j .
$$
This completes the induction.\\

\smallskip
\noindent\emph{Claim 3.}
Let $G$ be any group, let $D\le G$ be abelian and non-cyclic, and let $u\in G$ have infinite order with $C_G(u)=\langle u\rangle$. Put
$$
                       E=G\ast _{D}(D\times\Z^m).
$$
Then $C_E(u)=\langle u\rangle$.\\

Indeed, $u$ cannot be conjugate into $D$ in $G$. Otherwise its centralizer in $G$ would contain a conjugate of the non-cyclic abelian group $D$, which is impossible in a cyclic group. In the Bass--Serre tree of $E$, the element $u$ fixes the vertex $G$ but fixes no adjacent edge, since the stabilizers of these edges are precisely the $G$-conjugates of $D$. Thus $G$ is its unique fixed vertex. Consequently $C_E(u)\le G$, and $C_E(u)=C_G(u)=\langle u\rangle$.\\

\smallskip
\noindent\emph{Claim 4.}
Let $E_0=B\ast B\le E_1\le\cdots\le E_r$ be a BP-sequence as in Claim~2. For $1\le j\le r$ and $m\ge1$, put
$$
                     K_j=E_r\ast _{D_j}(D_j\times\Z^m).
$$
Then $K_j$ is isomorphic to the last term of the following BP-sequence of length $r$:
$$
 E_0\le\cdots\le E_{j-1}\le\overline E_j
                 \le\overline E_{j+1}\le\cdots\le\overline E_r,
$$
where
$$
 \begin{aligned}
 \overline E_j&=E_{j-1}\ast _{\langle u_j\rangle}
                    (\langle u_j\rangle\times\Z^{m_j+m}),\\
 \overline E_i&=\overline E_{i-1}\ast _{\langle u_i\rangle}
                    (\langle u_i\rangle\times\Z^{m_i})
                           &&(j<i\le r).
 \end{aligned}
$$
In the second line $u_i$ denotes the image of the original element of $E_{i-1}$ under the natural inclusion into $\overline E_{i-1}$. Thus the extra $m$ generators are introduced at stage $j$.\\

We prove the claim by induction on $r-j$, keeping track of the original copy of $E_r$ under each isomorphism. If $j=r$, then
$$
 \begin{aligned}
 K_r&=E_r\ast _{D_r}(D_r\times\Z^m)\\
    &=(E_{r-1}\ast _{\langle u_r\rangle}D_r)\ast _{D_r}(D_r\times\Z^m)\\
    &\cong E_{r-1}\ast _{\langle u_r\rangle}(D_r\times\Z^m)\\
    &\cong E_{r-1}\ast _{\langle u_r\rangle}
                      (\langle u_r\rangle\times\Z^{m_r+m})
      =\overline E_r .
 \end{aligned}
$$
This is an allowed step because the centralizer being extended in $E_{r-1}$ is still $\langle u_r\rangle$.

Suppose $j<r$. Consider the shorter sequence
$$
                      E_0\le E_1\le\cdots\le E_{r-1}
$$
and this time put $L_j=E_{r-1}\ast _{D_j}(D_j\times\Z^m)$. By the induction hypothesis $L_j$ is isomorphic to the last term of a BP-sequence
$$
 E_0\le\cdots\le E_{j-1}\le\widehat E_j
                  \le\widehat E_{j+1}\le\cdots\le\widehat E_{r-1},
$$
where
$$
 \begin{aligned}
 \widehat E_j&=E_{j-1}\ast _{\langle u_j\rangle}
           (\langle u_j\rangle\times\Z^{m_j+m})=\overline E_j,\\
 \widehat E_i&=\widehat E_{i-1}\ast _{\langle u_i\rangle}
           (\langle u_i\rangle\times\Z^{m_i})=\overline E_i
                        &&(j<i\le r-1).
 \end{aligned}
$$
In particular, the isomorphism $L_j\cong\overline E_{r-1}$ identifies the two copies of $E_{r-1}$, so we know where $u_r$ goes.

We must check that the last extension is still permitted after enlarging $D_j$. We know that $C_{E_{r-1}}(u_r)=\langle u_r\rangle$. Since $D_j$ is abelian and non-cyclic, Claim~3, applied with $G=E_{r-1}$, gives
$$
                      C_{L_j}(u_r)=\langle u_r\rangle.
$$
Also $L_j$ is fully residually $A$-free by the induction hypothesis and Corollary~\ref{cor:cyclic-residual}. Thus $u_r$ satisfies the required BP-property by Theorem~\ref{thm:finite-centralizers}. We obtain
$$
 \begin{aligned}
 K_j&=E_r\ast _{D_j}(D_j\times\Z^m)\\
    &=(E_{r-1}\ast _{\langle u_r\rangle}D_r)\ast _{D_j}(D_j\times\Z^m)\\
    &\cong (E_{r-1}\ast _{D_j}(D_j\times\Z^m))\ast _{\langle u_r\rangle}D_r\\
    &=L_j\ast _{\langle u_r\rangle}D_r\\
    &\cong\overline E_{r-1}\ast _{\langle u_r\rangle}D_r
       =\overline E_r .
 \end{aligned}
$$
Each map respects the original copies of $E_{r-1}$ and $D_r$, hence also that of $E_r$. This proves Claim~4.

For clarity, the two identities for amalgamated products used above are
$$
 \begin{aligned}
 \text{(I)}\quad &(P\ast _{C}Q)\ast _{Q}D\cong P\ast _{C}D,\\
 \text{(II)}\quad &(P\ast _{C}Q)\ast _{D}R\cong(P\ast _{D}R)\ast _{C}Q .
 \end{aligned}
$$
In (I), $C$ is identified with a subgroup of each of $P,Q$, and $Q\le D$. A homomorphism on either side amounts to homomorphisms on $P$ and $D$ agreeing on $C$, since the map on $Q$ is already determined by restriction. In (II), $C,D\le P$, with their specified embeddings into $Q,R$, respectively. A homomorphism on either side amounts to maps on $P,Q,R$ agreeing on $C$ for the first pair and on $D$ for $P,R$. Thus the universal property gives inverse isomorphisms acting identically on the indicated factors. This explains the identifications in the induction.\\

\smallskip
\noindent\emph{Claim 5.}
Let $E_0=B\ast B\le E_1\le\cdots\le E_r$ be a BP-sequence. If $u\in E_r$ has infinite order and $m\ge1$, then
$$
                   E=E_r\ast _{C_{E_r}(u)}(C_{E_r}(u)\times\Z^m)
$$
is isomorphic to the last term of a BP-sequence of length $r$ or $r+1$.\\

Indeed, by Claim~2, $C_{E_r}(u)$ is cyclic or is conjugate to one of the groups $D_j$, $1\le j\le r$. In the cyclic case write $C_{E_r}(u)=\langle v\rangle$. Since $v$ commutes with $u$ and $u$ is a power of $v$, we have $C_{E_r}(v)=\langle v\rangle$. The element $v$ has infinite order and hence the BP-property. Therefore
$$
                 E=E_r\ast _{\langle v\rangle}(\langle v\rangle\times\Z^m)
$$
is the last term of a BP-sequence of length $r+1$. In the other case, conjugation taking $C_{E_r}(u)$ onto $D_j$ extends to an isomorphism of the two amalgams by acting trivially on the new $\Z^m$-factor. We obtain
$$
                    E\cong E_r\ast _{D_j}(D_j\times\Z^m)
                       \cong\overline E_r
$$
by Claim~4. Here the length is $r$. This proves Claim~5.\\

\smallskip
We now prove the theorem. The inclusion $\mathcal T_A^{(i)}\subseteq\mathcal L_A^{(i)}$ follows inductively from the definitions, since an infinite cyclic centralizer is abelian. It remains to prove
$$
                 \mathcal L_A^{(i)}
                    \subseteq\bigcup_{j=0}^i\mathcal T_A^{(j)} .
$$
We use induction on $i$. For $i=0$ we have already seen that
$$
 \mathcal L_A^{(0)}=\{B\ast B:1\ne B\le A\}=\mathcal T_A^{(0)} .
$$
Assume the inclusion for $i\ge0$, and let $E\in\mathcal L_A^{(i+1)}$. By definition,
$$
                 E=G\ast _{C_G(u)}(C_G(u)\times\Z^m)
$$
for some $G\in\mathcal L_A^{(i)}$, some infinite-order $u\in G$, and $m\ge1$. By the induction hypothesis there exist $r\le i$, a group $T\in\mathcal T_A^{(r)}$, and an isomorphism $\varphi:G\to T$. Put $v=\varphi(u)$. Then $C_T(v)=\varphi(C_G(u))$. The maps $\varphi$ on $G$ and $(c,z)\mapsto(\varphi(c),z)$ on $C_G(u)\times\Z^m$ agree on the amalgamated subgroup. Applying the same construction to $\varphi^{-1}$ gives the inverse, so
$$
                   E\cong T\ast _{C_T(v)}(C_T(v)\times\Z^m).
$$
Claim~5 now shows that $E$ belongs to $\mathcal T_A^{(r)}$ or to $\mathcal T_A^{(r+1)}$. Since $r\le i$, we obtain $E\in\bigcup_{j=0}^{i+1}\mathcal T_A^{(j)}$. This completes the induction. Taking unions gives $\TA=\LA$.
\end{proof}

The same construction allows us to extend a centralizer in a subgroup of a member of $\TA$.

\begin{proposition}\label{prop:sub-extension}
Let $E\in\TA$ and $B\le E$. Suppose $u\in B$ has infinite order and $m\ge1$. Then
$$
                    B\ast _{C_B(u)}(C_B(u)\times\Z^m)
$$
embeds in a member of $\TA$.
\end{proposition}

\begin{proof}
Put $D=C_E(u)$ and $C=C_B(u)=B\cap D$. By Claim~5 in the proof of Theorem~\ref{thm:finite-equality}, the group $E'=E\ast _{D}(D\times\Z^m)$ belongs to $\TA$. The inclusion $B\hookrightarrow E$ and the inclusion $C\times\Z^m\hookrightarrow D\times\Z^m$ agree on $C$. Hence they give a homomorphism of the displayed amalgam into $E'$. A syllable in $B\setminus C$ lies outside $D$ because $B\cap D=C$. A syllable in $(C\times\Z^m)\setminus C$ has non-zero $\Z^m$-component and hence also lies outside $D$. Thus a reduced alternating word remains reduced in $E'$. The maps are injective on both factors, so the normal form theorem proves injectivity.
\end{proof}

For the next result we specify when finitely generated subgroups are taken. Start with
$$
                 \mathcal D_A^{(0)}=\operatorname{Sub}_{\omega}(H_A).
$$
For $i\ge0$, let $\mathcal D_A^{(i+1)}$ consist of the members of $\mathcal D_A^{(i)}$ together with all groups
$$
                  B\ast _{C_B(u)}(C_B(u)\times\Z^m),
          \qquad B\in\mathcal D_A^{(i)},\quad |u|=\infty,\quad m\ge1.
$$
Put $\mathcal D_A^\ast =\bigcup_{i\ge0}\mathcal D_A^{(i)}$. We also consider the version in which finitely generated subgroups are allowed after each extension. More precisely, let $\mathcal C_A^{(0)}=\mathcal D_A^{(0)}$, and let $\mathcal C_A^{(i+1)}$ consist of the finitely generated subgroups of members of $\mathcal C_A^{(i)}$ and of the displayed extensions with $B\in\mathcal C_A^{(i)}$. Put $\mathcal C_A^\ast =\bigcup_{i\ge0}\mathcal C_A^{(i)}$. The induction giving embeddings works for either recursion. For the converse, knowing that a group belongs to $\mathcal D_A^\ast $ does not by itself establish that every finitely generated subgroup belongs to $\mathcal D_A^{\ast}$. This is why we indicate subgroup closure explicitly in the next theorem. For finite $A$, we have
$$
                  \TA=\LA\subseteq\mathcal D_A^{\ast}\subseteq\mathcal C_A^{\ast},
$$
since each initial group $B\ast B$, with $B\le A$, embeds in $A\ast A$.

\begin{theorem}\label{thm:subclass}
For finite $A$ of odd order,
$$
 \mathcal C_A^{\ast}=\operatorname{Sub}_{\omega}(\TA)
               =\operatorname{Sub}_{\omega}(\mathcal D_A^{\ast}).
$$
\end{theorem}

\begin{proof}
We use induction on $i$ to show that $\mathcal C_A^{(i)}\subseteq\operatorname{Sub}_{\omega}(\TA)$. At stage zero this is immediate, since $H_A=A\ast A\in\mathcal T_A^{(0)}$. Suppose every member $B$ of $\mathcal C_A^{(i)}$ embeds in a member $E$ of $\TA$. Identify $B$ with its image. By Proposition~\ref{prop:sub-extension}, every extension
$$
                  B\ast _{C_B(u)}(C_B(u)\times\Z^m)
$$
allowed in the construction embeds in another member of $\TA$. Restricting the embedding to any finitely generated subgroup gives the assertion at stage $i+1$. Taking the union proves $\mathcal C_A^{\ast}\subseteq\operatorname{Sub}_{\omega}(\TA)$.

Conversely, $\TA\subseteq\mathcal D_A^{\ast}$, so every finitely generated subgroup of a member of $\TA$ is a finitely generated subgroup of a member of $\mathcal D_A^{\ast}$. Finally, $\mathcal D_A^{\ast}\subseteq\mathcal C_A^{\ast}$, and the latter class is closed under taking finitely generated subgroups by construction. This gives both remaining inclusions.
\end{proof}

We conclude this section with the following question. Suppose $E\in\mathcal T_A^{(r)}$. Can we recover $r$ from the group-theoretic structure of $E$?

\begin{theorem}\label{thm:length}
If $E\in\mathcal T_A^{(r)}$, then $r$ is the number of conjugacy classes of maximal abelian subgroups of $E$ containing a subgroup isomorphic to $\Z^2$.
\end{theorem}

\begin{proof}
Let $D_1,\ldots,D_r$ be the abelian groups used in constructing $E$, so that
$$
 E_0=B\ast B,\qquad E_i=E_{i-1}\ast _{\langle u_i\rangle}D_i,\qquad
 D_i=\langle u_i\rangle\times\Z^{m_i},\qquad E_r=E,
$$
where $1\ne B\le A$. We prove by induction on $r$ that $D_1,\ldots,D_r$ form a complete set of representatives of the indicated conjugacy classes. At stage zero, every infinite-order element of $B\ast B$ has cyclic centralizer. Thus $B\ast B$ contains no copy of $\Z^2$, as required.

Suppose the assertion holds for $E_r$ and consider
$$
             E_{r+1}=E_r\ast _{\langle u\rangle}D,\qquad
             D=\langle u\rangle\times\Z^m,
$$
where $u$ has infinite order, $C_{E_r}(u)=\langle u\rangle$, and $m\ge1$. We show that the required classes in $E_{r+1}$ are represented by $D_1,\ldots,D_r,D$.

First, each of these subgroups is maximal abelian in $E_{r+1}$. Indeed, let $1\ne x\in D_i$ for $1\le i\le r$. By Claim~2 in the proof of Theorem~\ref{thm:finite-equality}, $C_{E_r}(x)=D_i$. Since this centralizer is non-cyclic, $x$ cannot be conjugate in $E_r$ to an element of $\langle u\rangle$, all of whose non-trivial elements have cyclic centralizer in $E_r$. Thus Claim~1 in the same proof gives $C_{E_{r+1}}(x)=D_i$. Any abelian subgroup containing $D_i$ centralizes $x$ and hence is contained in $D_i$. Similarly, for every $1\ne y\in D$ we have $C_{E_{r+1}}(y)=D$, proving maximality of $D$. All these subgroups contain $\Z^2$, since each is free abelian of rank at least two.

Next, let $M$ be a maximal abelian subgroup of $E_{r+1}$ containing $\Z^2$. Choose $x\in M$ of infinite order. Then $M\le C_{E_{r+1}}(x)$, and this centralizer is abelian by Theorem~\ref{thm:finite-centralizers}. Maximality therefore gives $M=C_{E_{r+1}}(x)$. Since $M$ contains $\Z^2$, the cyclic case of Claim~1 is impossible. Thus $M$ is conjugate to $D$ or to the centralizer in $E_r$ of an infinite-order element. In the latter case that centralizer is maximal abelian in $E_r$ and contains $\Z^2$. By the induction hypothesis it is conjugate in $E_r$ to one of $D_1,\ldots,D_r$.

It remains to prove that the listed subgroups are pairwise non-conjugate in $E_{r+1}$. Let $T$ be the Bass--Serre tree of this last splitting. For $1\ne x\in D_i$, $1\le i\le r$, we have seen that $x$ is not conjugate into $\langle u\rangle$ in $E_r$. Thus $x$ fixes the vertex $E_r$ and no adjacent edge. It follows that
$$
                         \operatorname{Fix}_T(x)=\{E_r\}.
$$
Every element of $D$ fixes the vertex $D$. In particular, if we choose $y\in D\setminus\langle u\rangle$, then $\operatorname{Fix}_T(y)=\{D\}$. Since the action preserves vertex types, no conjugate of $x$ can fix a vertex of type $D$. Hence $D_i$ and $D$ are not conjugate in $E_{r+1}$.

Finally, suppose $D_j=gD_i g^{-1}$ for some $g\in E_{r+1}$ and $1\le i,j\le r$. Choose $1\ne x\in D_i$. On the one hand,
$$
          \operatorname{Fix}_T(gxg^{-1})
                =g\operatorname{Fix}_T(x)=\{gE_r\}.
$$
On the other hand, $1\ne gxg^{-1}\in D_j$, so the same fixed set is $\{E_r\}$. Therefore $gE_r=E_r$, whence $g\in E_r$. The induction hypothesis now gives $i=j$. This proves that exactly one new conjugacy class occurs at this step and completes the proof.
\end{proof}

\section{The folding homomorphism and virtually ordinary limit groups}\label{sec:virtual}

In this section $A$ is again a finite group of odd order. We show that every $A$-limit group is a finite extension of an ordinary limit group. We first describe explicitly a free normal subgroup of $H_A$ and the action of $A$ on it.

Let $A_1,A_2$ be two copies of $A$, and let $f_i:A_i\to A$ be isomorphisms for $i=1,2$. Define
$$
                    \pi:A_1\ast A_2\longrightarrow A
$$
to be the unique homomorphism extending both $f_1$ and $f_2$. We call $\pi$ the \emph{folding homomorphism} corresponding to these identifications. Put $q=|A|$.

\begin{proposition}\label{prop:fold}
We have $\ker\pi\cong\F_{q-1}$ and $H_A\cong A\ltimes\F_{q-1}$.
\end{proposition}

\begin{proof}
Let $K=\ker\pi$ and consider its action on the Bass--Serre tree of $A_1\ast A_2$. Since $\pi|_{A_i}=f_i$ is an isomorphism, $K\cap A_i=1$. By normality,
$$
                K\cap gA_i g^{-1}=g(K\cap A_i)g^{-1}=1
$$
for every $g\in H_A$. These intersections are the vertex stabilizers for the action of $K$. Thus $K$ acts freely on a tree and is consequently free~\cite{Serre}.

For each $t\in A$, put
$$
 u_t=f_1^{-1}(t)\in A_1,\qquad v_t=f_2^{-1}(t)\in A_2,\qquad
 x_t=v_tu_t^{-1}.
$$
We shall prove that $X=\{x_t:t\in A\setminus\{1\}\}$ is a free basis of $K$. Note that $x_1=1$ and that
$$
                   \pi(x_t)=f_2(v_t)f_1(u_t)^{-1}=tt^{-1}=1,
$$
so every $x_t$ belongs to $K$.

Put $K_0=\langle x_t:t\in A\rangle$. For $s,t\in A$, using $u_su_t=u_{st}$ and $v_sv_t=v_{st}$, we obtain
$$
 \begin{aligned}
 u_sx_tu_s^{-1}
      &=u_sv_tu_t^{-1}u_s^{-1}\\
      &=(u_sv_t)u_{st}^{-1}\\
      &=(u_sv_s^{-1})v_sv_tu_{st}^{-1}\\
      &=x_s^{-1}x_{st}\in K_0.
 \end{aligned}
$$
Hence $A_1$ normalizes $K_0$. Moreover, $v_t=x_tu_t$, so the subgroup $K_0A_1$ contains $A_2$ as well as $A_1$. It follows that $A_1\ast A_2=K_0A_1$, and $K_0$ is normal since both $K_0$ and $A_1$ normalize it. Also $K_0\cap A_1=1$, because $K_0\le K$ and $\pi$ is injective on $A_1$.

Now take any $w\in K$. Write $w=xu_t$ with $x\in K_0$ and $t\in A$. Then
$$
                         1=\pi(w)=\pi(x)\pi(u_t)=t.
$$
Thus $u_t=1$ and $w=x\in K_0$. This proves $K=K_0$, and the identification of $A_1$ with $A$ gives $A_1\ast A_2\cong A\ltimes K$.

It remains to show that $X$ freely generates $K$. Let $F$ be the abstract free group with basis $Y=\{y_t:t\in A\setminus\{1\}\}$, and set $y_1=1$. For $s\in A$, define an endomorphism $\theta_s$ of $F$ by
$$
                         \theta_s(y_t)=y_s^{-1}y_{st}.
$$
The formula also holds for $t=1$. For $s,r,t\in A$ we have
$$
 \begin{aligned}
 (\theta_s\theta_r)(y_t)
   &=\theta_s(y_r^{-1}y_{rt})\\
   &=(y_s^{-1}y_{sr})^{-1}(y_s^{-1}y_{srt})\\
   &=y_{sr}^{-1}y_{srt}=\theta_{sr}(y_t).
 \end{aligned}
$$
Since $\theta_1$ is the identity, $\theta_{s^{-1}}$ is inverse to $\theta_s$. Thus each $\theta_s$ is an automorphism and we have a homomorphism $\theta:A\to\operatorname{Aut}(F)$.

Let $S=A\ltimes_\theta F$. To specify the convention for the coordinates, let $(t,y)$ represent the product of $y$ in the normal factor followed by $t$ in the complement. The multiplication is then
$$
                  (s,y)(t,z)=(st,y\theta_s(z)).
$$
Define maps from $A_1$ and $A_2$ to $S$, respectively, by
$$
                    u_t\longmapsto(t,1),\qquad
                    v_t\longmapsto(t,y_t).
$$
The first is clearly a homomorphism. For the second, we calculate
$$
 (s,y_s)(t,y_t)=(st,y_s\theta_s(y_t))
               =(st,y_sy_s^{-1}y_{st})=(st,y_{st}).
$$
By the universal property there is a unique homomorphism $\Phi:A_1\ast A_2\to S$ with these restrictions. In particular,
$$
                \Phi(x_t)=\Phi(v_tu_t^{-1})
                          =(t,y_t)(t^{-1},1)=(1,y_t).
$$
The elements $(1,y_t)$ for $t\ne1$ freely generate $\{1\}\times F$. Any relation among the $x_t$ would give the same relation among these free generators. Hence every such relation is trivial. Since $X$ generates $K$ and has $q-1$ elements, it is a free basis and $H_A\cong A\ltimes\F_{q-1}$, as claimed.
\end{proof}

\begin{theorem}\label{thm:virtual-limit}
Every $A$-limit group $G$ is virtually an ordinary limit group. More precisely, there is a normal subgroup $K\trianglelefteq G$ such that $K$ is an ordinary limit group and $G/K$ embeds in $A$. Furthermore, every finite subgroup of $G$ embeds in $A$.
\end{theorem}

\begin{proof}
By Theorem~\ref{thm:marked}, there is a discriminating sequence of homomorphisms $\varphi_n:G\to H_A$. This means that for every $1\ne g\in G$, we have $\varphi_n(g)\ne1$ for all sufficiently large $n$. Indeed, one can exhaust $G\setminus\{1\}$ by increasing finite subsets and choose $\varphi_n$ preserving the non-triviality of all elements of the $n$th subset.

Since $G$ is finitely generated and $A$ is finite, there are only finitely many homomorphisms $G\to A$: each is determined by the images of a fixed finite generating tuple. Thus one of the maps $\pi\circ\varphi_n$ occurs infinitely often, where $\pi:H_A\to A$ is the folding homomorphism of Proposition~\ref{prop:fold}. Passing to this subsequence and relabelling, we may assume that
$$
                    \pi\circ\varphi_n=\psi\qquad(n\ge1)
$$
for a fixed homomorphism $\psi:G\to A$. This subsequence still discriminates $G$, since every non-identity element survives in all sufficiently late terms of the original sequence.

Put $K=\ker\psi$ and $B=\operatorname{im}\psi\le A$. Then $K$ is normal and $G/K\cong B$. In particular $[G:K]=|B|\le|A|$. Since $G$ is finitely generated and $K$ has finite index, $K$ is finitely generated. For $x\in K$ and every $n$ we have
$$
                 \pi(\varphi_n(x))=\psi(x)=1,
$$
so $\varphi_n(x)\in\ker\pi\cong\F_{q-1}$. Restriction therefore gives homomorphisms
$$
                 g_n=\varphi_n|_K:K\longrightarrow\F_{q-1}.
$$
If $1\ne x\in K$, then $g_n(x)=\varphi_n(x)\ne1$ for all sufficiently large $n$. For a finite set of such elements we take the largest of the corresponding bounds. Thus $K$ is fully residually free. Together with finite generation, this proves that $K$ is an ordinary limit group.

Now suppose $S\le G$ is finite. For each $1\ne g\in S$, choose $N_g$ such that $\varphi_n(g)\ne1$ whenever $n\ge N_g$. The assertion is immediate for $S=1$, so suppose $S\ne1$. Finiteness gives a common bound
$$
                       N=\max_{1\ne g\in S}N_g .
$$
For $n\ge N$ and $1\ne g\in S$, the element $\varphi_n(g)$ is non-trivial and has finite order. It is therefore conjugate into one of the free factors of $H_A$. The folding homomorphism is injective on each factor and hence on each conjugate of a factor. It follows that
$$
                    \psi(g)=\pi(\varphi_n(g))\ne1 .
$$
Consequently the particular map $\psi$ constructed above is injective on every finite subgroup $S$, and $\psi|_S$ embeds $S$ in $B\le A$.
\end{proof}

Since every ordinary limit group embeds in an iterated extension of centralizers of a free group, Theorem~\ref{thm:virtual-limit} suggests studying the corresponding embedding question for $G$ through the exact sequence
$$
             1\longrightarrow K\xrightarrow{\ \iota\ }G
                       \xrightarrow{\ \psi\ }B\longrightarrow1,
$$
where $\iota$ is inclusion and $\psi$ is viewed as a surjection onto its image. We wish to determine conditions under which $G$ embeds in a member of $\TA$. Even when this exact sequence splits, an embedding of $K$ must be related to the action of the complement in order to extend it to the whole semidirect product.

\begin{proposition}\label{prop:splitting}
For the exact sequence obtained in Theorem~\ref{thm:virtual-limit}, the following are equivalent.
\begin{enumerate}
\item[(i)] The sequence splits.
\item[(ii)] There is a finite subgroup $S\le G$ such that $\psi(S)=B$.
\item[(iii)] There is a subgroup $S\le G$ such that $|S|=|B|$.
\end{enumerate}
In particular, if $G$ contains a subgroup of order $|A|$, then $B=A$ and $G\cong A\ltimes K$.
\end{proposition}

\begin{proof}
Suppose the sequence splits and let $\beta:B\to G$ be a section, so $\psi\circ\beta=\operatorname{id}_B$. Then $S=\beta(B)$ is a finite subgroup of $G$ and $\psi(S)=B$. This proves (ii).

Suppose (ii) holds. By the last part of the preceding proof, $\psi|_S$ is injective. Since its image is $B$, it is an isomorphism $S\to B$, so $|S|=|B|$. This proves (iii).

Finally, suppose $S\le G$ has the same order as $B$. Again $\psi|_S$ is injective, so $\psi(S)\le B$ has order $|B|$. Hence $\psi(S)=B$. For each $g\in G$ we may choose $s\in S$ with $\psi(s)=\psi(g)$. Then $gs^{-1}\in K$, proving $G=KS$. Also $K\cap S=\ker(\psi|_S)=1$. Since $K$ is normal, $G$ is the internal semidirect product of $K$ by $S$. Equivalently, the inverse of $\psi|_S$, followed by inclusion into $G$, is a section. This proves (i).

If $|S|=|A|$, injectivity gives $|A|=|S|\le|B|\le|A|$. Thus $B=A$, and the last assertion follows.
\end{proof}

\begin{example}\label{ex:prime-kernel}
Let $p$ be an odd prime and $A=C_p$. Suppose first that an $A$-limit group $G$ has a non-trivial element of finite order. The cyclic subgroup it generates embeds in $C_p$ by Theorem~\ref{thm:virtual-limit}, so it has order $p$. Proposition~\ref{prop:splitting} then gives
$$
                         G\cong C_p\ltimes K
$$
for some ordinary limit group $K$.

Even for $A=C_p$ there are torsion-free $A$-limit groups which are not ordinary limit groups. To construct such a group, put
$$
 H=H_A=\langle a,b\mid a^p=b^p=1\rangle=C_p\ast C_p,\qquad u=ba^{-1}.
$$
The word $u$ is cyclically reduced of syllable length two. Its translation length is two, and all positive translation lengths in this tree are even, since vertex types are preserved. Thus $u$ is not a proper power and generates its cyclic centralizer in $H$. Consider
$$
 \begin{aligned}
 E&=H\ast _{\langle u\rangle}(\langle u\rangle\times\Z)\\
  &=\langle a,b,t\mid a^p=b^p=1,\ [t,u]=1\rangle .
 \end{aligned}
$$
We have $E\in\mathcal T_A^{(1)}$. Define $\varphi:E\to C_p=\langle s\rangle$ by
$$
                     \varphi(a)=\varphi(b)=\varphi(t)=s
$$
and put $G=\ker\varphi$. The assignments respect all defining relations and give a surjection, so $[E:G]=p$. Thus $G$ is finitely generated, and Corollary~\ref{cor:sub-limits} shows that $G$ is an $A$-limit group. In fact, its inclusion in $E$ already gives an embedding in a one-step extension.

Every non-trivial finite-order element of $E$ is conjugate into a vertex group of the amalgam. Since $\langle u\rangle\times\Z$ is torsion-free, it must be conjugate into $H$, and hence into $\langle a\rangle$ or $\langle b\rangle$. The restriction of $\varphi$ to each of these cyclic groups is injective. Therefore no non-trivial finite-order element belongs to $G$, and $G$ is torsion-free.

We show that $G$ is not even residually free. For $0\le i<p$ put $s_i=a^it^{-i}$. Then $\varphi(s_i)=s^is^{-i}=1$, so $s_i\in G$. Also $1\ne u=ba^{-1}\in G$. Since $t$ commutes with $u$, we have
$$
 \begin{aligned}
 s_ius_i^{-1}
    &=a^it^{-i}ut^ia^{-i}\\
    &=a^iua^{-i}=a^iba^{-(i+1)} .
 \end{aligned}
$$
Multiplying these equalities in increasing order of $i$ gives
$$
 \prod_{i=0}^{p-1}(s_ius_i^{-1})
       =(ba^{-1})(aba^{-2})\cdots(a^{p-1}ba^{-p})
       =b^pa^{-p}=1 .
$$

Let $f:G\to\F_2$ be any homomorphism. We claim that $f(u)=1$. Indeed, the free group $\F_2$ admits a total order invariant under multiplication on both sides. Such an order is invariant under conjugation. If $f(u)>1$, every conjugate $f(s_i)f(u)f(s_i)^{-1}$ is greater than $1$, and consequently
$$
               \prod_{i=0}^{p-1}f(s_i)f(u)f(s_i)^{-1}>1.
$$
This contradicts the equality just proved. Similarly, if $f(u)<1$, every factor is less than $1$ and the product is less than $1$, again a contradiction. The only possibility is $f(u)=1$. Since $u\ne1$ and $f$ was arbitrary, $G$ is not residually free and therefore cannot be an ordinary limit group.
\end{example}

\section{Equivariant discrimination}\label{sec:equivariant}

Throughout this section $A$ is a non-trivial finite group of odd order $q$. Let $\pi:H_A=A\ast A\to A$ be the folding homomorphism. By Proposition~\ref{prop:fold}, $F=\ker\pi\cong\F_{q-1}$ and $H_A=A\ltimes F$, where we identify $A$ with the first factor.
Recall that the elements $x_t=v_tu_t^{-1}$, $t\in A\setminus\{1\}$, form a free basis of $F$. We put $x_1=1$. We write the action on the
right, so that $w^a=u_a^{-1}wu_a$ for $w\in F$. Substituting $a^{-1}$ for $s$ in the calculation in Proposition~\ref{prop:fold} gives
$$
 x_t^a=x_{a^{-1}}^{-1}x_{a^{-1}t}.
$$

\begin{theorem}\label{thm:equidisc}
Suppose $B\le A$ acts on a finitely generated group $K$, and put $G=B\ltimes K$. The following conditions are equivalent.
\begin{enumerate}
\item[(i)] There is a discriminating sequence $\lambda_n:K\to F$ such that
$$
 \lambda_n(x^b)=\lambda_n(x)^b\qquad(x\in K,\ b\in B).
$$
\item[(ii)] There is a discriminating sequence $\varphi_n:G\to H_A$
such that $\varphi_n(b)=b$ for every $b\in B$ and $\varphi_n(K)\le F$.
\end{enumerate}
In either case $G$ is an $A$-limit group.
\end{theorem}

\begin{proof}
Suppose (i) holds. Every element of $G$ has a unique expression $bx$, where $b\in B$ and $x\in K$. Define $\varphi_n(bx)=b\lambda_n(x)$.
To see that each $\varphi_n$ is a homomorphism, let $b_1,b_2\in B$ and $x_1,x_2\in K$. By equivariance,
$$
\begin{aligned}
\varphi_n((b_1x_1)(b_2x_2))
 &=\varphi_n(b_1b_2(b_2^{-1}x_1b_2)x_2)\\
 &=b_1b_2\lambda_n((b_2^{-1}x_1b_2)x_2)\\
 &=b_1b_2\lambda_n(b_2^{-1}x_1b_2)\lambda_n(x_2)\\
 &=b_1b_2b_2^{-1}\lambda_n(x_1)b_2\lambda_n(x_2)\\
 &=\varphi_n(b_1x_1)\varphi_n(b_2x_2).
\end{aligned}
$$
Moreover, this sequence discriminates $G$. Indeed, let $bx\ne1$. If $b\ne1$, then $\pi(\varphi_n(bx))=b\ne1$ for every $n$. If $b=1$, then $x\ne1$, so $\varphi_n(x)=\lambda_n(x)\ne1$ for all sufficiently large $n$. Taking the largest of the finitely many bounds gives the assertion for any finite set of non-identity elements. Clearly $\varphi_n(b)=b$ and $\varphi_n(K)\le F$.

Conversely, suppose (ii) holds and put $\lambda_n=\varphi_n|_K$. These maps take values in $F$ and discriminate $K$ by restriction. For $b\in B$ and $x\in K$ we have
$$
\begin{aligned}
\lambda_n(x^b)&=\varphi_n(b^{-1}xb)
 =\varphi_n(b)^{-1}\varphi_n(x)\varphi_n(b)\\
 &=b^{-1}\lambda_n(x)b=\lambda_n(x)^b.
\end{aligned}
$$
Finally, $G$ is finitely generated since $B$ is finite and $K$ is finitely generated. Thus (ii) implies the last assertion by Theorem~\ref{thm:marked}.
\end{proof}

\begin{theorem}\label{thm:foldsteps}
Let $1\ne B\le A$, $s=|B|$, and consider a sequence in $\LA$ given by
$$
 E_0=B\ast B,\qquad E_{i+1}=E_i\ast _{D_i}(D_i\times\Z^{m_i}),
$$
where $D_i=C_{E_i}(u_i)$, $|u_i|=\infty$ and $m_i\ge1$. Extend the folding homomorphism of $E_0$ to $\pi_i:E_i\to B$ by sending all newly adjoined free abelian generators to $1$. Put $N_i=\ker\pi_i$. Then the following assertions hold.
\begin{enumerate}
\item[(i)] $E_i=B\ltimes N_i$ and $N_0\cong\F_{s-1}$.
\item[(ii)] Put $P_i=\pi_i(D_i)$ and $d_i=[B:P_i]$. Choose representatives
$a_1,\ldots,a_{d_i}$ of the left cosets of $P_i$ in $B$, with $a_1=1$.
Put
$$
 C_j=N_i\cap a_jD_i a_j^{-1}\qquad(1\le j\le d_i).
$$
Each $C_j$ is the centralizer of an infinite-order element of $N_i$. These subgroups are pairwise non-conjugate in $N_i$, and their
$N_i$-conjugacy classes form a single orbit under conjugation by $B$.
\item[(iii)] The group $N_{i+1}$ is obtained from $N_i$ by successive extensions
$$
 M_0=N_i,\qquad M_{j+1}=M_j\ast _{C_{j+1}}(C_{j+1}\times\Z^{m_i})
 \quad(0\le j<d_i),
$$
with $M_{d_i}=N_{i+1}$ under the natural identification. Consequently every $N_i$ is obtained from $\F_{s-1}$ by finitely many
free abelian extensions of centralizers.
\end{enumerate}
\end{theorem}

\begin{proof}
(i) Write $B_1,B_2$ for the two copies of $B$, with isomorphisms $f_j:B_j\to B$. The folding map $\pi_0:B_1\ast B_2\to B$ is the unique common extension of $f_1,f_2$. By Proposition~\ref{prop:fold} we have a split exact sequence
$$
 1\longrightarrow N_0\longrightarrow B_1\ast B_2
 \xrightarrow{\pi_0}B\longrightarrow1,
$$
so $E_0=B\ltimes N_0$ with $N_0\cong\F_{s-1}$. Since $\pi_{i+1}|_{E_i}=\pi_i$, we have $\pi_{i+1}\circ f_1^{-1}=\mathrm{id}_B$. Hence
$N_{i+1}\cap f_1^{-1}(B)=1$. For $g\in E_{i+1}$ put $h=\pi_{i+1}(g)$. Then
$$
 \pi_{i+1}(g^{-1}f_1^{-1}(h))=h^{-1}h=1.
$$
Thus $g^{-1}f_1^{-1}(h)\in N_{i+1}$ and $g\in BN_{i+1}$. Normality of the kernel gives the desired semidirect product.

(ii) Fix $i$ and abbreviate
$$
 E=E_i,\quad N=N_i,\quad D=D_i,\quad P=\pi_i(D),\quad d=[B:P].
$$
Let $k$ be the order of $\pi_i(u_i)$ in $B$. Then $1\ne u_i^k\in N\cap D$, so $a_ju_i^ka_j^{-1}\in C_j$ has infinite order.
Since $E\in\LA$, Corollary~\ref{cor:full-limit} and Theorem~\ref{thm:finite-centralizers} apply. In particular, every non-identity element of $D$ has centralizer $D$ in $E$. Conjugating and intersecting with $N$ gives, for every $1\ne x\in C_j$,
$$
 C_N(x)=N\cap a_jDa_j^{-1}=C_j.
$$
Now let $j\ne\ell$ and $n\in N$. We claim that $C_j\cap nC_\ell n^{-1}=1$. Otherwise
$$
 a_jDa_j^{-1}\cap na_\ell Da_\ell^{-1}n^{-1}\ne1.
$$
By malnormality of $D$ in $E$ (Theorem~\ref{thm:finite-centralizers}(iii)), $a_j^{-1}na_\ell\in D$. Applying $\pi_i$ gives $a_j^{-1}a_\ell\in P$,
contrary to the choice of representatives. This proves non-conjugacy.

Finally, normality of $N$ and $a_1=1$ give $C_j=a_jC_1a_j^{-1}$. To see that the listed classes exhaust the orbit, write $b=a_jp$ for $b\in B$, $p\in P$, and choose $y\in D$ with $\pi_i(y)=p$. Then $n=b(a_jy)^{-1}\in N$. Since $y$ normalizes $N\cap D$, $bC_1b^{-1}=nC_jn^{-1}$. This proves transitivity.

(iii) Keep the preceding notation and put $N'=\ker\pi_{i+1}$ and $W=D\times\Z^{m_i}$. Then $E_{i+1}=E\ast _D W$. The Bass--Serre tree $T$ has vertices of two types, $gE$ and $gW$, where $g\in E_{i+1}$. The edge indexed by $gD$ joins $gE$ to $gW$. Let $N'$ act by left multiplication. We determine the quotient graph $N'\backslash T$ by identifying vertices and edges in the same orbit.

Since $\pi_{i+1}(E)=B$, for each $g$ we can choose $e\in E$ with $\pi_{i+1}(e)=\pi_{i+1}(g)$. Thus $n=ge^{-1}\in N'$ and $g=ne$. Consequently $gE=nE$, so all vertices of the first type form one orbit.

For the second type, observe that $\pi_{i+1}(W)=P$. The vertices $gW,hW$ lie in the same orbit if and only if
$$
 \pi_{i+1}(g)P=\pi_{i+1}(h)P.
$$
Indeed, equality of orbits gives $g=nhw$ for some $n\in N'$ and $w\in W$. Conversely, equality of cosets allows us to choose $w\in W$ with
$\pi_{i+1}(g)=\pi_{i+1}(hw)$, whence $g(hw)^{-1}\in N'$. There are therefore exactly $d$ orbits, represented by $a_1W,\ldots,a_dW$. Replacing $W$ by $D$ gives exactly $d$ edge orbits, represented by $a_1D,\ldots,a_dD$, since $\pi_{i+1}(D)=P$. Each $a_jD$ joins $a_jE=E$ to $a_jW$. Thus the quotient is a star with one central vertex, $d$ outer vertices and $d$ edges. The chosen representatives themselves form a lift of this star in $T$.

The stabilizer in $N'$ of the central vertex is $N'\cap E=N$. Since $\pi_{i+1}$ kills the new direct factor, the stabilizer of $a_jW$ is
$$
 N'\cap a_jWa_j^{-1}
 =C_j\times a_j\Z^{m_i}a_j^{-1}\cong C_j\times\Z^{m_i}.
$$
Finally, the stabilizer of $a_jD$ is
$$
 N'\cap a_jDa_j^{-1}=N\cap a_jDa_j^{-1}=C_j.
$$
The edge maps are the inclusions into $N$ and the first direct factor, respectively. Since the quotient is a tree, Bass--Serre theory~\cite{Serre}
recovers $N'$ by successive amalgamations, with no stable letters. Writing $W_j=C_j\times\Z^{m_i}$, we obtain
$$
 N'\cong(\cdots((N\ast _{C_1}W_1)\ast _{C_2}W_2)\cdots)\ast _{C_d}W_d.
$$

We must also check that each $C_j$ is still a full centralizer when its turn comes. Choose $1\ne x\in C_j$. In the tree $T$, $x$ fixes $E$.
Every edge at $E$ has the form $eD$ with $e\in E$. If $x$ fixes it, then $x\in eDe^{-1}\cap a_jDa_j^{-1}$, so malnormality gives $eD=a_jD$. Thus the only incident edge fixed by $x$ has type $j$. The subgroup $M_{j-1}$ is generated by $N$ and the first $j-1$ outer stabilizers. It preserves the component of $E$ obtained by deleting all edges of type $j$, since each generator fixes a vertex of that component and preserves edge types. In this component $E$ is the only vertex fixed by $x$, since a second fixed vertex would give a fixed first edge on the path to it. Hence every element of $M_{j-1}$ commuting with $x$ fixes $E$ and belongs to $N$. By (ii), $C_{M_{j-1}}(x)=C_N(x)=C_j$. This completes the proof.
\end{proof}

\begin{proposition}\label{prop:enlarge-base}
Let $1\ne B\le A$ and let $E\in\LA$ be an iterated extension of centralizers starting from $B\ast B$. Then $E$ embeds in some $T\in\LA$ starting from $A\ast A$.
\end{proposition}

\begin{proof}
Let $E\in\mathcal L_A^{(r)}$ and choose a sequence
$$
 E_0\le E_1\le\cdots\le E_r=E,
$$
where $E_0=B\ast B$ and
$$
 E_{i+1}=E_i\ast _{C_i}(C_i\times\Z^{m_i}),\qquad
 C_i=C_{E_i}(u_i),\quad |u_i|=\infty,\quad m_i\ge1.
$$
Put $T_0=A\ast A$ and let $\varphi_0:B\ast B\to A\ast A$ be the natural embedding. Suppose $T_i\in\mathcal L_A^{(i)}$ and an embedding $\varphi_i:E_i\to T_i$ have already been constructed. Put
$$
 v_i=\varphi_i(u_i),\qquad D_i=C_{T_i}(v_i).
$$
Since $v_i$ has infinite order and $T_i$ is an $A$-limit group, Theorem~\ref{thm:finite-centralizers} gives the weak BP-property for $v_i$ and shows that $D_i$ is abelian. Thus
$$
 T_{i+1}=T_i\ast _{D_i}(D_i\times\Z^{m_i})\in\mathcal L_A^{(i+1)}.
$$
We give the embedding explicitly, as in Proposition~\ref{prop:sub-extension}. First observe that $\varphi_i(E_i)\cap D_i=\varphi_i(C_i)$. Indeed,
for $x\in E_i$,
$$
 \varphi_i(x)\in D_i
 \iff [\varphi_i(x),v_i]=1
 \iff \varphi_i([x,u_i])=1
 \iff x\in C_i,
$$
where the last equivalence uses injectivity of $\varphi_i$.

Define $\varphi_{i+1}|_{E_i}=\varphi_i$ and send each newly adjoined free abelian generator to the corresponding generator in $T_{i+1}$. The two maps agree on $C_i$, so they induce a homomorphism of amalgams. Both vertex maps are injective. If $x\in E_i\setminus C_i$, the intersection equality gives $\varphi_i(x)\notin D_i$. Similarly, if $x\in(C_i\times\Z^{m_i})\setminus C_i$, its $\Z^{m_i}$-coordinate is non-zero and is preserved. Hence
$$
 \varphi_{i+1}(x)\in(D_i\times\Z^{m_i})\setminus D_i.
$$
Thus every reduced alternating word remains reduced in $T_{i+1}$. The normal form theorem gives injectivity of $\varphi_{i+1}$. Induction yields the required embedding into $T=T_r$.
\end{proof}

This proposition allows us to restrict attention to iterated extensions of centralizers starting from $A\ast A$ when studying embeddings. Henceforth put $E_0=A\ast A$, let $\pi_0:E_0\to A$ be the folding map, and put $N_0=\ker\pi_0$. Recall that $N_0\cong\F_{q-1}$ and $E_0=A\ltimes N_0$. We always equip $N_0$ with the action by conjugation in $E_0$ described at the beginning of this section.

\begin{definition}\label{def:compatible}
A triple $(N,N^+,r)$ is an \emph{$A$-datum for an extension of a centralizer} if the following conditions hold.
\begin{enumerate}
\item[(i)] The group $A$ acts on the group $N^+$, and $N$ is an
$A$-invariant subgroup of $N^+$ with the induced action.
\item[(ii)] The map $r:N^+\to N$ is an $A$-equivariant retraction, that is,
$$
 r|_N=\mathrm{id}_N,\qquad r(x^a)=r(x)^a
 \quad(a\in A,\ x\in N^+).
$$
\end{enumerate}
Put $E=A\ltimes N$, $E^+=A\ltimes N^+$ and $K=\ker r$. Equivariance makes $K$ invariant under conjugation by $A$, so $K$ is normal in $E^+$. We call the datum \emph{$A$-compatible} if there is a subgroup $Z\le K$ satisfying the following additional conditions.
\begin{enumerate}
\item[(iii)] $Z\cong\Z^m$ for some $m\ge1$.
\item[(iv)] If $\mathcal Z=\{g_jZg_j^{-1}:j\in J\}$ lists all distinct
conjugates of $Z$ by elements $g_j\in E$, each occurring once, then
the natural homomorphism
$$
 \mathop{\ast }_{j\in J}(g_jZg_j^{-1})\longrightarrow K
$$
induced by the inclusions is an isomorphism.
\item[(v)] $D=N_E(Z)=\{g\in E:gZg^{-1}=Z\}$ is a torsion-free
maximal abelian subgroup of $E$.
\item[(vi)] $[D,Z]=1$ in $E^+$.
\end{enumerate}
\end{definition}

We introduce two sets of sequences. For $k\ge0$, let $\Sigma_k^A$ consist of the sequences $(E_0,E_1,\ldots,E_k)$ beginning with $E_0=A\ast A$ and satisfying, for $0\le i<k$,
$$
 E_{i+1}=E_i\ast _{D_i}(D_i\times\Z^{m_i}),\quad
 D_i=C_{E_i}(u_i),\quad u_i\in E_i,\quad |u_i|=\infty,\quad m_i\ge1.
$$
We retain the inclusions and the canonical retractions $R_i:E_{i+1}\to E_i$ fixing $E_i$ and killing the newly adjoined factor.

The second set $\Pi_k^A$ consists, for $k\ge1$, of the sequences
$$
 (N_i,N_{i+1},r_i)_{i=0}^{k-1}
$$
of $A$-compatible data beginning with the fixed $A$-group $N_0$ above. The actions agree at successive stages. We put $\Pi_0^A=\{(N_0)\}$.

In both sets we identify sequences up to isomorphisms that are the identity at the initial stage and commute with all inclusions and retractions. On the $N_i$ side the isomorphisms must also be $A$-equivariant. The elements $u_i$, the subgroups witnessing compatibility and the choices of bases are auxiliary choices. In particular, a step on the $E_i$ side may be given by an isomorphism with the displayed amalgam respecting the inclusion and retraction.

\begin{theorem}\label{thm:correspondence}
For each $k\ge0$ there is a natural bijection
$$
 \Sigma_k^A\longleftrightarrow\Pi_k^A.
$$
\end{theorem}

This theorem describes the connection between sequences in $\LA$ starting from $A\ast A$ and ordinary iterated extensions of centralizers of the non-abelian free group $N_0$. Recall from Theorem~\ref{thm:virtual-limit} that every $A$-limit group $G$ fits into an exact sequence
$$
 1\longrightarrow K\xrightarrow{\iota}G\xrightarrow{\psi}B
 \longrightarrow1,
$$
where $K$ is an ordinary limit group and $B\le A$. The converse can fail even when the sequence splits and $K$ itself is an iterated extension of centralizers. Thus the action in $G=A\ltimes K$ matters. We give an example after the proof. The correspondence specifies precisely the additional structure on the successive ordinary groups that allows us to recover the extensions starting from $A\ast A$.

\begin{proof}
\emph{From $\Sigma_k^A$ to $\Pi_k^A$.}
Let $(E_0,\ldots,E_k)\in\Sigma_k^A$. Thus $E_0=A\ast A$ and
$$
 E_{i+1}=E_i\ast _{D_i}(D_i\times Z_i),\quad
 D_i=C_{E_i}(u_i),\quad |u_i|=\infty,\quad Z_i=\Z^{m_i},\quad m_i\ge1.
$$
Let $R_i:E_{i+1}\to E_i$ be the retraction fixing $E_i$ and killing $Z_i$. Starting with the folding map $\pi_0:E_0\to A$, define
$$
 \pi_{i+1}=\pi_i\circ R_i,\qquad N_i=\ker\pi_i.
$$
For every $a\in A$ we have $\pi_i(a)=a$. This is clear for $i=0$. If it holds for $i$, then $A\le E_i$ and $R_i$ fixes $E_i$, so
$$
 \pi_{i+1}(a)=\pi_i(R_i(a))=\pi_i(a)=a.
$$
Thus $N_i\trianglelefteq E_i$ and $N_i\cap A=1$. For $g\in E_i$ put $a=\pi_i(g)$. Then $\pi_i(a^{-1}g)=1$, so $a^{-1}g\in N_i$. This proves $E_i=A\ltimes N_i$.

Since $\pi_{i+1}|_{E_i}=\pi_i$, we have $N_i\le N_{i+1}$. If $x\in N_{i+1}$, then
$$
 \pi_i(R_i(x))=\pi_{i+1}(x)=1,
$$
so $R_i(x)\in N_i$. As $R_i$ fixes $N_i$, we obtain a retraction
$$
 r_i=R_i|_{N_{i+1}}:N_{i+1}\longrightarrow N_i.
$$
The actions are by conjugation, and $N_i$ is $A$-invariant. For $a\in A$ and $x\in N_{i+1}$ we have
$$
 r_i(a^{-1}xa)=R_i(a^{-1}xa)=a^{-1}R_i(x)a=a^{-1}r_i(x)a.
$$
Thus the triple satisfies (i) and (ii) of Definition~\ref{def:compatible}.

Put $K_i=\ker r_i$. Since $\pi_{i+1}=\pi_i\circ R_i$, $\ker R_i\le N_{i+1}$ and hence $K_i=\ker R_i$. In particular, $Z_i\le K_i$, proving (iii). We now establish the decomposition in (iv) and determine the normalizer at the same time.

Choose representatives $g_j$, $j\in J_i$, of the left cosets of $D_i$ in $E_i$, including $1$. Consider the Bass--Serre tree of
$$
 E_{i+1}=E_i\ast _{D_i}W_i,\qquad W_i=D_i\times Z_i.
$$
As in the proof of Theorem~\ref{thm:foldsteps}(iii), orbits under the kernel of a surjection are indexed by cosets of the images of the
corresponding stabilizers. Here the surjection is $R_i$ and
$$
 R_i(E_i)=E_i,\qquad R_i(W_i)=R_i(D_i)=D_i.
$$
Thus the quotient by $K_i$ is a star, possibly infinite, with central vertex represented by $E_i$ and one outer vertex represented by $g_jW_i$ for each coset $g_jD_i$. The edge $g_jD_i$ joins $E_i$ to $g_jW_i$. These representatives form a subtree mapping isomorphically onto the quotient.

Since $R_i$ fixes $E_i$, the central vertex stabilizer and all edge stabilizers in $K_i$ are trivial. Since $\ker(R_i|_{W_i})=Z_i$, the outer vertex stabilizers are
$$
 K_i\cap g_jW_i g_j^{-1}=g_jZ_i g_j^{-1}.
$$
The fundamental theorem of Bass--Serre theory~\cite{Serre} therefore gives an isomorphism induced by the inclusions,
$$
 \mathop{\ast }_{j\in J_i}(g_jZ_i g_j^{-1})\longrightarrow K_i.
$$
Indeed, the underlying graph is a tree and all amalgamating groups are trivial. The displayed factors are non-trivial and distinct, since different free factors intersect trivially. Moreover, $D_i$ centralizes $Z_i$, so every conjugate by an element of $g_jD_i$ is $g_jZ_i g_j^{-1}$. This proves (iv) and (vi).

We have $D_i\le N_{E_i}(Z_i)$. Conversely, if $gZ_ig^{-1}=Z_i$ for $g\in E_i$, the preceding distinctness implies $gD_i=D_i$, so $g\in D_i$.
Equivalently, $Z_i$ fixes the unique vertex $W_i$ of the tree, since it is non-trivial and every edge stabilizer in $K_i$ is trivial. Thus its normalizer in $E_i$ fixes $W_i$ and lies in $E_i\cap W_i=D_i$.

Finally, $D_i=C_{E_i}(u_i)$ is torsion-free abelian by Theorem~\ref{thm:finite-centralizers}(i). Indeed, $E_0$ is an $A$-limit group, and Theorem~\ref{thm:finite-centralizers} and Corollary~\ref{cor:full-limit} show inductively that each $E_i$ is one. Any abelian subgroup containing $D_i$ centralizes $u_i$ and is therefore contained in $D_i$. This proves maximality and hence (v). We have shown that $(N_i,N_{i+1},r_i)_{i=0}^{k-1}$ belongs to $\Pi_k^A$.

\medskip
\noindent\emph{From $\Pi_k^A$ to $\Sigma_k^A$.}
Let $(N_i,N_{i+1},r_i)_{i=0}^{k-1}\in\Pi_k^A$. Define
$$
 E_i=A\ltimes N_i.
$$
Since $N_i\le N_{i+1}$ is $A$-invariant with the induced action, $E_i\le E_{i+1}$. Equivariance of $r_i$ allows us to define
$$
 R_i:E_{i+1}\to E_i,\qquad R_i(an)=a r_i(n)
 \quad(a\in A,\ n\in N_{i+1}).
$$
The multiplication calculation in Theorem~\ref{thm:equidisc} shows that $R_i$ is a homomorphism. It fixes $E_i$, so it is a retraction. Uniqueness of the expression $an$ gives $\ker R_i=\ker r_i$.

We prove by induction that $E_i\in\mathcal L_A^{(i)}$ and that the steps have the required form. For $i=0$, the prescribed action gives $A\ltimes N_0\cong A\ast A$ by Proposition~\ref{prop:fold}. We use this identification throughout. Suppose the assertion holds up to $i$. Put $K_i=\ker r_i$. By compatibility there is a subgroup $Z_i\le K_i$ with $Z_i\cong\Z^{m_i}$ for some $m_i\ge1$. Moreover, $D_i=N_{E_i}(Z_i)$ is torsion-free maximal abelian and $[D_i,Z_i]=1$. Two elements of $E_i$ give the same conjugate of $Z_i$ precisely when they lie in the same left coset of its normalizer. Thus, choosing representatives $g_j$ of $E_i/D_i$ as above, we have an isomorphism
$$
 \mathop{\ast }_{j\in J_i}(g_jZ_i g_j^{-1})\longrightarrow K_i
$$
induced by the inclusions.

Since $E_i$ is non-trivial, the trivial subgroup cannot be maximal abelian. Choose $1\ne u_i\in D_i$. It has infinite order since $D_i$ is torsion-free. By induction $E_i$ is an $A$-limit group, so Theorem~\ref{thm:finite-centralizers} shows that $C_{E_i}(u_i)$ is abelian and $u_i$ has the weak BP-property. Since $D_i$ is abelian, $D_i\le C_{E_i}(u_i)$. Maximality now yields
$$
 D_i=C_{E_i}(u_i).
$$

We claim that $E_{i+1}\cong G$, where
$$
 G=E_i\ast _{D_i}(D_i\times Z_i).
$$
Since $[D_i,Z_i]=1$, multiplication gives a homomorphism $D_i\times Z_i\to E_{i+1}$ agreeing with the inclusion of $E_i$ on $D_i$. Hence there is a homomorphism $\varphi:G\to E_{i+1}$ fixing $E_i$ and identifying the copy of $Z_i$ in $G$ with $Z_i\le E_{i+1}$. Let $R_G:G\to E_i$ be the canonical retraction killing $Z_i$. The maps agree on the generators, so
$$
 R_i\circ\varphi=R_G.
$$
By the kernel calculation in the first part, applied to $G$ with the same coset representatives,
$$
 \ker R_G=\mathop{\ast }_{j\in J_i}(g_jZ_i g_j^{-1})\cong K_i.
$$
Here the factors on the left are taken in $G$. The restriction of $\varphi$ maps each of them isomorphically onto the corresponding factor in $K_i$. Since both free product decompositions are induced by the inclusions, this restriction itself is an isomorphism onto $K_i$.

We prove that $\varphi$ is an isomorphism. First, since $R_i$ is a retraction, $E_{i+1}=K_iE_i$. Indeed, $yR_i(y)^{-1}\in K_i$ for every $y\in E_{i+1}$. As $K_i$ is generated by the conjugates of $Z_i$ by elements of $E_i$, both $K_i$ and $E_i$ lie in the image of $\varphi$. Hence $\varphi$ is surjective. Next, if $x\in\ker\varphi$, then $R_G(x)=R_i(\varphi(x))=1$. Hence $x\in\ker R_G$, where $\varphi$ is injective. Thus $x=1$, proving injectivity. We conclude that
$$
 E_{i+1}\cong E_i\ast _{D_i}(D_i\times Z_i).
$$
This isomorphism respects the inclusion and the retraction. Consequently $E_{i+1}\in\mathcal L_A^{(i+1)}$ and is again an $A$-limit group by Corollary~\ref{cor:full-limit}. This completes the induction and proves that $(E_0,\ldots,E_k)\in\Sigma_k^A$.

\medskip
\noindent\emph{The two assignments are inverse.}
The constructions respect the stated isomorphisms. Indeed, an isomorphism of the first kind preserves the folding map at stage zero and commutes with the retractions, hence preserves all the kernels and their actions. An equivariant isomorphism of the second kind extends to the semidirect products by fixing $A$.

Starting with $(E_0,\ldots,E_k)$, we obtain $N_i=\ker\pi_i$. The multiplication maps $A\ltimes N_i\to E_i$, $ (a,n)\mapsto an$, are isomorphisms by the splitting proved above. They respect the inclusions and the retractions since $R_i(an)=a r_i(n)$. Conversely, starting with the compatible data, the projections $A\ltimes N_i\to A$ agree with the folding map at stage zero and satisfy $\pi_{i+1}=\pi_i\circ R_i$. Their kernels are precisely the
original $N_i$, with the original actions, and $R_i|_{N_{i+1}}=r_i$. Thus both composites recover the given sequences. For $k=0$ the correspondence simply identifies the two initial objects.
\end{proof}

\begin{example}
To illustrate the observation preceding the proof, let $A$ act trivially on $N_0$ and put $G=A\times N_0$. Choose $1\ne a\in A$ and $1\ne x\in N_0$. If $G$ were an $A$-limit group, then $C_G(x)$ would be torsion-free by Theorem~\ref{thm:finite-centralizers}(i), since $x$ has infinite order. But $a\in C_G(x)$ has finite order. Thus even the same underlying free group can give a split extension which fails to be an $A$-limit group when the action is changed.
\end{example}

\begin{example}\label{ex:twisted-action}
Let $A=C_3$. We give an example of a group $Q\in\mathcal T_{\Z}^{(1)}$ with an action of $A$ extending the prescribed action on $N_0$, such that $G=A\ltimes Q$ fails to be an $A$-limit group. In fact, we shall verify conditions (i)--(v) of Definition~\ref{def:compatible} and see
exactly where (vi) fails. This explains why the natural correspondence in Theorem~\ref{thm:correspondence} is between $\Sigma_k^A$ and
$\Pi_k^A$ for each $k\ge0$. Passing from $\LA$ to the underlying ordinary groups in $\mathcal T_{\Z}^{\ast }$ alone loses information needed
to reverse the construction.

Write $A=\langle a\mid a^3=1\rangle$ and
$$
 E_0=A\ast A=\langle a,b\mid a^3=b^3=1\rangle.
$$
Consider the folding map $\pi_0:E_0\to A$, where $\pi_0(a)=\pi_0(b)=a$. Its kernel is $N_0=\F(x,y)$, where
$$
 x=ba^{-1},\qquad y=axa^{-1}.
$$
Indeed, the basis in Proposition~\ref{prop:fold} consists here of $x$ and $b^2a^{-2}=xy$. Replacing the second generator by $x^{-1}(xy)=y$ gives the stated basis. Consequently $E_0=A\ltimes N_0$. In this example we write $\sigma_0(a)$ for conjugation in the form $n\mapsto ana^{-1}$. In the right action notation used earlier this is $n\mapsto n^{a^{-1}}$. Since $b=xa$ and $b^3=1$, we have
$$
 1=(xa)^3=x(axa^{-1})(a^2xa^{-2}),
$$
and hence
$$
 \sigma_0(a)(x)=axa^{-1}=y,\qquad
 \sigma_0(a)(y)=aya^{-1}=(xy)^{-1}.
$$
This automorphism has order three, since its cube is the identity and it moves $x$. Put $w=xy$ and $g=wa$. Then
$$
 w=b^{-1}a,\qquad g=b^{-1}a^{-1}=(ab)^{-1}.
$$
Define $u=g^3$. Since $\pi_0(g)=a$, we have $\pi_0(u)=\pi_0(g)^3=a^3=1$, so $u\in N_0$.

The word $g=(ab)^{-1}$ is cyclically reduced of length two and has infinite order. Its centralizer in $E_0$ is $\langle g\rangle$. Indeed, in the Bass--Serre tree of $A\ast A$, every element commuting with $g$ preserves its axis and acts on it by a translation. The action of the centralizer on this axis is faithful because edge stabilizers are trivial. Translation lengths are even since the two vertex types are preserved, and $g$ translates by two edges. Thus $g$ generates the centralizer. By Theorem~\ref{thm:finite-centralizers}(ii), $C_{E_0}(u)=C_{E_0}(g)=\langle g\rangle$. It follows that
$$
 C_{N_0}(u)=N_0\cap\langle g\rangle=\langle g^3\rangle=\langle u\rangle,
$$
since $\pi_0(g)$ has order three. Also $gug^{-1}=u$ and $g=wa$, so
$$
 \sigma_0(a)(u)=w^{-1}uw.
$$

Let
$$
 Z=\langle t_1,t_2\mid [t_1,t_2]=1\rangle\cong\Z^2
$$
and define
$$
 N_1=N_0\ast _{\langle u\rangle}(\langle u\rangle\times Z).
$$
Thus $N_1$ is an extension of a cyclic centralizer of $N_0\cong\F_2$. By Lemma~\ref{lem:ordinary-bp}, $u$ has the BP-property in $N_0$,
so $N_1\in\mathcal T_{\Z}^{(1)}$. Define the canonical retraction $r_0:N_1\to N_0$ by
$$
 r_0(x)=x,\qquad r_0(y)=y,\qquad r_0(t_1)=r_0(t_2)=1.
$$
Define $M:Z\to Z$ by
$$
 M(t_1)=t_2,\qquad M(t_2)=t_1^{-1}t_2^{-1}.
$$
Since $Z$ is abelian, $M(t_1^{-1}t_2^{-1})=t_1$. Thus $M$ cyclically permutes these three elements and is an automorphism of order three.

We extend the action to $N_1$ by putting
$$
 \sigma_1(a)|_{N_0}=\sigma_0(a),\qquad
 \sigma_1(a)(t)=w^{-1}M(t)w\quad(t\in Z).
$$
To check that this defines an endomorphism, observe that the images of $t_1,t_2$ commute, and both commute with $w^{-1}uw=\sigma_0(a)(u)$, since $Z$ centralizes $u$. Hence all the defining relations are preserved.

Write $\sigma=\sigma_0(a)$ and $\tau=\sigma_1(a)$. For $t\in Z$, successive applications of the formula give
$$
 \begin{aligned}
 \tau^2(t)&=(w\sigma(w))^{-1}M^2(t)(w\sigma(w)),\\
 \tau^3(t)&=(w\sigma(w)\sigma^2(w))^{-1}M^3(t)
                 (w\sigma(w)\sigma^2(w)).
 \end{aligned}
$$
But $w\sigma(w)\sigma^2(w)=(wa)^3=g^3=u$. Since $M^3(t)=t$ and $u$ commutes with $t$, we get $\tau^3(t)=t$. On $N_0$ the cube of $\tau$ is already the identity. Thus $\tau^3$ fixes all generators of $N_1$, and $\tau$ is an automorphism of order three. This gives the required action of $A$ on $N_1$.

The retraction $r_0$ is $A$-equivariant. This is clear on $N_0$, and for $t\in Z$ we have
$$
 r_0(\sigma_1(a)(t))=r_0(w^{-1}M(t)w)=1=\sigma_0(a)(r_0(t)).
$$
Hence $(N_0,N_1,r_0)$ satisfies (i) and (ii) of Definition~\ref{def:compatible}. Put $E_1=A\ltimes N_1$ for this action and $K=\ker r_0$. By construction $Z=\langle t_1,t_2\rangle \cong\Z^2$ and $Z\le K$, proving (iii).

Choose a set $\{n_j:j\in J\}$ of representatives of the left cosets of $\langle u\rangle$ in $N_0$, including $1$. Since $r_0$ is the
canonical retraction of the above amalgam, the kernel calculation in the first part of the proof of Theorem~\ref{thm:correspondence},
with $N_0$ as the base group, gives
$$
 K=\mathop{\ast }_{j\in J}n_jZn_j^{-1}.
 \eqno(\ast )
$$
We show that these factors are precisely the distinct conjugates of $Z$ by elements of $E_0$. Recall that $g=wa$. Hence
$$
 gt_1g^{-1}=w\sigma_1(a)(t_1)w^{-1}=t_2,\qquad
 gt_2g^{-1}=t_1^{-1}t_2^{-1}.
$$
In particular, $gZg^{-1}=Z$. Moreover, $\pi_0(g)=a$, so $E_0=N_0\langle g\rangle$. Consequently every conjugate of $Z$ by an element of $E_0$ is a conjugate by an element of $N_0$. Since $\langle u\rangle$ centralizes $Z$, each such conjugate occurs in $(\ast )$. Distinct factors in $(\ast )$ intersect trivially and are non-trivial, so they are distinct subgroups. Thus $(\ast )$ proves (iv).

Put $D=N_{E_0}(Z)$. We have just seen that $\langle g\rangle\le D$. Also $(\ast )$ gives $N_{N_0}(Z)=\langle u\rangle$, since the conjugates
$nZn^{-1}$ are distinct exactly when the cosets $n\langle u\rangle$ are distinct. Let $h\in D$. Since $E_0=N_0\langle g\rangle$ and
$g^3\in N_0$, we may write
$$
 h=ng^j,\qquad n\in N_0,\quad j\in\{0,1,2\}.
$$
Both $h$ and $g$ normalize $Z$, so $n=hg^{-j}$ also normalizes $Z$. Therefore
$$
 n\in N_{N_0}(Z)=\langle u\rangle=\langle g^3\rangle.
$$
It follows that $h\in\langle g\rangle$, proving $D=\langle g\rangle$. Thus $D$ is torsion-free abelian. Moreover, $C_{E_0}(g)=\langle g\rangle$,
so $D$ is maximal abelian in $E_0$. This proves (v).

However, $g\in D$ and $t_1\in Z$, whereas
$$
 gt_1g^{-1}=t_2\ne t_1.
$$
Thus $[D,Z]\ne1$, and (vi) fails for this choice of $Z$.

Finally, both $g$ and $t_1$ centralize the infinite-order element $u=g^3$, although they do not commute with each other. Hence $C_{E_1}(u)$ is non-abelian. By Theorem~\ref{thm:finite-centralizers}(i), $E_1$ cannot be an $A$-limit group. In particular, $E_1\notin\LA$. This also rules out any other choice of subgroup witnessing compatibility. Indeed, if $(N_0,N_1,r_0)$ were $A$-compatible, Theorem~\ref{thm:correspondence} would give $E_1\in\LA$. Taking $Q=N_1$ and $G=E_1$ completes the example.
\end{example}

\section{Embeddings into split $A$-limit groups}\label{sec:split-embedding}

As before, let $A$ be a non-trivial finite group of odd order $q$. Put $H_A=A\ast A$ and $F=\ker\pi\cong\F_{q-1}$, where $\pi:H_A\to A$ is the folding homomorphism. Recall from Theorem~\ref{thm:virtual-limit} that every $A$-limit group $L$ is virtually an ordinary limit group. More precisely, there is an exact sequence
$$
 1\longrightarrow N\longrightarrow L\longrightarrow B\longrightarrow1,
$$
where $N$ is an ordinary limit group and $B\le A$. In general this sequence need not split. We show that we can enlarge $L$ to an $A$-limit group which splits over $A$ with an ordinary limit group as its kernel.

\begin{theorem}\label{thm:split-embedding}
Every $A$-limit group $L$ embeds in an $A$-limit group $\widehat L=A\ltimes Q$, where $Q$ is an ordinary limit group.
\end{theorem}

\begin{proof}
Choose a discriminating sequence of homomorphisms $f_n:L\to H_A$. Since $L$ is finitely generated and $A$ is finite, there are only finitely many homomorphisms $L\to A$. Passing to an infinite subsequence and renumbering, we may therefore assume that
$$
 \pi\circ f_n=\psi:L\to A\qquad(n\ge1)
$$
for a fixed homomorphism $\psi$. The subsequence still discriminates $L$. Put $U=L\ast H_A$. By the universal property of the free product, for
each $n$ there is a homomorphism $\widehat f_n:U\to H_A$ such that
$$
 \widehat f_n|_L=f_n,\qquad \widehat f_n|_{H_A}=\mathrm{id}_{H_A}.
$$

We claim that, after passing to a further subsequence, for each $w\in U$ either $\widehat f_n(w)=1$ for all sufficiently large $n$ or
$\widehat f_n(w)\ne1$ for all sufficiently large $n$. The bound may depend on $w$.

We prove this by a diagonal argument. Since $U$ is finitely generated, it is countable. Write $U=\{w_1,w_2,w_3,\ldots\}$. We construct nested
infinite subsets of the natural numbers
$$
 I_1\supseteq I_2\supseteq I_3\supseteq\cdots
$$
as follows. First consider $w_1$. At least one of the sets
$$
 \{n:\widehat f_n(w_1)=1\},\qquad
 \{n:\widehat f_n(w_1)\ne1\}
$$
is infinite. Choose such an infinite set as $I_1$. Next consider $w_2$ and choose $I_2$ to be an infinite one of the two sets
$$
 \{n\in I_1:\widehat f_n(w_2)=1\},\qquad
 \{n\in I_1:\widehat f_n(w_2)\ne1\}.
$$
Continuing in this way, we obtain the required chain with the property that for each $j$ either
$$
 \widehat f_n(w_j)=1\quad\hbox{for every }n\in I_j
$$
or
$$
 \widehat f_n(w_j)\ne1\quad\hbox{for every }n\in I_j.
$$
Now choose $n_1<n_2<n_3<\cdots$ with $n_j\in I_j$. This is possible because each $I_j$ is infinite. For fixed $j$ and all $\ell\ge j$,
we have $n_\ell\in I_\ell\subseteq I_j$. Thus the sequence $(\widehat f_{n_\ell})_{\ell\ge1}$ has the asserted property for $w_j$,
and hence for every $w\in U$. We renumber this subsequence and the corresponding restrictions to $L$.

Put
$$
 M=\{w\in U:\widehat f_n(w)=1\text{ for all sufficiently large }n\}.
$$
Then $M$ is normal in $U$. To obtain maps on $U/M$, we need a single bound beyond which $\widehat f_n$ kills all of $M$. Recall that $H_A$ is equationally Noetherian by~\cite[Corollary~C]{GH}, since $A$ is finite and hence equationally Noetherian. Write $U=\langle u_1,\ldots,u_d\rangle$.
For each $w\in M$ choose a word $\overline w(x_1,\ldots,x_d)$ in the free group on $x_1,\ldots,x_d$ such that
$$
 w=\overline w(u_1,\ldots,u_d).
$$
Consider the system of equations
$$
 S=\{\overline w(x_1,\ldots,x_d)=1:w\in M\}.
$$
By equational Noetherianity there are finitely many elements $v_1,\ldots,v_s\in M$ such that $S$ and its finite subsystem
$$
 S_0=\{\overline v_j(x_1,\ldots,x_d)=1:1\le j\le s\}
$$
have the same solution set in $H_A^d$.

Put $W=\{v_1,\ldots,v_s\}\subseteq M$. Let $\varphi:U\to H_A$ be any homomorphism such that $\varphi(v_j)=1$ for $1\le j\le s$. Then $(\varphi(u_1),\ldots,\varphi(u_d))$ is a solution of $S_0$, and hence of $S$. Thus, for every $w\in M$,
$$
 \varphi(w)=\overline w(\varphi(u_1),\ldots,\varphi(u_d))=1.
$$
The converse follows from $W\subseteq M$. In other words, for every such homomorphism we have
$$
 M\subseteq\ker\varphi\quad\Longleftrightarrow\quad W\subseteq\ker\varphi.
$$

By the definition of $M$, each $v_j\in W$ satisfies $\widehat f_n(v_j)=1$ for all sufficiently large $n$. Since $W$ is finite, there is an integer $n_0$ such that
$$
 \widehat f_n(v_j)=1\qquad(1\le j\le s,\ n\ge n_0).
$$
Consequently $M\subseteq\ker\widehat f_n$ for every $n\ge n_0$. Thus all these homomorphisms factor through $\widehat L=U/M$, giving well-defined homomorphisms
$$
 f_n^{\ast}:\widehat L\longrightarrow H_A,\qquad
 f_n^{\ast}(wM)=\widehat f_n(w)\qquad(n\ge n_0).
$$
The group $\widehat L$ is finitely generated. If $wM\ne1$, then $w\notin M$, so $\widehat f_n(w)$ is not eventually trivial.
By our choice of subsequence, $\widehat f_n(w)\ne1$ for every sufficiently large $n$. Taking the largest bound for any finite set
of non-identity elements shows that the maps $f_n^{\ast}$ discriminate $\widehat L$. Hence $\widehat L$ is an $A$-limit group by Theorem~\ref{thm:marked}.

Both natural maps $L\to\widehat L$ and $H_A\to\widehat L$ are injective. Indeed, if $w\in M\cap L$, then $f_n(w)=\widehat f_n(w)=1$ for all sufficiently large $n$. Since the maps $f_n$ discriminate $L$, this implies $w=1$. Similarly, $M\cap H_A=1$, since every $\widehat f_n$ fixes $H_A$
pointwise. We henceforth identify both groups with their images.

Define $\alpha:U\to A$ by
$$
 \alpha|_L=\psi,\qquad \alpha|_{H_A}=\pi.
$$
Since $\pi\circ f_n=\psi$, the maps $\pi\circ\widehat f_n$ and $\alpha$ agree on both free factors. Hence $\pi\circ\widehat f_n=\alpha$ for every $n$. For $w\in M$, choose $n$ with $\widehat f_n(w)=1$. Then $\alpha(w)=1$, proving $M\subseteq\ker\alpha$. Consequently $\alpha$ induces an epimorphism
$$
 \widehat\alpha:\widehat L\longrightarrow A,\qquad
 \widehat\alpha(wM)=\alpha(w).
$$
Its restriction to $A\le H_A\le\widehat L$ is the identity, where we identify $A$ with the first free factor of $H_A$. Thus this inclusion is a section of $\widehat\alpha$. Putting $Q=\ker\widehat\alpha$, we obtain $\widehat L=A\ltimes Q$.

Since $\widehat L$ is finitely generated and $[\widehat L:Q]=|A|$ is finite, $Q$ is finitely generated. For $n\ge n_0$ put
$$
 \lambda_n=f_n^{\ast}|_Q:Q\longrightarrow F\cong\F_{q-1}.
$$
To see why the image lies in $F$, recall that $\pi\circ\widehat f_n=\alpha$. Passing to the quotient gives $\pi\circ f_n^{\ast}=\widehat\alpha$. Thus for $x\in Q$,
$$
 \pi(f_n^{\ast}(x))=\widehat\alpha(x)=1.
$$
Moreover, $\widehat\alpha|_{H_A}=\pi$, so $Q\cap H_A=F$. Since $\widehat f_n$ fixes $H_A$, we have $f_n^{\ast}(h)=h$ for every $h\in H_A$. In particular, $\lambda_n(u)=u$ for every $u\in F$. Thus each $\lambda_n:Q\to F$ is a retraction.

We claim that each $\lambda_n$ is $A$-equivariant. Indeed, $f_n^{\ast}$ fixes every element of $A\le H_A$, so for $a\in A$ and $x\in Q$,
$$
 \begin{aligned}
 \lambda_n(a^{-1}xa)
 &=f_n^{\ast}(a)^{-1}f_n^{\ast}(x)f_n^{\ast}(a)\\
 &=a^{-1}f_n^{\ast}(x)a=a^{-1}\lambda_n(x)a.
 \end{aligned}
$$

Finally, we verify directly that the maps $\lambda_n$ discriminate $Q$. Let $1\ne x\in Q$ and choose a pre-image $w\in U$ with $wM=x$. Then $w\notin M$, so $\widehat f_n(w)\ne1$ for all sufficiently large $n$. More generally, let $T=\{x_1,\ldots,x_s\}\subseteq Q\setminus\{1\}$ be finite and choose $w_j\in U$ with $x_j=w_jM$. For all sufficiently large $n$ we have simultaneously
$$
 \widehat f_n(w_j)\ne1\qquad(1\le j\le s).
$$
Consequently $\lambda_n(x_j)=f_n^{\ast}(x_j)=\widehat f_n(w_j)\ne1$ for every $j$ and all such $n$. Since $q\ge3$, the free group $F$ is non-abelian. Hence $Q$ is finitely generated and fully residually free, and is therefore an ordinary limit group.
\end{proof}

We now explain how Theorems~\ref{thm:correspondence} and \ref{thm:split-embedding} can be used together. Recall that
$$
 H_A=E_0=A\ltimes F,\qquad F=N_0=\ker\pi\cong\F_{q-1}.
$$
We continue to write $x^a=a^{-1}xa$. The proof of Theorem~\ref{thm:split-embedding} gives more than its statement. Indeed, we have embeddings
$$
 L\longrightarrow\widehat L=A\ltimes Q,\qquad H_A\le\widehat L,
$$
where $F\leq Q$, the action of $A$ on $Q$ extends its action on $F$, and there is a discriminating sequence of $A$-equivariant retractions $\lambda_n:Q\to F$. We shall use all these properties.

Since $Q$ is an ordinary limit group, the embedding theorem of Kharlampovich and Myasnikov, in the form recalled in the proof of Theorem~\ref{thm:km-case}, gives an embedding of $Q$ into an ordinary iterated extension of centralizers. To apply Theorem~\ref{thm:correspondence},
we need to choose both the target and the embedding with some care. The target must occur as the last group $N_k$ of a sequence in
$\Pi_k^A$, and the embedding must respect the given actions. Example~\ref{ex:twisted-action} shows why the first requirement matters even when the action on the target extends the prescribed action on $F$.\\

{\bf Problem} (Equivariant embedding conjecture):  Let $Q$ be a finitely generated group containing $F$. Suppose that $A$ acts on $Q$, extending its action on $F$, and that $Q$ admits a discriminating sequence of $A$-equivariant retractions onto $F$. Then for some $k\ge0$ there is a sequence in $\Pi_k^A$ and an embedding
$$
 j:Q\longrightarrow N_k
$$
such that
$$
 j|_F=\mathrm{id}_F,\qquad j(x^a)=j(x)^a\quad(x\in Q,\ a\in A).
$$

Here $Q$ is automatically an ordinary limit group, since $F$ is non-abelian free. Also $A\ltimes Q$ is an $A$-limit group by Theorem~\ref{thm:equidisc}. For $k=0$ the target is $F$ itself.\\

\begin{proposition}\label{prop:two-embeddings}
For a given $Q$ as above, the conclusion of the equivariant embedding conjecture is equivalent to the existence of a sequence
$(E_0,\ldots,E_k)\in\Sigma_k^A$ and an embedding
$$
 J:A\ltimes Q\longrightarrow E_k
$$
such that $J|_{H_A}=\mathrm{id}_{H_A}$ and $\pi_k(J(ax))=a$ for all $a\in A$ and $x\in Q$.
\end{proposition}

\begin{proof}
Suppose first that $j$ exists. By Theorem~\ref{thm:correspondence} the given sequence determines a sequence in $\Sigma_k^A$ with
$$
 E_i=A\ltimes N_i,\qquad \pi_i(an)=a.
$$
In particular $E_k\in\LA$. Every element of $A\ltimes Q$ has a unique expression $ax$, where $a\in A$ and $x\in Q$. Define
$$
 J(ax)=a j(x).
$$
For $a,b\in A$ and $x,y\in Q$, we have $(ax)(by)=abx^by$. Consequently
$$
 \begin{aligned}
 J((ax)(by))&=abj(x^by)=abj(x^b)j(y)=abj(x)^bj(y)\\
 &=ab(b^{-1}j(x)b)j(y)=a j(x)b j(y)=J(ax)J(by).
 \end{aligned}
$$
Since $j(x)\in N_k=\ker\pi_k$, we have $\pi_k(J(ax))=a$. Thus $J(ax)=1$ implies first $a=1$ and then $j(x)=1$, whence $x=1$.
Finally, every element of $H_A$ is of the form $au$ with $u\in F$, and $J(au)=aj(u)=au$.

Conversely, suppose $J$ exists. Put $N_i=\ker\pi_i$ and $r_i=R_i|_{N_{i+1}}$. By Theorem~\ref{thm:correspondence} these
groups and retractions give a sequence in $\Pi_k^A$. For $x\in Q$, the projection condition gives $\pi_k(J(x))=1$. Hence
$j=J|_Q$ is an embedding into $N_k$. It fixes $F$ because $J$ fixes $H_A$. For the same reason $J(a)=a$, so
$$
 j(x^a)=J(a^{-1}xa)=a^{-1}J(x)a=j(x)^a.
$$
The two constructions are inverse since $J(ax)=aJ(x)$.
\end{proof}

\begin{corollary}\label{cor:embedding-consequence}
For finite $A$ of odd order, the equivariant embedding conjecture implies the BP-centralizer embedding conjecture.
\end{corollary}

\begin{proof}
Let $L$ be an $A$-limit group. Apply Theorem~\ref{thm:split-embedding} and denote the resulting embedding by $\iota:L\to A\ltimes Q$.
The proof of that theorem gives precisely the retractions required above. Assuming the equivariant embedding conjecture, apply Proposition~\ref{prop:two-embeddings} to this $Q$. Then
$$
 L\xrightarrow{\iota} A\ltimes Q\xrightarrow{J} E_k
$$
is an embedding into a member of $\LA=\TA$, where the equality follows from Theorem~\ref{thm:finite-equality}.
\end{proof}

The equivalence in Proposition~\ref{prop:two-embeddings} concerns the two embeddings $j$ and $J$. The original conjecture, applied to
$A\ltimes Q$, asks only for an embedding into a member of $\TA$. By Proposition~\ref{prop:enlarge-base} we may arrange that the sequence
starts at $H_A$. To deduce the converse of Corollary~\ref{cor:embedding-consequence}, we would still have to arrange that the embedding fixes the specified $H_A$ and respects the projections. The argument above leaves this question open.

\section{The last group of an $A$-compatible sequence}\label{sec:last-group}

We turn to the choice of the target of $j$. Suppose $F\le N$ and $A$ acts on $N$, extending its prescribed action on $F$. Put
$$
 E=A\ltimes N,\qquad p:E\to A,\quad p(an)=a.
$$
Thus $E$ contains the specified subgroup $H_A=A\ltimes F$ and $p|_{H_A}=\pi$. We ask when $N$ occurs as the last group of a sequence
in $\Pi_k^A$ for some $k$. As in Section~\ref{sec:equivariant}, we allow an $A$-equivariant isomorphism fixing $F$ pointwise.

We use the notation
$$
 \langle H_A,t_1,\ldots,t_m\mid S\rangle
$$
for the quotient of the free product of $H_A$ and the free group on the displayed letters by the normal closure of $S$. Thus all relations already
holding in $H_A$ are understood.

\begin{theorem}\label{thm:target-presentation}
The group $N$ is the last group of an $A$-compatible sequence if and only if the following conditions hold.
\begin{enumerate}
\item[(i)] For every infinite-order element $v\in E$, $C_E(v)$ is abelian.
\item[(ii)] There exist $t_1,\ldots,t_m\in N$ and finite sets of
words $W_1,\ldots,W_m$ such that
$$
 E=\langle H_A,t_1,\ldots,t_m\mid
       [t_i,w]=1,\ w\in W_i,\ 1\le i\le m\rangle.
$$
Each word in $W_i$ uses only elements of $H_A$ and the letters $t_1,\ldots,t_{i-1}$ and their inverses. The subgroup generated by
the values of $W_i$ contains an element of infinite order.
\end{enumerate}
\end{theorem}

Note that the equality in (ii) means  the natural map from the displayed group to $E$, fixing $H_A$ and sending each letter to the specified
element, is an isomorphism. We allow $m=0$.

\begin{proof}
Suppose first that $N=N_k$. By Theorem~\ref{thm:correspondence} we may identify $E$ with $E_k$, where $(E_0,\ldots,E_k)\in\Sigma_k^A$
and $p=\pi_k$. Each $E_i$ is an $A$-limit group. Thus (i) follows from Theorem~\ref{thm:finite-centralizers}.

Consider one step
$$
 E_{i+1}=E_i\ast _{D_i}(D_i\times Z_i),\qquad
 D_i=C_{E_i}(u_i),\quad |u_i|=\infty,\quad Z_i\cong\Z^{m_i}.
$$
We recall why $D_i$ is finitely generated. By Theorem~\ref{thm:finite-equality}, $E_i\in\TA$. In a construction
using cyclic centralizers, Claim~1 in the proof of that theorem gives three possibilities for an infinite-order centralizer. It is
cyclic, conjugate to the new free abelian factor enlarged by the amalgamating cyclic group, or conjugate to an infinite-order
centralizer in the preceding group. At the initial free product of finite groups such centralizers are cyclic. Induction gives finite
generation in all cases.

Choose a finite generating set $W$ of $D_i$ containing $u_i$ and a basis $z_1,\ldots,z_{m_i}$ of $Z_i$. To obtain a presentation over
$E_i$, adjoin the $z_j$ and impose
$$
 [z_j,w]=1\quad(w\in W),\qquad [z_j,z_\ell]=1\quad(\ell<j).
$$
Indeed, the first relations make every $z_j$ commute with all of $D_i$. The second give a homomorphism from $Z_i$ into the presented group.
The commuting images give a homomorphism from $D_i\times Z_i$ agreeing with the inclusion on $D_i$. The universal property of the amalgam
therefore gives the inverse to the natural map onto $E_{i+1}$.

Write each member of $W$ as a word in the generators already available. For $z_j$ use the list $W\cup\{z_1,\ldots,z_{j-1}\}$. Its values
generate a subgroup containing $u_i$. Also $\pi_{i+1}(z_j)=1$, since $R_i(z_j)=1$, and all later projections extend $\pi_{i+1}$.
Thus every new letter belongs to $N$. Listing the letters from all steps in this order proves (ii).

Conversely, assume (i) and (ii). Start with $B_0=H_A$. Let $B_i$ be the group defined by the first $i$ letters and their displayed
relations. Interpret the words of $W_i$ in $B_{i-1}$ and put $D_i=\langle W_i\rangle\le B_{i-1}$ for this proof. Then
$$
 B_i=B_{i-1}\ast _{D_i}(D_i\times\langle t_i\rangle),
 \qquad \langle t_i\rangle\cong\Z.
$$
Indeed, a homomorphism on $B_{i-1}$ extends in either description exactly by choosing the image of $t_i$ to commute with the image of
$D_i$. The normal form theorem for amalgams~\cite{Serre} embeds both factors. Repeating this argument identifies each $B_i$ with a subgroup
of $B_m=E$. In particular $t_i$ has infinite order in $E$.

We show that each $D_i$ is a full centralizer in $B_{i-1}$. First,
$$
 C_{B_{i-1}}(t_i)=D_i,
$$
where the left side denotes the elements of $B_{i-1}$ commuting with $t_i$ in $B_i$. Indeed, $D_i$ commutes with $t_i$ by construction.
For $b\in B_{i-1}\setminus D_i$, the word $t_i b t_i^{-1}b^{-1}$ is reduced, since all four syllables lie outside $D_i$. It is therefore
non-trivial in $B_i$ and hence in $E$.

Choose $u_i\in D_i$ of infinite order, as allowed by (ii). We claim that
$$
 D_i=C_{B_{i-1}}(u_i).
$$
We use (i) twice. First, $D_i\le C_E(t_i)$ and this centralizer is abelian. Thus each member of $D_i$ commutes with $u_i$. Conversely,
if $b\in B_{i-1}$ commutes with $u_i$, then both $b$ and $t_i$ belong to the abelian group $C_E(u_i)$. Hence $b$ commutes with $t_i$, so
the preceding equality gives $b\in D_i$.

It follows that $(B_0,\ldots,B_m)\in\Sigma_m^A$. Indeed, beginning with $H_A$, Theorem~\ref{thm:finite-centralizers} and Corollary~\ref{cor:full-limit} give the weak BP-property and the $A$-limit property successively. The final projection agrees with $p$ on $H_A$ and sends every $t_i$ to $1$, just as $p$ does since $t_i\in N$. The two maps therefore coincide. Their common kernel is $N$, with its given action. Theorem~\ref{thm:correspondence} now
gives the required sequence. If $m=0$, we simply have $E=H_A$ and $N=F$.
\end{proof}

The criterion refers only to the given action and a presentation of $A\ltimes N$. Finding such a presentation is a separate problem. We next derive a condition that can sometimes be checked by a single matrix calculation.\\

For any group $G$ write $G_{\rm ab}=G/[G,G]$ additively and denote the image of $x$ by $[x]$. Thus $[xy]=[x]+[y]$ and $[hxh^{-1}]=[x]$ for $h,x\in G$. If $h$ belongs to a larger group normalizing $G$, conjugation by $h$ may act non-trivially on $G_{\rm ab}$.

In particular, $A$ acts on $N_{\rm ab}$ since every automorphism preserves $[N,N]$. To keep the left cosets of Theorem~\ref{thm:foldsteps},
we write the induced action on this abelian group on the left. Explicitly,
$$
 a\cdot[x]=[axa^{-1}]=[x^{a^{-1}}].
$$
Thus $(ab)\cdot[x]=a\cdot(b\cdot[x])$. This convention uses the same conjugation action as before.

An abelian group $M$ with such an action is a module over the integral group ring $\Z A$.
The module operation is simply
$$
 \left(\sum_{a\in A}n_a a\right)v=\sum_{a\in A}n_a(a\cdot v).
$$

For $P\le A$, let $\Z[A/P]$ be the free abelian group with basis $e_{cP}$ indexed by the left cosets of $P$, with $a\cdot e_{cP}=e_{acP}$. This makes sense for any subgroup $P$. For $P=A$ we obtain one copy of $\Z$ with trivial action. For $P=1$ we obtain $\Z A$ with its usual action by left multiplication.

\begin{proposition}\label{prop:permutation}
Suppose $N=N_k$ for a sequence in $\Pi_k^A$. In the corresponding sequence in $\Sigma_k^A$, write
$$
 E_{i+1}=E_i\ast _{D_i}(D_i\times Z_i),\qquad
 Z_i\cong\Z^{m_i},\qquad P_i=\pi_i(D_i)\le A.
$$
The inclusion $F\le N$ induces a split injection on abelianizations, and we have an isomorphism of $\Z A$-modules
$$
 N_{\rm ab}\cong F_{\rm ab}\oplus
       \bigoplus_{i=0}^{k-1}\Z[A/P_i]^{m_i}.
$$
Here the exponent denotes a direct sum of $m_i$ copies. In particular, $N_{\rm ab}/F_{\rm ab}$ has an integral basis permuted by $A$.
\end{proposition}

\begin{proof}
We first compute the abelianization of a single amalgam
$$
 V=U\ast _C(C\times Z),\qquad Z\cong\Z^m.
$$
There is a natural isomorphism $V_{\rm ab}\cong U_{\rm ab}\oplus Z$. Indeed, the inclusions induce a surjection from the direct sum onto
$V_{\rm ab}$ since $U$ and $Z$ generate $V$. For the inverse, send $u\in U$ to $([u],0)$ and $(c,z)\in C\times Z$ to $([c],z)$, writing the second coordinate additively. These maps agree on $C$, so they induce a homomorphism on $V$. Its target is abelian, so it factors through $V_{\rm ab}$. The two maps are inverse on the generators. In particular each new basis element contributes an independent infinite cyclic summand.

Fix $i$ and choose a basis $z_1,\ldots,z_{m_i}$ of $Z_i$. Theorem~\ref{thm:foldsteps}(iii) gives exactly the amalgams to which we must apply this calculation. Recall from its proof that for each representative $c$ of a left coset of $P_i$, the new direct factor is $cZ_ic^{-1}$. Thus, as an abelian group, $(N_{i+1})_{\rm ab}$ is the direct sum of $(N_i)_{\rm ab}$ and the infinite cyclic groups generated by
$$
 [cz_jc^{-1}]\qquad(1\le j\le m_i)
$$
for the chosen representatives $c$. This proves both generation and independence. The old summand is the image of the inclusion, which
also has the $A$-equivariant left inverse induced by $r_i$.

It remains to determine how $A$ acts on the displayed basis. We show that the class $[cz_jc^{-1}]$ depends only on $cP_i$ and $j$. Take $b\in P_i$ and choose $d\in D_i$ with $\pi_i(d)=b$. Then $n=bd^{-1}\in N_i$. Since $d$ centralizes $Z_i$, we have
$$
 bz_jb^{-1}=ndz_jd^{-1}n^{-1}=nz_jn^{-1}.
$$
Conjugating by $c$ gives
$$
 (cb)z_j(cb)^{-1}=(cnc^{-1})(cz_jc^{-1})(cnc^{-1})^{-1}.
$$
Here $cnc^{-1}\in N_i\le N_{i+1}$, so this last conjugation disappears in $(N_{i+1})_{\rm ab}$. Consequently we may write
$v(cP_i,j)=[cz_jc^{-1}]$. For $a\in A$,
$$
 a\cdot v(cP_i,j)=[(ac)z_j(ac)^{-1}]=v(acP_i,j).
$$
For each fixed $j$, sending $e_{cP_i}$ to $v(cP_i,j)$ therefore identifies one copy of $\Z[A/P_i]$ with the corresponding summand.
This proves
$$
 (N_{i+1})_{\rm ab}\cong(N_i)_{\rm ab}\oplus\Z[A/P_i]^{m_i}
$$
as $\Z A$-modules. Iterating from $N_0=F$ proves the formula, including the specified inclusion of $F_{\rm ab}$. For $k=0$ the additional direct sum is zero.
\end{proof}

\begin{remark}
The group ring records the permutation of the new generators. The calculation uses only Theorem~\ref{thm:foldsteps} and the universal properties of amalgams and abelianization. For example, in a permuted basis the trace of $a$ counts the basis elements fixed by $a$. Thus, if the inclusion on abelianizations is injective and some $a\in A$ has negative trace on
$(N_{\rm ab}/F_{\rm ab})\otimes_{\Z}\mathbb Q$, the given $N$ cannot be the last group of an $A$-compatible sequence.
\end{remark}

\begin{example}
Let $A=C_3$ and use $a,b,x,y$ from Example~\ref{ex:twisted-action}. First extend $C_{H_A}(x)$ by a single generator $t$. As in that
example, $x=ba^{-1}$ translates by two edges, so $C_{H_A}(x)=\langle x\rangle$. Since $\pi(x)=1$, we have $P_0=1$. Put $t_0=t$, $t_1=ata^{-1}$ and $t_2=a^2ta^{-2}$. Conjugation by $a$ sends $x$ to $y$ and $y$ to $(xy)^{-1}$. Hence Theorem~\ref{thm:foldsteps} gives
$$
 N_1=\langle x,y,t_0,t_1,t_2\mid
 [t_0,x]=[t_1,y]=[t_2,(xy)^{-1}]=1\rangle.
$$
All three relations disappear on abelianization. Thus $(N_1)_{\rm ab}$ is free abelian of rank five. Modulo $F_{\rm ab}$ the three remaining
basis elements are permuted cyclically, since $a^3=1$. We obtain one copy of $\Z[C_3]$, as predicted.

Now apply the same test to the different extension in Example~\ref{ex:twisted-action}. There $(N_1)_{\rm ab}/F_{\rm ab}$ has basis $[t_1],[t_2]$ by the single-amalgam calculation above. The conjugation by $w$ disappears because $w\in F$. Hence $a$ sends $[t_1]$ to $[t_2]$ and $[t_2]$ to $-[t_1]-[t_2]$. Its matrix is
$$
 \begin{pmatrix}0&-1\\1&-1\end{pmatrix}.
$$
The trace is $-1$. This gives a second proof that the specified action cannot occur at the end of an $A$-compatible sequence of any length.
\end{example}

In the case when the difference between the first Betti numbers is equal to one, we have a necessary and sufficient condition for $N$ to be the last group of some $A$-compatible sequence.

Write $b_1(G)=\dim_{\mathbb Q}(G_{\rm ab}\otimes_{\Z}\mathbb Q)$ for the first Betti number of a group $G$. Since $F$ is free of rank $q-1$, Proposition~\ref{prop:permutation} gives
$$
 b_1(N)-b_1(F)=b_1(N)-(q-1)=\sum_{i=0}^{k-1}m_i[A:P_i].
$$
When the difference is one, this necessary condition determines the number of steps, the rank of the new factor and the image of the centralizer. We can then describe the group and its action explicitly.

\begin{proposition}\label{prop:one-rank}
Suppose $b_1(N)-b_1(F)=1$. Then $N$ occurs as the last group of an $A$-compatible sequence if and only if there exist $h\in H_A$ and $t\in N$ satisfying the following conditions.
\begin{enumerate}
\item[(i)] The element $h$ has infinite order,
$C_{H_A}(h)=\langle h\rangle$, and $a=\pi(h)$ generates $A$.
\item[(ii)] With the specified copy of $F$, the group $N$ has the presentation
$$
 N=\langle F,t\mid [t,h^q]=1\rangle.
$$
\item[(iii)] Putting $u=ha^{-1}\in F$, we have
$$
 ata^{-1}=u^{-1}tu.
$$
\end{enumerate}
Moreover, whenever these conditions hold, $A$ is cyclic and $N=N_1$ for an $A$-compatible sequence of length one.
\end{proposition}

\begin{proof}
Suppose first that $N=N_k$. Each summand in the rank formula is a positive integer. Thus $k=1$, $m_0=1$ and $P_0=A$. Consequently
$$
 E_1=H_A\ast _D(D\times\langle t\rangle),\qquad
 D=C_{H_A}(v),\quad |v|=\infty,\quad \pi(D)=A.
$$
Recall why $D$ is infinite cyclic. In the Bass--Serre tree of $H_A$ the vertex stabilizers are finite, so $v$ acts by translation on its
axis. Each element commuting with $v$ preserves this axis and acts there by a translation, since a reflection would invert the translation
by $v$. The action of $D$ on the axis is faithful because edge stabilizers are trivial. Hence $D$ is isomorphic to a non-zero subgroup
of $\Z$. Write $D=\langle h\rangle$. Since $v$ is a power of $h$, every element centralizing $h$ centralizes $v$. This proves $C_{H_A}(h)=\langle h\rangle$.

Since $\pi(D)=A$, the element $a=\pi(h)$ generates $A$ and has order $q$. Therefore $\pi(h^n)=1$ exactly when $q$ divides $n$, and
$$
 D\cap F=\langle h^q\rangle.
$$
There is only one coset of $P_0$ in $A$. Thus Theorem~\ref{thm:foldsteps}(iii), with representative $1$, gives
$$
 N_1=F\ast _{\langle h^q\rangle}
       (\langle h^q\rangle\times\langle t\rangle).
$$
For clarity, we can also see this identification directly. In a word in $H_A$ and $t$, use $ct=(ctc^{-1})c$ and the analogous formula for $t^{-1}$ to move all $H_A$-letters to the right. If the word is in the kernel of the extended folding map, the final $H_A$-element belongs to $F$. For each $c\in H_A$, choose $d\in D$ with $\pi(d)=\pi(c)$. Then $c=wd$ with $w\in F$, so $ctc^{-1}=wtw^{-1}$. Thus $F$ and $t$ generate the kernel.

The natural map from the displayed amalgam onto the kernel is injective on both factors. An $F$-syllable outside $D\cap F$ lies outside $D$. A syllable of the other factor outside $D\cap F$ has non-zero $t$-exponent and also lies outside $D$. Hence every reduced alternating word remains reduced in $E_1$. The normal form theorem proves injectivity and gives the asserted presentation. Finally, putting $u=ha^{-1}\in F$, we see that $h=ua$ commutes with $t$, so $uata^{-1}u^{-1}=t$. This proves the formula for the action.

Conversely, suppose the description holds. Form
$$
 E_1=H_A\ast _{\langle h\rangle}
       (\langle h\rangle\times\langle s\rangle),
$$
where $s$ generates a new infinite cyclic group. This is an allowed step since $\langle h\rangle=C_{H_A}(h)$. Extend $\pi$ by sending
$s$ to $1$. The preceding calculation identifies its kernel with $\langle F,s\mid [s,h^q]=1\rangle$ and gives $asa^{-1}=u^{-1}su$. The map fixing $F$ and sending $s$ to $t$ is an isomorphism onto $N$ by the assumed presentation. It respects conjugation by $a$ on $F$ and on $s$, hence on the whole kernel. Since $a$ generates $A$, it is $A$-equivariant. Theorem~\ref{thm:correspondence} proves the assertion.
\end{proof}

\begin{example}\label{ex:c3-length-one}
Let $A=\langle a\mid a^3=1\rangle$. We describe the possible last groups of sequences of length one, allowing an arbitrary increase in the first Betti number. As in Example~\ref{ex:twisted-action}, write $F=\F(x,y)$ and denote conjugation by $a$ by $\sigma$. Thus
$$
 \sigma(x)=y,\qquad \sigma(y)=(xy)^{-1}.
$$
Suppose $F\le N$ and the given action of $A$ on $N$ extends this action. We shall see that $(F,N,r_0)\in\Pi_1^A$ for some $r_0$ precisely in
the following two cases. All decompositions below retain the given copy of $F$.

\medskip
\noindent\emph{Case 1. One centralizer is extended.}

There are a maximal cyclic subgroup $C=\langle v\rangle$ of $F$, an element $u\in F$ and a free abelian group $Z\le N$ of rank $m\ge1$ such that
$$
 N=F\ast _C(C\times Z),\qquad
 \sigma(v)=u^{-1}vu,\qquad \sigma(t)=u^{-1}tu\quad(t\in Z).
$$
Thus the conjugacy class of $C$ in $F$ is fixed by $\sigma$, and the same element $u$ describes the action on the whole enlarged abelian subgroup. Here $b_1(N)=2+m$.

\medskip
\noindent\emph{Case 2. Three centralizers are extended.}

There is a maximal cyclic subgroup $C$ of $F$ such that $C_i=\sigma^i(C)$, $i=0,1,2$, are pairwise non-conjugate in $F$. There are free abelian subgroups $Z_0,Z_1,Z_2$ of the same rank $m\ge1$ such that, putting $W_i=C_i\times Z_i$, we have
$$
 N=\big((F\ast _{C_0}W_0)\ast _{C_1}W_1\big)\ast _{C_2}W_2,
$$
and
$$
 \sigma(Z_0)=Z_1,\qquad \sigma(Z_1)=Z_2,\qquad \sigma(Z_2)=Z_0.
$$
Thus the three conjugacy classes form one orbit and $\sigma$ permutes the three enlarged abelian subgroups cyclically. Here $b_1(N)=2+3m$.

\medskip
To verify this description, suppose first that $(F,N,r_0)\in\Pi_1^A$. By Theorem~\ref{thm:correspondence}, $N$ is the kernel of the extended
folding map on
$$
 E_1=H_A\ast _D(D\times Z),
$$
where $D$ is the centralizer of an infinite-order element of $H_A$ and $Z\cong\Z^m$. The subgroup $C=F\cap D$ is maximal cyclic in $F$
by Theorem~\ref{thm:foldsteps}(ii). Since $A$ has order three, either $\pi(D)=A$ or $\pi(D)=1$.

If $\pi(D)=A$, there is only one coset. Theorem~\ref{thm:foldsteps}(iii) gives $N=F\ast _C(C\times Z)$. Choose $h\in D$ with $\pi(h)=a$ and
write $h=ua$, where $u\in F$. Since $D$ is cyclic and centralizes $Z$, for every $w\in C\times Z$ we have
$$
 w=hwh^{-1}=u\sigma(w)u^{-1}.
$$
This gives Case 1. If $\pi(D)=1$, then $D=C$. Taking $1,a,a^2$ as coset representatives in Theorem~\ref{thm:foldsteps}(ii) and (iii)
gives the non-conjugacy and the decomposition in Case 2, with $Z_i=a^iZa^{-i}$. The two rank formulas follow from Proposition~\ref{prop:permutation}.

Conversely, suppose we are in Case 1. Put $D=C_{H_A}(v)$. Since $C$ is maximal cyclic in the free group $F$, we have $D\cap F=C_F(v)=C$.
Put $h=ua$. The formula for $\sigma(v)$ gives $hvh^{-1}=v$, so $h\in D$ and $\pi(D)=A$. Form the extension $H_A\ast _D(D\times Z')$, where $Z'$ is a copy of $Z$. By Theorem~\ref{thm:foldsteps}, the kernel of the extended folding map is $F\ast _C(C\times Z')$. Since $h$ centralizes $Z'$, conjugation by $a$ sends each $t'\in Z'$ to $u^{-1}t'u$. Hence the isomorphism of this kernel onto $N$ fixing $F$ and identifying $Z'$ with $Z$ is $A$-equivariant.

In Case 2 write $C=\langle v\rangle$. We claim that $C_{H_A}(v)=C$. Indeed, write an element of this centralizer as $wa^i$, where $w\in F$ and $0\le i\le2$. Then
$$
 v=w\sigma^i(v)w^{-1},\qquad C=wC_iw^{-1}.
$$
Non-conjugacy forces $i=0$. Thus the element belongs to $C_F(v)=C$. Now extend $C$ in $H_A$ by a copy $Z'$ of $Z_0$. Since $\pi(C)=1$, Theorem~\ref{thm:foldsteps} gives the three indicated amalgamations in the kernel. Fix an isomorphism $\eta:Z'\to Z_0$. On the kernel
take the identity on $F$ and send
$$
 a^it'a^{-i}\longmapsto \sigma^i(\eta(t'))\qquad(t'\in Z',\ 0\le i\le2).
$$
The amalgam decompositions show that these maps give an isomorphism onto $N$. It respects the action also when $i=2$, since $\sigma^3=1$.
In both cases Theorem~\ref{thm:correspondence} gives the desired sequence. The retraction fixes $F$ and kills the new free abelian factors.

For a concrete illustration of Case 1, take $g=wa$ and $v=g^3$ from Example~\ref{ex:twisted-action}. There $C_F(v)=\langle v\rangle$
and $\sigma(v)=w^{-1}vw$. On the same group
$$
 N=F\ast _{\langle v\rangle}(\langle v\rangle\times Z),
 \qquad Z\cong\Z^2,
$$
the extension of the action given by $\sigma(t)=w^{-1}tw$ for $t\in Z$ gives a compatible sequence by Case 1. In Example~\ref{ex:twisted-action} we used $\sigma(t)=w^{-1}M(t)w$ with a non-trivial automorphism $M$ of order three. For that action $A\ltimes N$ fails to be an $A$-limit group. Thus even with $F$, $N$ and the retraction fixed, changing the action on $Z$ can change the answer. For Case 2, the extension of $\langle x\rangle$ considered
above gives the three subgroups generated by $x$, $y$ and $(xy)^{-1}$.
\end{example}

This example illustrates a difficulty in applying the embedding theorem of Kharlampovich and Myasnikov~\cite{KM98,CG}, even for $A=C_3$. Given $Q$ as in Section~\ref{sec:split-embedding}, that theorem supplies an ordinary embedding into an iterated extension of centralizers. To use Proposition~\ref{prop:two-embeddings}, we must find a target admitting a compatible action extending the prescribed action on $F$, and an embedding of $Q$ fixing $F$ and respecting this action. Already for a sequence of length one the action on the new abelian factors enters explicitly into the description of the possible targets. Ruling out a particular action still leaves open the possibility of embedding $Q$ into another target arising from a longer sequence.

We can now state the remaining problem using only groups, actions and presentations. Given $Q$ as in Section~\ref{sec:split-embedding}, find an $A$-group $N$ containing $F$ with its prescribed action, and an $A$-equivariant embedding $j:Q\to N$ fixing $F$, such that $A\ltimes N$ satisfies
(i) and (ii) of Theorem~\ref{thm:target-presentation}. The theorem makes this formulation equivalent to the equivariant embedding conjecture. Proposition~\ref{prop:permutation} can exclude a proposed target. Its condition applies to $N$ itself, and an embedding of $Q$
into $N$ need not induce an injection on abelianizations.\\

\section*{Declaration of AI use}
The author used OpenAI's GPT-6.2 Astra to explore the conjectures in this paper, construct examples, and search for counterexamples. The author verified the examples and proofs suggested by the model and simplified the arguments where appropriate. The model also assisted with the literature review, the transcription of the author's handwritten notes into \LaTeX{}, and the editing of the manuscript. The author takes full responsibility for the mathematical results and the final text.

\end{document}